\documentclass[a4wide,11pt,onetabnum,reqno]{article}
\usepackage{authblk}
\usepackage{bm}
\usepackage[a4paper,margin=1in]{geometry}
\usepackage{amsmath,amssymb,amsfonts,amsthm,mathtools}
\usepackage{bm}
\usepackage{booktabs,multirow,array}
\usepackage{algorithm}
\usepackage{algpseudocode}
\usepackage{caption}
\usepackage{mathrsfs}   
\makeatletter
\newenvironment{breakablealgorithm}
  {%
   \begin{center}
   \refstepcounter{algorithm}%
   \hrule height .8pt depth 0pt \kern 2pt%
   \renewcommand{\caption}[2][\relax]{%
     {\raggedright\textbf{\ALG@name~\thealgorithm} ##2\par}%
     \ifx\relax##1\relax
       \addcontentsline{loa}{algorithm}
       {\protect\numberline{\thealgorithm}##2}%
     \else
       \addcontentsline{loa}{algorithm}
       {\protect\numberline{\thealgorithm}##1}%
     \fi
     \kern 2pt\hrule\kern 2pt
   }%
  }
  {%
   \kern 2pt\hrule
   \end{center}
  }
\makeatother
\usepackage{graphicx}
\usepackage{subcaption}
\usepackage{xcolor}
\usepackage{hyperref}
\usepackage{cleveref}
\usepackage{enumitem}
\usepackage{siunitx}
\usepackage{microtype}
\usepackage{setspace}
\usepackage[numbers,sort&compress]{natbib}
\usepackage{rotating}
\hypersetup{
  colorlinks=true,
  linkcolor=blue,
  citecolor=blue,
  urlcolor=blue
}
\DeclareMathAlphabet{\mathpzc}{OT1}{pzc}{m}{it}
\DeclareMathAlphabet{\mathcalligra}{T1}{calligra}{m}{n}
\DeclareMathAlphabet{\mathpzc}{OT1}{pzc}{m}{it}
\DeclareMathAlphabet{\mathcalligra}{T1}{calligra}{m}{n}
\DeclareMathAlphabet{\mathpzc}{OT1}{pzc}{m}{it}
\DeclareMathAlphabet{\mathcalligra}{T1}{calligra}{m}{n}
\newtheorem{theorem}{Theorem}[section]
\newtheorem{lemma}[theorem]{Lemma}

\newtheorem{assumption}[theorem]{Assumption}
\newtheorem{remark}[theorem]{Remark}
\newtheorem{definition}[theorem]{Definition}
\usepackage{booktabs}
\usepackage{siunitx}
\usepackage{threeparttable}
\usepackage{adjustbox}

\def \arraystretch{1.3}

\def \cK{{\mathcal K}}

\def \Pc{{\mathcal P}}

\def \Ts{\mathscr{T}}

\def \max{{\rm max}}

\def \sup{{\rm sup}}
\def \esssup{{\rm ess~sup}}

\usepackage{blindtext}

\newtheorem{assum}[theorem]{\bf Assumption}

\def \cK{{\mathcal K}}

\def \Pc{{\mathcal P}}

\def \Ts{\mathscr{T}}

\def \max{{\rm max}}

\def \sup{{\rm sup}}
\def \esssup{{\rm ess~sup}}

\begin{document}
\title{ \bfseries Numerical Approximation of Quasilinear Hyperbolic Problems: A Comparison of PINNs and HHT-$\alpha$ Finite Element Methods}

\author[${\ast,a}$]{Ram Manohar}
\author[${\dagger,a}$]{S. M. Mallikarjunaiah}

\affil[$a$]{%
Department of Mathematics \& Statistics,
Texas A\&M University-Corpus Christi,
6300 Ocean Dr., Corpus Christi, TX 78412, USA
\protect\\
E-mail addresses:
$^\ast$\texttt{ram.manohar@tamucc.edu}
~ and ~
$^\dagger$\texttt{m.muddamallappa@tamucc.edu}%
}

\date{}

\maketitle

\date{} 
\maketitle

\begin{abstract}
The numerical approximation of a class of quasilinear hyperbolic problems occurring in dynamic strain-limiting elasticity is investigated in this article. To address these problems, two computational approaches are employed: a finite element technique combined with the Hilber–Hughes–Taylor ($HHT-\alpha$) time-integration scheme and a physics-informed neural network ($PINN$) technique. Furthermore, the lifting technique is utilized for the nonhomogeneous Dirichlet boundary value problem, and spatial discretization is performed using continuous piecewise linear elements. Newton's method is applied to solve the resulting nonlinear algebraic systems. The efficiency of the proposed $HHT-\alpha$ techniques is demonstrated for two manufactured solutions with both homogeneous and nonhomogeneous Dirichlet boundary conditions, exhibiting good agreement with exact solutions in key quantities such as displacement, velocity, acceleration, strain, stress, tangent wave speed, and mechanical energies. Additionally, roughly second-order convergence in the spatial $L^2$-norm is revealed by the finite element findings, whereas first-order convergence is observed in the $H^1$-seminorm. Excellent agreement with precise solutions is achieved by the PINN approximations, and the effects of network width and collocation points on approximation precision are highlighted through learning history and sensitivity investigations. Finally, the performance of both strategies in resolving the one-dimensional nonlinear strain-limiting elastodynamic challenges discussed in this investigation is confirmed by the numerical results.
\end{abstract}

\vspace{.1in}

\smallskip


\section{Introduction}
\label{sec:introduction}

Strain-limiting elasticity provides an alternative constitutive framework for describing elastic materials whose strains remain small even when the corresponding stresses become large. These models develop inherently within the paradigm of implicit constitutive interactions, in which stress and strain are not always associated by standard explicit correlations. Introduced and developed by Rajagopal \cite{Rajagopal2011StrainLimiting, Rajagopal2014Nonlinear}, the essential concept of this theory is that linearized strains can remain bounded under large stresses, thereby retaining the kinematic small-strain description while permitting a strongly nonlinear mechanical response. This property is particularly attractive in regions of high stress concentration—such as crack tips, notches, and zones subjected to concentrated loading—where classical linearized elasticity predicts singular or physically questionable strain fields \cite{RajagopalWalton2011, GouEtAl2015, OrtizBernardinEtAl2014}. Consequently, strain-limiting constitutive models provide a physically robust setting for studying nonlinear elastic wave propagation and the transient response of solids.

Several numerical investigations of strain-limiting elasticity have been carried out using finite element techniques. Yoon and Mallikarjunaiah \cite{YoonMallikarjunaiah2022} studied finite element approximations of nonlinear strain-limiting bodies involving notches, cracks, and interface cracks, which Gou and Mallikarjunaiah \cite{GouMallikarjunaiah2023} subsequently extended to three-dimensional V-shaped crack-tip fields. More recently, multiscale and higher-order adaptive finite element strategies have been developed for heterogeneous and cracked strain-limiting solids \cite{VasilyevaMallikarjunaiah2023, MallikarjunaiahVenkatachalapthy2026}. Recent contributions by Manohar and Mallikarjunaiah further advanced finite element techniques for strain-limiting fracture, including an $hp$-adaptive discontinuous Galerkin framework for anti-plane shear cracks \cite{ManoharMallikarjunaiah2024hpDG}, adaptive finite element algorithms for regularized quasi-static fracture \cite{ManoharMallikarjunaiah2025AFEM}, formulations for the AT1 phase-field model \cite{ManoharMallikarjunaiah2025AT1}, and extensions to dynamic phase-field fracture \cite{ManoharMallikarjunaiahDynamic}. In the dynamic strain-limiting setting, space-time finite element frameworks based on the Hilber--Hughes--Taylor (HHT-$\alpha$) time-integration method have also been explored \cite{ManoharEtAlDynamic}, providing direct motivation for the present comparison with deep learning approaches.

The dynamic formulation of strain-limiting elasticity leads to quasilinear hyperbolic equations in which the constitutive response directly governs wave propagation, stress evolution, and mechanical energy. Accurate computation of such problems requires not only reliable displacement approximations but also precise evaluations of spatial and temporal derivatives to obtain velocity, acceleration, strain, stress, tangent wave speed, and energy. While classical finite element methods provide a systematic spatial discretization framework—supported by traditional error analyses for hyperbolic equations \cite{Dupont1973, Baker1976}—robust time integration is essential for managing high-frequency transient components. In this respect, the HHT-$\alpha$ scheme offers controllable algorithmic dissipation while retaining the stability properties of implicit structural-dynamics algorithms \cite{HilberHughesTaylor1977}.

In parallel with mesh-based methods, physics-informed neural networks (PINNs) have emerged as a promising mesh-free framework for approximating solutions to partial differential equations (PDEs) \cite{RaissiPerdikarisKarniadakis2019}. Their development builds upon the universal approximation capabilities of feedforward neural networks \cite{Cybenko1989,Hornik1989} and early computational paradigms for solving differential equations using neural networks \cite{Lee1990,Meade1994,Lagaris1998}. By incorporating governing equations, physical conservation laws, and initial and boundary conditions into the training loss, PINNs provide a continuous space-time representation of the solution and facilitate the treatment of forward and inverse problems without requiring conventional mesh generation \cite{Sirignano2018,E2018Ritz,Lu2021DeepXDE,Karniadakis2021,Cuomo2022}. The broader framework of physics-informed machine learning has further established the potential of integrating physical knowledge with data-driven approximation techniques across scientific and engineering applications \cite{karniadakis2021physics}. Nevertheless, despite their flexibility, PINNs can exhibit optimization difficulties and imbalanced gradient dynamics, particularly for stiff, multiscale, and nonlinear differential equations, which may adversely affect solution accuracy and convergence \cite{wang2021understanding,sharma2023stiff}. To address these challenges, methodological developments such as adaptive activation functions have been proposed to improve the convergence behavior of physics-informed neural networks \cite{jagtap2020adaptive}. Recent studies have also extended neural-network-based approaches to a broad range of challenging problems, including singular and delay ordinary differential equations \cite{Venkatachalapathy2023,mallikarjunaiah2023deep,Venkatachalapathy2023Deep}, porous media flows, and electrohydrodynamic models \cite{Martinez2024Approximation,Martinez2026Numerical}, demonstrating their versatility in diverse computational settings. Furthermore, reviews of PINNs and deep learning in computational mechanics have highlighted both their potential for scientific computing and the practical challenges associated with their numerical implementation \cite{cai2021pinns,herrmann2024deep}. These developments motivate a systematic investigation of PINNs in comparison with the finite element method (FEM) for quasilinear wave equations, with particular emphasis on solution accuracy, computational efficiency, convergence behavior, and robustness under identical initial and boundary conditions.

Driven by these complementary attributes, the current research explores a unified computational assessment comparing HHT-$\alpha$ finite element and PINN techniques for dynamic strain-limiting elasticity. Both methodologies are systematically evaluated for problems involving homogeneous and nonhomogeneous Dirichlet boundary conditions, and are contrasted against exact solutions across displacement, velocity, acceleration, strain, stress, tangent wave speed, and mechanical energies. Uniform mesh-refinement analyses are utilized to measure the spatial convergence of the finite element approximations, whereas training histories and network-width sensitivity are investigated for the PINN framework. Rather than viewing these techniques as adversarial, this comparative study highlights their synergistic benefits and establishes a foundation for future hybrid FEM-PINN architectures, as well as extensions to multidimensional elastodynamics and parameter identification.

\begin{figure}[h!]
    \centering
    \rotatebox{90}{%
        \includegraphics[width=0.90\textheight]
        {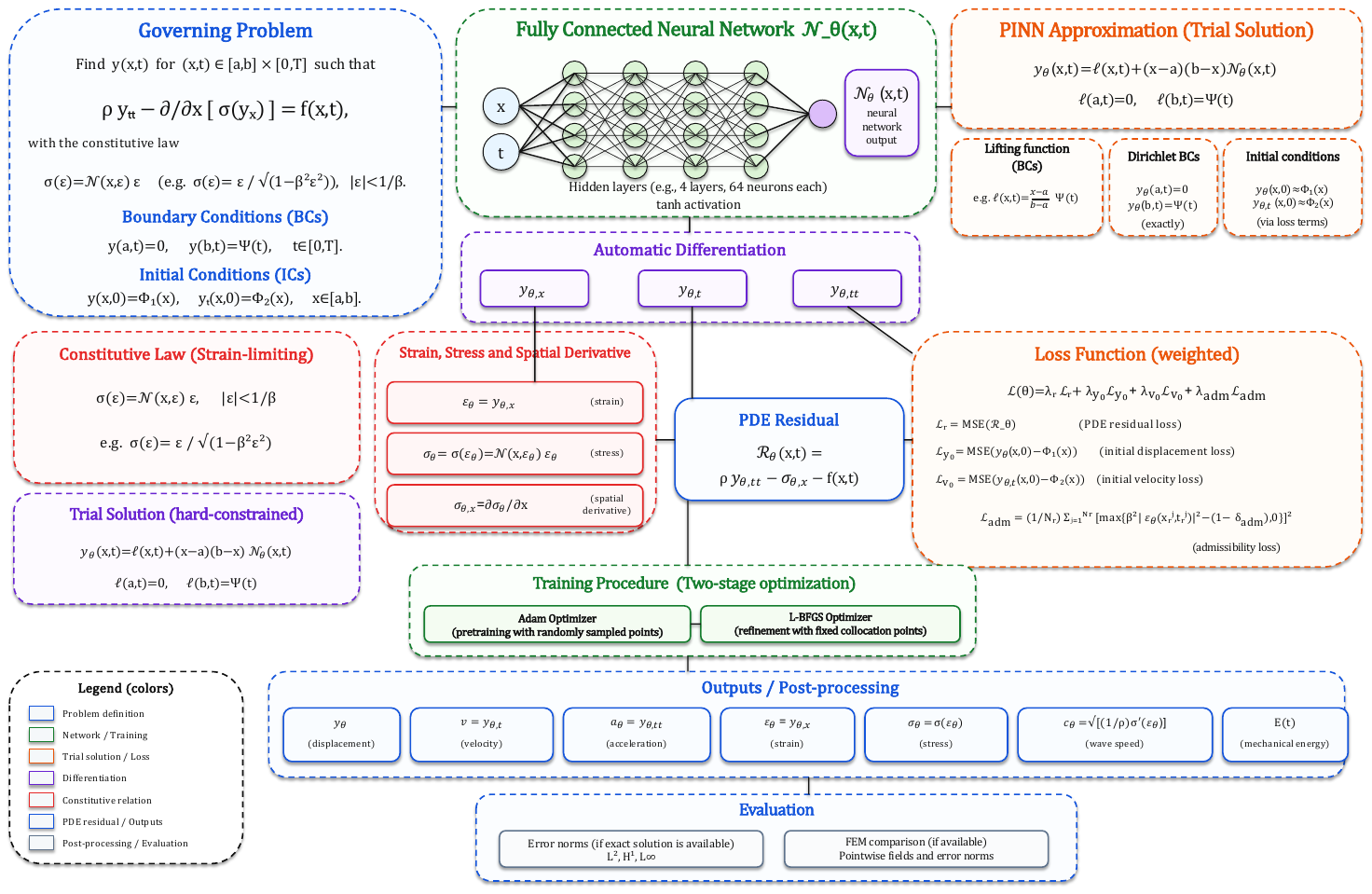} }
    \caption{PINNs framework for the dynamic strain-limiting elasticity problem.}
    \label{fig:pinn_framework}
\end{figure}

To formalize this investigation, our aim is to solve for the displacement $y(x,t)$ defined on the spatiotemporal domain $\Omega_T := [\texttt{a},\,\texttt{b}] \times [0,\,\texttt{T}]$ with finite final time $\texttt{T} > 0$, satisfying the quasilinear hyperbolic initial-boundary value problem:
\begin{subequations}
\begin{align}
\rho\, \frac{\partial^2 y}{\partial t^2}-\frac{\partial}{\partial x}\Big(\mathpzc{Q}(x, \big|\frac{\partial y}{\partial x}\big|)\, \frac{\partial y}{\partial x} \Big) &= f(x,t),~~~~~~~~ \text{in}~~ \quad (x,t)\in \Omega_T, \label{hypc1.1a}\\
y(\texttt{a},t)=0, \quad y(\texttt{b},t)&=\Psi(t),~~~~~~~~~ \text{for}~~ \quad t \in (0,\texttt{T}],\\
y(x,0)=\Phi_1(x), \quad \frac{\partial y}{\partial t}(x,0)&=\Phi_2(x),~~~~~~~~ \text{for}~~ \quad x \in (\texttt{a},\, \texttt{b}), \label{hypc1.1c}
\end{align}  
\end{subequations}
where the nonlinear strain-limiting constitutive term is defined by:
\begin{align*}
\mathpzc{Q}\big(x, \big|\frac{\partial y}{\partial x} \big| \big):=\frac{1}{\big[1-\beta^\gamma \, \big|\frac{\partial y}{\partial x} \big|^\gamma \big]^{\frac{1}{\gamma}}}
\end{align*}
with $\gamma > 0$ and material parameter $\beta$. An outline of the intended PINN workflow—including neural representation, physics-informed loss construction, optimization, and post-processing—is illustrated in Figure~\ref{fig:pinn_framework}.

The remainder of this paper is organized as follows. Section~\ref{sec2FEM} introduces the function spaces and develops the finite element spatial discretization coupled with the HHT-$\alpha$ time-integration scheme. Section~\ref{sec:PINN} details the PINN formulation, including neural network construction, physics-informed loss design, and training procedures. Section~\ref{sec:numerical} presents comprehensive numerical experiments, convergence studies, and a direct comparative analysis between the two approaches. Finally, concluding remarks and future research directions are provided in Section~\ref{sec:conclusions}.
\section{Finite Element Method}\label{sec2FEM}
This section provides the conventional function spaces and the variational framework of the problem \eqref{hypc1.1a}--\eqref{hypc1.1c}.
\subsection{Function Spaces and Variational Formulation}
Let $(\texttt{a},\texttt{b})\subset\mathbb{R}$, with
$\texttt{a}<\texttt{b}$, and let $\texttt{T}>0$.
We employ the standard Lebesgue space
$\mbox{L}^2(\texttt{a},\texttt{b})$ and Sobolev spaces
$\mbox{H}^m(\texttt{a},\texttt{b})$, $m\in\mathbb{N}$,
equipped with their usual norms and inner products.
In particular, the norms are given by
\begin{align*}
\|\phi\|_{\mbox{L}^2(\texttt{a},\texttt{b})}=
\left(\int_{\texttt{a}}^{\texttt{b}}
|\phi(x)|^2\,dx\right)^{1/2}\quad  \text{and} \quad
\|\phi\|_{\mbox{H}^m(\texttt{a},\texttt{b})}
=\left(\sum_{k=0}^{m}\|\partial_x^{(k)}\phi\|_{\mbox{L}^2(\texttt{a},\texttt{b})}^2
\right)^{1/2},
\end{align*}
respectivly, where $\partial_x^{(k)}\phi$ denotes the $k$-th
weak derivative of $\phi$.

For time-dependent functions, we utilize the standard Bochner spaces $\mbox{L}^2(0,\texttt{T};\mathbb{X})$ and $\mbox{L}^\infty(0,\texttt{T};\mathbb{X})$, where $\mathbb{X}$ is a Hilbert space. Their norms are defined by
\begin{align*}
\|\psi\|_{\mbox{L}^2(0,\texttt{T};\mathbb{X})} &=
\left( \int_0^{\texttt{T}} \|\psi(t)\|_{\mathbb{X}}^2\,dt \right)^{1/2} \quad \text{and} \quad 
\|\psi\|_{\mbox{L}^\infty(0,\texttt{T};\mathbb{X})} &= \operatorname*{\esssup}_{t\in(0,\texttt{T})} \|\psi(t)\|_{\mathbb{X}}.
\end{align*}
For the variational formulation, we set
\begin{align*}
\mathbb{H}&:=\mbox{L}^2(\texttt{a},\texttt{b}),\quad 
\mathcal{Y} :=\mbox{H}_0^1(\texttt{a},\texttt{b}),\quad \text{and} \quad  \overset{\ast}{\mathcal{Y}} :=\mbox{H}^{-1}(\texttt{a},\texttt{b}),
\end{align*}
respectively, so that
\begin{equation*}
\mathcal{Y}\hookrightarrow
\mathbb{H}\hookrightarrow
\overset{\ast}{\mathcal{Y}}
\end{equation*}
forms a Gelfand triple, where the embeddings
are continuous and dense. Here, $\overset{\ast}{\mathcal{Y}}$ denotes the conjugate space of $\mathcal{Y}$, endowed with the norm
\begin{align*}
\|y\|_{\overset{\ast}{\mathcal{Y}}} := \sup_{0\neq\psi\in\mathcal{Y}}
\frac{ \big|\langle y,\psi\rangle_{
\overset{\ast}{\mathcal{Y}},\mathcal{Y}}\big|}{\|\psi\|_{\mathcal{Y}}}.
\end{align*}
The notation $\langle\cdot,\cdot\rangle_{
\overset{\ast}{\mathcal{Y}},\mathcal{Y}}$
denotes the duality pairing, whereas
$(\cdot,\cdot)_{\mathbb{H}}$ denotes the
$\mbox{L}^2(\texttt{a},\texttt{b})$ inner product.

Thus, the semilinear form $\mathcal{A}(z; \cdot, \cdot):~\mathcal{Y}\times \mathcal{Y} \mapsto \mathbb{R}$, $z\in \mathcal{Y}$, is defined by
$$\mathcal{A}(z; y, w):= \int_a^b \mathpzc{Q}(|\partial_x z|) \, \partial_xy \, \partial_x w\, dx, \quad \forall \, w\in \mathcal{Y}.$$
To incorporate the nonhomogeneous Dirichlet boundary conditions,
we introduce the following affine space
$$\mathcal{Y}_D:=\big\{y \in \mbox{H}^1(\texttt{a},\texttt{b}) \;:\; y(a)=0,\; y(b)=\Psi(t)\big\}.$$
Since $\mathcal{Y}_D$ is an affine space, we employ a lifting
technique to transform the nonhomogeneous Dirichlet boundary
conditions into homogeneous ones. For each $t\in[0,\texttt{T}]$, we define a lifting function  $\tilde{\Psi}(\cdot,t)\in\mathcal{Y}_D$ in such a way that satisfy $\tilde{\Psi}(\texttt{a},t)=0$ and $\tilde{\Psi}(\texttt{b},t)=\Psi(t)$. We then decompose the displacement as
\begin{equation*}
y(\cdot,t)=w(\cdot,t)+\tilde{\Psi}(\cdot,t),
\qquad
w(\cdot,t)\in\mbox{H}_0^1(\texttt{a},\texttt{b}).
\end{equation*}

For given data
$\tilde{\Psi}\in
\mbox{H}^2(0,\texttt{T};\mathbb{H})
\cap \mbox{L}^2(0,\texttt{T};\mathcal{Y}_D)$,
$\Psi\in\mbox{H}^2(0,\texttt{T})$,
$\Phi_1\in\mathcal{Y}_D$, and
$\Phi_2\in\mathbb{H}$,
the variational formulation of
\eqref{hypc1.1a}--\eqref{hypc1.1c}
is to find
$w\in\mbox{L}^2(0,\texttt{T};\mathcal{Y})$
with $\ddot{w}\in
\mbox{L}^2(0,\texttt{T};\overset{\ast}{\mathcal{Y}})$
such that, for a.e. $t\in(0,\texttt{T})$,
\begin{equation}
\rho\langle\ddot{w}(t),\chi\rangle +\mathcal{A}(w(t)+\tilde{\Psi}(t); w(t)+\tilde{\Psi}(t),\chi) =\mathbf{F}(t)(\chi),
\qquad \forall\chi\in\mathcal{Y}, \label{varf2.1a}
\end{equation}
with initial conditions
\begin{equation}
w(x,0)=\Phi_1(x)-\tilde{\Psi}(x,0),
\qquad
\dot{w}(x,0)=\Phi_2(x)-\dot{\tilde{\Psi}}(x,0).
\label{varf2.1b}
\end{equation}
Here, the linear functional
$\mathbf{F}(t):\mathcal{Y}\to\mathbb{R}$
is defined by
\begin{equation*}
\mathbf{F}(t)(\chi) =\int_{\texttt{a}}^{\texttt{b}}
f(x,t)\chi(x)\,dx -\rho(\ddot{\tilde{\Psi}}(t),\chi)_{\mathbb{H}},
\qquad \forall\chi\in\mathcal{Y}.
\end{equation*}
For the given data $f\in\mbox{L}^2(0,\texttt{T};\mathbb{H})$,
$\Phi_1\in\mathcal{Y}_D$, $\Phi_2\in\mathbb{H}$, and
$\Psi\in\mbox{H}^2(0,\texttt{T})$, we consider the variational problem \eqref{varf2.1a}--\eqref{varf2.1b} under suitable regularity and compatibility conditions on the initial and boundary data. So that the problem admits a unique solution
$w\in\mbox{L}^2(0,\texttt{T};\mathcal{Y})
\cap\mbox{H}^2(0,\texttt{T}; \overset{\ast}{\mathcal{Y}})$,
with a sufficiently regular lifting function $\tilde{\Psi}$ satisfying the given Dirichlet boundary conditions. Therefore, the corresponding displacement is recovered through
\begin{equation*}
y(x,t)=w(x,t)+\tilde{\Psi}(x,t).
\end{equation*}
Throughout, the total strain is assumed to remain in the strictly
admissible regime defined below, where the constitutive mapping
satisfies the bounds in Assumption~\ref{assum2.2}.

To begin with, we present the following assumptions regarding regularity for the nonlinear term, strict positivity, strict ellipticity, a growth condition, and a compatibility requirement by setting $\mathcal{J}(\xi):=\mathcal{Q}(|\xi|)\xi$ with $\xi=\partial_x y$.
\begin{assum} \label{assum2.1} 
For the well-posedness of \eqref{varf2.1a}-\eqref{varf2.1b}, we assume the following structural conditions:
\begin{enumerate}
\item[(i)] Let $\mathpzc{Q} : [a, b] \to (0,\infty)$,  $0\leq  a \leq b< \frac{1}{\beta}$, be a scalar function with $q=|\xi|$ such that $\mathpzc{Q} \in \mbox{C}^1([a, b])$.
\item[(ii)]  There exists a constant $\lambda > 0$ such that
$$\mathpzc{Q}(q) \ge \lambda \quad \text{for all } q \ge 0.$$
\item[(iii)] There exists $\lambda > 0$ such that $$\mathpzc{Q}(q) + q\,\partial_q\mathpzc{Q}(q) \ge \lambda \quad \text{for all}~ q \ge 0.$$
\item[(iv)] There exist constants $c_1,\, c_2 > 0$ with $0<c_1\leq c_2$ and $p \ge 2$ such that $$c_1 (1+q)^{p-2} \le \mathpzc{Q}(q)\le c_2 (1+q)^{p-2} \quad \text{for all } q \ge 0.$$
\item[(v)]
Assume that $f \in \mbox{H}^1(0,\texttt{T};\mathbb{H}),\; \Phi_1 \in H^2(a, b)\cap \mathcal{Y}, \; \Phi_2 \in \mathcal{Y}.$ Then, the  initial data is  compatibe if
$$f(x,0) + \partial_x\big(\mathpzc{Q}(|\partial_x\Phi_1|)\,\partial_x\Phi_1\big)
\in \mathbb{H},$$
so that
$$\ddot{y}(x,0)=f(x,0) + \partial_x\big(\mathpzc{Q}(|\partial_x\Phi_1|)\,\partial_x\Phi_1\big) \in \mathbb{H}.$$
\end{enumerate}
\end{assum}
We next examine the behavior of the nonlinear constitutive law as the strain approaches its limiting value $1/\beta$.

\noindent{\textit{Behavior near the limiting strain.}} Consider the nonlinear constitutive mapping
\begin{equation*}
\mathcal{J}(\xi):=\xi\left(1-\beta^\gamma|\xi|^\gamma\right)^{-1/\gamma},
\qquad |\xi|<1/\beta,
\end{equation*}
where $\beta>0$ and $\gamma>0$. The corresponding constitutive tangent is given by
\begin{equation*}
\partial_\xi \mathcal{J}(\xi)=
\left(1-\beta^\gamma|\xi|^\gamma\right)^{-1-\frac{1}{\gamma}}>0.
\end{equation*}
Consequently, the constitutive tangent remains positive but becomes
unbounded as the strain approaches its limiting value:
\begin{equation*}
\partial_\xi \mathcal{J}(\xi)\longrightarrow+\infty
\qquad\text{as}\qquad |\xi|\longrightarrow (1/\beta)^{-}.
\end{equation*}
For a fixed $\delta\in(0,1/\beta)$, define the strictly
admissible strain set
\begin{equation*}
\mathrm{G}_{\beta,\delta}:=\left\{\xi\in\mathbb{R}:|\xi|\leq~ (1/\beta)-\delta\right\}.
\end{equation*}
For every $\xi\in\mathrm{G}_{\beta,\delta}$, ~ $1-\beta^\gamma|\xi|^\gamma \geq 1-\beta^\gamma\left((1/\beta)-\delta\right)^\gamma =:c_\delta>0.$
Therefore,
\begin{equation*}
1\leq\partial_\xi \mathcal{J}(\xi)
\leq c_\delta^{-\left(1+\frac{1}{\gamma}\right)} <\infty.
\end{equation*}
Thus, the constitutive tangent is positive and bounded on every
strictly admissible strain set $\mathrm{G}_{\beta,\delta}$.

\begin{assumption}\label{assum2.2}
Let $\mathcal{J}(x,\xi)$ be continuously differentiable with respect to
$\xi\in\mathrm{G}_{\beta,\delta}$ for almost every $x\in[a,b]$.
Assume that there exist constants $0<c_3\leq c_4<\infty$
such that
\begin{equation*}
c_3\leq\partial_\xi \mathcal{J}(x,\xi)\leq c_4,\qquad \forall\,\xi\in\mathrm{G}_{\beta,\delta},
\quad\text{for a.e. }x\in[a,b].
\end{equation*}
Moreover, assume that $\mathcal{J}(x,0)=0$.
\end{assumption}

By the mean value theorem, for any
$\xi_1,\xi_2\in\mathrm{G}_{\beta,\delta}$,
there exists  a $\theta\in(0,1)$, we then  have
\begin{equation*}
\mathcal{J}(x,\xi_1)-\mathcal{J}(x,\xi_2)= \partial_\xi\mathcal{J}(x,\xi_\theta) (\xi_1-\xi_2),
\end{equation*}
where
$\xi_\theta=\theta\xi_1+(1-\theta)\xi_2$.
Since $\mathrm{G}_{\beta,\delta}$ is an interval,
$\xi_\theta\in\mathrm{G}_{\beta,\delta}$.
Consequently, the derivative bounds in
Assumption~\ref{assum2.2} imply the following result.

\begin{lemma}\label{lemma2.3}
Let us assume that Assumption~\ref{assum2.2} is valid.
Then, for almost every $x\in[\texttt{a},\texttt{b}]$
and all $\xi_1,\xi_2\in \mathrm{G}_{\beta,\delta}$,
the nonlinear constitutive mapping $\mathcal{J}$
satisfies
\begin{align*}
\big(\mathcal{J}(x,\xi_1)-\mathcal{J}(x,\xi_2)\big)
(\xi_1-\xi_2)&\geq c_3 |\xi_1-\xi_2|^2,\\
|\mathcal{J}(x,\xi_1)-\mathcal{J}(x,\xi_2)|&\leq c_4 |\xi_1-\xi_2|.
\end{align*}
\end{lemma}
In the next section, we discretize our continuous model problem \eqref{hypc1.1a}--\eqref{hypc1.1c}.
\subsection{FEM Approximation}
In this section, we construct a fully discrete finite element approximation of the model problem \eqref{hypc1.1a}--\eqref{hypc1.1c}. The spatial discretization is based on the continuous Galerkin finite element method, while temporal integration employs the HHT-$\alpha$ scheme, which extends the Newmark family of time-integration methods \cite{Newmark1959} by introducing numerical dissipation \cite{HilberHughesTaylor1977}. At each time step the resultant algebraic nonlinear system is solved using the Newton technique.

Let  $\mathscr{T}_h:=\cup_{i=1}^{\texttt{N}} \bar{\tau_i}$, $\texttt{N}>0$, $\tau_i:=(x_{i-1}, x_i), \; i=1,\,2, \ldots,\, \texttt{N}$, $\texttt{a} = x_0 < x_1 < \cdots < x_\texttt{N} = \texttt{b}$, be the decomposition of the space domain $[\texttt{a}, \texttt{b}]$. Further, we set $h = \max_{1 \le i \le \texttt{N}}\, h_i$, where  $h_i = x_i - x_{i-1}$ is the  length of   $\tau_i$.  Thus,  the conforming  finite element space  associated to $\mathscr{T}_h$, for $\ i=1,\dots,\, \texttt{N},$   can be expressed as
$$\mathcal{Y}_h^r :=\left\{ \varphi_h \in C^0([\texttt{a},\texttt{b}]) :\quad   \varphi_h|_{\tau_i} \in \Pc_r(\tau_i), ~  \forall \tau_i\in  \mathscr{T}_h,\,~\  \varphi_h(\texttt{a})=0,~ \text{and}~ \varphi_h(\texttt{b})=0\right\},$$
 where  $\Pc_r(\cK_i)$ is the polynomials space of degree less than or equals to $r(\ge 1)$ on $\cK_i$, $1\leq i\leq \texttt{N}$.  

Further,  we consider the time grids $t_0,\,t_1\, \cdots,\, t_{\texttt{N}_\texttt{T}}$ such that  $0=t_0<t_1<\cdots<t_{\texttt{N}_\texttt{T}}=\texttt{T}$. We set  time-step size  $\triangle t=t_n-t_{n-1}$. Further, let $\mathscr{T}_h^n, \, 0\leq n \leq \texttt{N}_\texttt{T}$, be the collection of all element $\tau_i^n$ at time level $t_n$ (similar to $\mathscr{T}_h)$. Then, the finite element space  $\mathcal{Y}_h^{r,n}$ at time $t_n$ associated to $\mathscr{T}_h^n$, $0\leq n \leq \texttt{N}_\texttt{T}$, is defined by
\begin{align}\label{eq:Vhn}
\mathcal{Y}_h^{r,n}:=\big\{ \varphi_h\in \mbox{C}^0([a,b]) : \varphi_h|_{\tau_i^n}\in \Pc^r(\tau_i^n), \forall \tau_i^n\in  \mathscr{T}_h^n,\,
\varphi_h(\texttt{a})=0~ \text{and}~ \varphi_h(\texttt{b})=0\big\}. \nonumber
\end{align}
As we know that, in general, for  $0\leq n \leq \texttt{N}_\texttt{T}$, the finite element space  $\mathcal{Y}_h^{r,n}$ may not be subspace of $\mathcal{Y}_h^{r,n+1}$. So, before moving forward in time, these distinct fields must be moved to the new mesh. 

\noindent
Consequently, we establish $\mbox{L}^2$-projection $\Pi_n^{n+1}$ from $\mbox{L}^2(a,b)$ to $\mathcal{Y}_h^{r,n+1} $ for each $n$,  as 
\begin{align*}
(\Pi_n^{n+1} \zeta,  \chi_h^{n+1})=(\zeta,\chi_h^{n+1}),
\qquad \forall\,\chi_h^{n+1}\in \mathcal{Y}_h^{r,n+1}.    
\end{align*}
Utilizing the projection to define prior quantities on the space $\mathcal{Y}_h^{r,n+1}$ pertaining to $\Ts_h^{n+1}$, as
\begin{equation*}\label{eq:transfer}
\widehat{\zeta}_h^n :=\Pi_{n}^{n+1} \zeta_h^n,\qquad
\widehat{\mathtt{v}}_h^{n}:=\Pi_n^{n+1} \mathtt{v}_h^n,\qquad
\widehat{\mathfrak{a}}_h^{n}:=\Pi_n^{n+1} \mathfrak{a}_h^n,
\end{equation*}
Considering discrete sequences $\{\zeta_h^{n}\}_{n\geq 0}$ and the data/given function $\{\mathfrak{g}_h^{n}\}_{n\geq 0}$ with $\mathfrak{g}^n(\cdot)=\mathfrak{g}(\cdot,t_n)$,  we establish the weighted representation with weight $\alpha$, as  
\begin{align*}
\zeta_h^{n+1-\alpha}:=(1-\alpha) \zeta_h^{n+1}+\alpha \widehat{\zeta}_h^n, \quad \text{and} \quad \mathfrak{g}^{n+1-\alpha}:=(1-\alpha)\,\mathfrak{g}^{n+1}+\alpha\, \mathfrak{g}^n \quad \text{respectively}.
\end{align*}
Similarly, one may easily define the given functions  $\tilde{\Psi}^{n+1-\alpha}$, and $\tilde{\Psi}_{tt}^{\,n+1-\alpha}$, respectively. 

We list the Newmark parameters for the \(\texttt{HHT}\)--\(\alpha\) approach before presenting the complete discretizaton, since, these parameters control stability and numerical dissipation of the system. The parameters are defined as 
\begin{equation*}\label{eq:hht-params}
\mu:=\frac{1}{2}+\alpha,\qquad \nu:=\frac{1}{4}(1+\alpha)^2, \; ~\text{for}~ \;\alpha \in[0,\tfrac 13].
\end{equation*}
Hence, the fully-discrete approximation of the prescribed model  \eqref{varf2.1a}--\eqref{varf2.1b} is follows as: For given $(w_h^n, \mathtt{v}_h^n, \mathfrak{a}_h^n)\in \mathcal{Y}_h^{r,n} \times \mathcal{Y}_h^{r,n} \times \mathcal{Y}_h^{r,n}$, we seek a pair $(w_h^{n+1}, \mathtt{v}_h^{n+1}, \mathfrak{a}_h^{n+1})\in \mathcal{Y}_h^{r,n+1} \times \mathcal{Y}_h^{r,n+1} \times \mathcal{Y}_h^{r,n+1}$ which satisfy the system, for $\chi_h \in \mathcal{Y}_h^{r, n+1}$,   $n\in[0:\texttt{N}_\texttt{T}-1]$:
\begin{subequations}
\begin{align}
&\rho\, \langle \mathfrak{a}_h^{n+1}, \chi_h \rangle + \mathcal{A}(w_h^{n+1-\alpha}+\tilde{\Psi}^{n+1-\alpha}; w_h^{n+1-\alpha}+\tilde{\Psi}^{n+1-\alpha}, \chi_h) = \mathrm{F}^{n+1-\alpha}, \label{fullysemivarf2.1a}\\
\text{with~} & \text{Newmark modification} \nonumber\\
&w_h^{n+1}= \widehat{w}_h^{n} + \triangle t\, \widehat{\mathfrak{a}}_h^{n}
+ \triangle  t^2\Big[\big(\frac{1}{2}-\mu \big)\widehat{\mathfrak{a}}_h^{n}+\mu\,\mathfrak{a}_h^{n+1}\Big],
\label{eq:Newmark-adapt-yh}\\
&\mathtt{v}_h^{n+1} = \widehat{\mathtt{v}}_h^n + \triangle t\Big[(1-\nu)\widehat{\mathfrak{a}}_h^{n}+\nu \mathfrak{a}_h^{n+1}\Big], \label{eq:Newmark-adapt-uh}\\
\text{and} ~& \text{initial conditions} \nonumber\\
&\widehat{w_h^0} = \widehat{\Phi}_{1,h} - \widehat{\tilde{\Psi}^0_h}, \quad \text{and} \quad  \widehat{\mathtt{v}_h^0} = \widehat{\Phi}_{2,h} - \widehat{\dot{\tilde{\Psi}}_h^0} 
~~\text{with} ~~ \widehat{w_h^0} =\Pi_0^1w_h^0 ~~\text{and}~~ \widehat{\mathtt{v}_h^0} = \Pi_0^1\mathtt{v}_h^0, \label{fullysemivarf2.1b} 
\end{align}
\end{subequations}
respectively. Further, we represented
\begin{align*}
&\widehat{\Phi}_{1,h}:=\Pi_0^1\,\Phi_{1,h},~ \widehat{\Phi}_{2,h}:=\Pi_0^1\,\Phi_{2,h},~\widehat{\tilde{\Psi}^0_h}:=\Pi_0^1\tilde{\Psi}_h(0),~ \widehat{\dot{\tilde{\Psi}}^0_h}:=\Pi_0^1\dot{\tilde{\Psi}}_h(0)\\
\text{and}~~~&\mathrm{F}^{n}=\int_\texttt{a}^\texttt{b} f^{n}\,\chi_h\,dx- \rho\, \langle \ddot{\tilde{\Psi}}^{n}, \chi_h \rangle,
\end{align*}
respectively.  

The set of equations \eqref{fullysemivarf2.1a}-\eqref{fullysemivarf2.1b} serve as a discrete approximation of \eqref{varf2.1a}-\eqref{varf2.1b}. Using this  system \eqref{fullysemivarf2.1a}-\eqref{fullysemivarf2.1b}, we evaluate the physical quanties such as  the discrete displacement, velocity, and acceleration in $\mathcal{Y}_h^{r,n}$ at time levels  $t_n$, $n=0,\,1, \cdots,\, \texttt{N}_\texttt{T}$, respectively. 
 \smallskip\\

\noindent
\emph{Space-time System.} For $t_n\in [0: \texttt{N}_\texttt{T}]$, we define 
$$~\texttt{W}^n := \texttt{W}(t_n),\quad \texttt{V}^n := \dot{\texttt{W}}(t_n),\quad   \texttt{A}^n := \ddot{\texttt{W}}(t_n),\quad  \mathrm{F}^n:= \mathrm{F}(t_n) \quad  \text{and} \quad \tilde{\Psi}^n(x):= \tilde{\Psi}(x,t_n),$$
respectively. Hence,  we approximate the physical quantities on the space $\mathcal{Y}_h^{r,n+1}$ associated with mesh $\mathscr{T}_h^{n+1}$  at level $t=t_{n+1}$, by
\begin{align*}
	&w_h^{n+1}:=\sum_{j}\texttt{W}_j^{n+1}\zeta_j^{n+1},\quad 
	\mathtt{v}_h^{n+1}:=\sum_{j}\mathtt{V}_j^{n+1} \zeta_j^{n+1}, \quad \mathfrak{a}_h^{n+1}:=\sum_{j}\texttt{A}_j^{n+1}\zeta_j^{n+1},
	\quad \widehat{\mathfrak{a}}_h^n:=\sum_{j}\widehat{\texttt{A}}_j^n\zeta_j^{n+1},
\end{align*}
Here,  we assumed that the space $\mathcal{Y}_h^{r,n+1}$ at time $t=t_{n+1}$ is a finite dimensional space with dimension $\tilde{\texttt{N}}_h$, and having basis function  $\{\zeta_i^{n+1}\}_{i=1}^{\tilde{\texttt{N}}_h}$ .  Substituting the aforesaid characteristics into  the set of equations \eqref{fullysemivarf2.1a}--\eqref{fullysemivarf2.1b}, we achieve
\begin{subequations}
	\begin{align}
	&\mathpzc{K} \, \texttt{A}^{n+1}+ \mathcal{B}(\texttt{W}^{n+1-\alpha}; \texttt{W}^{n+1-\alpha}, t_{n+1-\alpha})= \mathrm{F}^{n+1-\alpha} \label{fullydishhtasysint}\\
		\text{with} ~& \text{Newark updation} \nonumber\\ 
	&\texttt{W}^{n+1} = \widehat{\texttt{W}}^{\, n} + \triangle t\,\widehat{\texttt{V}}^{\, n} + \triangle t^2\left((\frac{1}{2}-\mu )\, \widehat{\texttt{A}}^{\,n}+\mu\, \texttt{A}^{n+1}\right), \label{eq:newmarky}\\
	&\texttt{V}^{n+1} = \widehat{\texttt{V}}^{\,n} + \triangle t \left((1-\nu)\, \widehat{\texttt{A}}^{\,n}+\nu\, \texttt{A}^{n+1}\right). \label{eq:newmarku}\\
		\text{and} ~& \text{initial discrete system} \nonumber\\
	& \mathpzc{K} \, \texttt{A}^0 + \mathcal{B}(\texttt{W}^0; \texttt{W}^0,t_0)=\mathrm{F}^0, \label{fullydissysint}\\
		\text{and} ~& \text{initial conditions} \nonumber\\
	& \texttt{W}^0:=\big[\texttt{W}^0_i \big]_{\tilde{\texttt{N}}_h \times 1}\, \quad  \quad  \texttt{V}^0=\big[ \texttt{V}^0_i \big]_{\tilde{\texttt{N}}_h \times 1} ~~~ \text{with} ~~ \texttt{W}^0_i=(y^0_h, \zeta_i)~~  ~~ \texttt{V}^0_i=(\texttt{V}_h^0, \zeta_i), \label{initial condi}
\end{align}
\end{subequations}
where 
\begin{align*}
	&\mathpzc{K} :=\big[(\mathpzc{K} ^{n+1})_{ij}\big]_{\tilde{\texttt{N}}_h\times \tilde{\texttt{N}}_h}, \qquad   \mathcal{B}:=\big[\mathcal{A}_i^{n+1}\big]_{\tilde{\texttt{N}}_h\times 1}, \qquad    \mathrm{F}:= \big[\mathrm{F}^{n+1}_i \big]_{\tilde{\texttt{N}}_h\times 1}, \smallskip\\
   &~~~ (\mathpzc{K} ^{n+1})_{ij}:=\sum_{i=1}^{\mathtt{N}_h}\int_{\tau_i }\,\rho\,\zeta_j^{n+1} \,\zeta_i^{n+1}\, dx,  \smallskip \\
	&~~~\mathcal{A}_i^{n+1}(\texttt{W}(t); \texttt{W}(t),t):=\sum_{i=1}^{\mathtt{N}_h}\int_{\tau_i } \mathpzc{Q}(|(\partial_xy_h(\cdot; \texttt{W})+\partial_x\tilde{\Psi}(\cdot,t))|) \, \big(\partial_xy_h(\cdot; \texttt{W})+\partial_x\tilde{\Psi}(\cdot,t)\big) \, \partial_x \zeta_i^{n+1}\, dx \smallskip\\
&~~~ \mathrm{F}^{n+1}_i=\sum_{i=1}^{\mathtt{N}_h}\int_{\tau_i } f^{n+1}\,\zeta_i^{n+1}\, dx -\rho \, \langle\ddot{\tilde{\Psi}}^{\,n+1},\zeta_i^{n+1}\rangle,\\
&~~~ \texttt{W}^{n+1-\alpha}=(1-\alpha)\,\texttt{W}^{n+1}+\alpha\, \widehat{\texttt{W}}^{\,n} \quad \text{and} \quad  \mathrm{F}^{n+1-\alpha}=(1-\alpha)\,\mathrm{F}^{n+1}+\alpha \,\mathrm{F}^n,
\end{align*}
respectively. \smallskip\\

 \noindent 
 \textit{Newton technique and solution computation.}
Given the initial displacement and velocity vectors
$\texttt{W}^0$ and $\texttt{V}^0$, respectively,
the initial acceleration is computed from
\eqref{fullydissysint} as
\begin{align*}
\texttt{A}^0=\mathpzc{K}^{-1} \left[ \mathrm{F}^0-\mathcal{B}(\texttt{W}^0;\texttt{W}^0,t_0)
\right].
\end{align*}
Suppose that the coefficient vectors $\texttt{W}^n$, $\texttt{V}^n$, and $\texttt{A}^n$ are known at time $t_n$. We determine the solution at $t_{n+1}$ using the HHT-$\alpha$ scheme and Newton's method. From \eqref{eq:newmarky}, we write the acceleration vector in terms of the displacement vector $\texttt{W}^{n+1}$ as
\begin{align}
\texttt{A}^{n+1}(\texttt{W}^{n+1}) =
\frac{1}{\mu\triangle t^2}\left[\texttt{W}^{n+1}-\widehat{\texttt{W}}^{\,n}
-\triangle t\,\widehat{\texttt{V}}^{\,n}-\triangle t^2\left(\frac12-\mu\right)\widehat{\texttt{A}}^{\,n} \right].
\label{bn1exp}
\end{align}
Substituting this expression into the discrete equilibrium equation, we define the nonlinear residual
\begin{align*}
\mathpzc{R}(\texttt{W}^{n+1}) :={}& \mathpzc{K}\,
\texttt{A}^{n+1}(\texttt{W}^{n+1}) + (1-\alpha) \mathcal{B}(\texttt{W}^{n+1};
\texttt{W}^{n+1},t_{n+1}) \nonumber\\
&+ \alpha\, \mathcal{B}(\texttt{W}^{n}; \texttt{W}^{n},t_n)-\left[(1-\alpha)\mathrm{F}^{n+1}
+ \alpha\mathrm{F}^{n} \right]. \label{resR}
\end{align*}
At the $k$-th Newton iteration, the corresponding Jacobian matrix is given by
\begin{align*}
\mathbf{J}(\texttt{W}^{n+1,(k)}) = \frac{\mathpzc{K}}{\mu\triangle t^2} + (1-\alpha) \left. \frac{\partial\mathcal{B}}{\partial\texttt{W}} \right|_{\texttt{W}=\texttt{W}^{n+1,(k)}}.
\end{align*}
The Newton correction
$\delta\texttt{W}^{(k)}$ is obtained by solving
\begin{align*}
\mathbf{J}(\texttt{W}^{n+1,(k)})
\,\delta\texttt{W}^{(k)}=-\mathpzc{R}(\texttt{W}^{n+1,(k)}),
\end{align*}
and the iterate is updated according to
\begin{align*}
\texttt{W}^{n+1,(k+1)}=\texttt{W}^{n+1,(k)}+\delta\texttt{W}^{(k)}.
\end{align*}
The Newton iteration is terminated when
\begin{align*}
|\delta\texttt{W}^{(k)}| \leq\texttt{TOL},
\end{align*}
where $\texttt{TOL}>0$ is a prescribed tolerance.
After convergence, we set
$\texttt{W}^{n+1}=\texttt{W}^{n+1,(k+1)}$
and compute $\texttt{A}^{n+1}$ and
$\texttt{V}^{n+1}$ from
\eqref{bn1exp} and \eqref{eq:newmarku},
respectively.
The corresponding finite element approximation is
\begin{align*}
w_h^{n+1}(x) = \sum_{j=1}^{\tilde{\texttt{N}}_h} \texttt{W}^{n+1}_j\, \zeta_j^{n+1}(x),
\qquad 0\leq n\leq\texttt{N}_{\texttt{T}}-1.
\end{align*}
Finally, the approximation of the physical displacement is recovered through
\begin{align*}
y_h^{n+1}= w_h^{n+1}+\tilde{\Psi}_h^{n+1}.
\end{align*}

\noindent
\textit{Implementable form of the Jacobian.} At the $k$-th Newton iteration, we define the strain associated with the current finite element iterate by
\begin{equation*}
\mathbf{J}_{ij}\bigl(\texttt{W}^{n+1,(k)}\bigr)	= \frac{\mathpzc{K}_{ij}}{\mu\,\Delta t^2}	+(1-\alpha)	\left[\frac{\partial \mathcal{B}}{\partial \texttt{W}}\right]_{ij}
		\label{eq:newton-jacobian-implementable}
\end{equation*}
with
	\begin{align*}
	\left[\frac{\partial \mathcal{B}}{\partial \texttt{W}}\right]_{ij}
	=  	\sum_{ \tau\in\mathscr{T}_h^{n+1}} 	\int_{ \mathcal{K}}
		\frac{	\partial_x\zeta_j^{n+1}\,	\partial_x\zeta_i^{n+1}	}{
		\left[	1-\beta^\gamma	\left|	\displaystyle	\sum_{\ell=1}^{\tilde{\texttt{N}_h}}
			\texttt{W}_{\ell}^{n+1,(k)}\partial_x\zeta_{\ell}^{n+1}
		+	\partial_x\widetilde{\psi}^{\,n+1}	\right|^\gamma	\right]^{1+\frac{1}{\gamma}}}\,dx,
	\end{align*}
which yields the elementwise contributions to the Newton tangent matrix at each nonlinear iteration. \smallskip\\

The nonlinear constitutive mapping is considered within the strictly admissible strain regime $\mathcal{G}_{\beta,\delta}$ introduced in Section~\ref{sec2FEM}. Accordingly, the Newton iterates are required to satisfy
\begin{equation*}
\left| \partial_x w_h^{n+1,(k)}+\partial_x\tilde{\Psi}_h^{n+1} \right| \leq \frac{1}{\beta}-\delta,
\label{newton_admissibility}
\end{equation*}
throughout the spatial domain, where $\delta\in(0,1/\beta)$.
As stated in Assumption~\ref{assum2.2} and Lemma~\ref{lemma2.3}, the constitutive tangent remains positive and bounded in this regime. However, as the strain approaches its limiting value, the constitutive tangent increases, which may adversely affect the conditioning of the Newton system.

Moreover, the HHT-$\alpha$ scheme employs $\alpha\in[0,1/3]$, with $\alpha=0$  recovering the Newmark method. The parameters
$\mu=\frac12+\alpha$ and $\nu=\frac14(1+\alpha)^2$
are chosen according to the adopted HHT-$\alpha$ convention. The spatial discretization uses nested finite element meshes generated by uniform refinement, so that $\mathcal{Y}_h^{r,n}\subseteq \mathcal{Y}_h^{r,n+1}$. For the numerical computations, the following space--time algorithm is adopted.

\begin{breakablealgorithm}
\caption{\texttt{HHT}-$\alpha$ fully discrete finite element algorithm}
\label{SpaceTime_FEM}
\begin{algorithmic}[1]

\State \textbf{Input:} Polynomial degree $r$, final time $\texttt{T}$,
time step $\Delta t$, and \texttt{HHT}-$\alpha$ parameter
$\alpha\in\left[0,\frac13\right]$

\State Set
$$
\mu=\frac12+\alpha, \qquad
\nu=\frac14(1+\alpha)^2
$$

\State Set
$$
t_0=0, \qquad
\texttt{N}_{\texttt{T}}
=\left\lfloor\frac{\texttt{T}}{\Delta t}\right\rfloor
$$

\Statex
\State \textbf{Initial mesh and finite element space}

\State Generate the initial mesh $\mathscr{T}_h^0$ and construct
$\mathcal{Y}_h^{r,0}\subset H_0^1(\texttt{a},\texttt{b})$

\State Construct the lifting function $\widetilde{\psi}(\cdot,t)$

\State Define the lifted initial data
\Statex
\begin{align*}
w_0 = \Phi_1-\widetilde{\psi}(\cdot,0),\qquad  v_0 = \Phi_2-\partial_t\widetilde{\psi}(\cdot,0)
\end{align*}

\State Project the lifted initial data onto $\mathcal{Y}_h^{r,0}$
\Statex
\begin{align*}
w_h^0=\Pi_0^1w_0,\qquad
v_h^0=\Pi_0^1v_0
\end{align*}

\State Compute $\mathfrak{a}_h^0\in\mathcal{Y}_h^{r,0}$
from the discrete equilibrium equation at $t_0$

\Statex
\For{$n=0,1,\ldots,\texttt{N}_{\texttt{T}}-1$}

    \State Set $t_{n+1}=t_n+\Delta t$

    \State Construct the finite element space
    $\mathcal{Y}_h^{r,n+1}\subset H_0^1(\texttt{a},\texttt{b})$

    \State Transfer the previous displacement, velocity,
    and acceleration to $\mathcal{Y}_h^{r,n+1}$
    \Statex
    \begin{align*}
    \widehat{w}_h^n =\Pi_n^{n+1}w_h^n,\quad 
    \widehat{v}_h^n =\Pi_n^{n+1}v_h^n,\quad 
    \widehat{\mathfrak{a}}_h^n =\Pi_n^{n+1}\mathfrak{a}_h^n
    \end{align*}

    \Statex
    \State \textbf{(a) Newmark predictors}

    \Statex
    \begin{align*}
    w_{h,\mathrm{pred}}^{n+1}
    &=\widehat{w}_h^n
    +\Delta t\,\widehat{v}_h^n
    +\Delta t^2\left(\frac12-\mu\right)
    \widehat{\mathfrak{a}}_h^n,\\[0.15cm]
    v_{h,\mathrm{pred}}^{n+1}
    &=\widehat{v}_h^n
    +\Delta t(1-\nu)
    \widehat{\mathfrak{a}}_h^n
    \end{align*}

    \Statex
    \State \textbf{(b) Solve the \texttt{HHT}-$\alpha$ equilibrium}

    \State Solve for $w_h^{n+1}\in\mathcal{Y}_h^{r,n+1}$
    using Newton iteration, with
    \Statex
\begin{align*}
\mathfrak{a}_h^{n+1} =\frac{w_h^{n+1}-w_{h,\mathrm{pred}}^{n+1}}
{\nu\Delta t^2}.
\end{align*}

    \State Require, for all
    $\chi_h\in\mathcal{Y}_h^{r,n+1}$,
    \Statex
    \begin{align*}
    \rho\langle\mathfrak{a}_h^{n+1},\chi_h\rangle
    &+(1-\alpha)
    \mathcal{A}\Big(
    w_h^{n+1}+\widetilde{\psi}_h^{n+1};
    w_h^{n+1}+\widetilde{\psi}_h^{n+1},
    \chi_h\Big)+\alpha
    \mathcal{A}\Big(
    \widehat{w}_h^n+\widehat{\widetilde{\psi}}_h^n;
    \widehat{w}_h^n+\widehat{\widetilde{\psi}}_h^n,
    \chi_h\Big)\\
    &=(1-\alpha)\mathrm{F}^{n+1}(\chi_h)
    +\alpha\mathrm{F}^{n}(\chi_h)
    \end{align*}

    \State Ensure that the computed strain remains
    in the strictly admissible regime
    \Statex
    \begin{align*}
    \left|
    \partial_x w_h^{n+1}
    +\partial_x\widetilde{\psi}_h^{n+1}
    \right|
    \leq \frac1\beta-\delta
    \end{align*}

    \Statex
    \State \textbf{(c) Newmark corrector}

    \Statex
    \begin{align*}
    v_h^{n+1}
    &=v_{h,\mathrm{pred}}^{n+1}
    +\nu\Delta t\,\mathfrak{a}_h^{n+1}
    \end{align*}

    \Statex
    \State \textbf{(d) Recover the physical displacement}

    \State
    $$\displaystyle y_h^{n+1}  =w_h^{n+1}+\widetilde{\psi}_h^{n+1}
    $$
     \State  Compute the errors and experimental order of convergence
\EndFor

\end{algorithmic}
\end{breakablealgorithm}
The PINN approach for solving the problem \eqref{hypc1.1a}--\eqref{hypc1.1c} will be covered in the next section.
\section{PINN Approximation}
\label{sec:PINN}
This section describes the PINN approximation pertaining to our specified model problem. 
\begin{table}[htpb]
\centering
\label{tab:notation_pinn}
\renewcommand{\arraystretch}{1.3}
\begin{tabular}{ll}
\toprule
Notation & Description \\
\midrule
$y$ & Exact solution \\

$y_h$ & Finite element approximation \\

$y_\theta$ & PINN approximation \\

$\varepsilon_\theta=y_{\theta,x}$ & PINN strain \\

$\sigma_\theta=\sigma(\varepsilon_\theta)$ & PINN stress \\

$\mathcal R_\theta =\rho y_{\theta,tt} - \partial_x\sigma_\theta- f$ & PINN PDE residual \\

$c_\theta=\sqrt{\rho^{-1}\partial_{\varepsilon}\sigma(\varepsilon_\theta)}$ & Tangent wave speed \\

$E_\theta(t)$ & PINN mechanical energy \\

$\mathcal L_r$ & PDE residual loss \\

$\mathcal L_{y_0}$ & Initial-displacement loss \\

$\mathcal L_{v_0}$ & Initial-velocity loss \\

$\mathcal L_{\mathrm{adm}}$ & Admissibility loss \\

$\mathcal L$ & Total weighted PINN loss \\
\bottomrule
\end{tabular}
\end{table}

To concerning the PINN formulation, we consider the nonlinear
stress--strain relation introduced in
Section~\ref{sec2FEM} with $\gamma=2$, given by
\begin{equation*}\label{eq:stress-law-pinn}
\sigma(\varepsilon) = \frac{\varepsilon}{\sqrt{1-\beta^2\varepsilon^2}}, \qquad |\varepsilon|<\frac{1}{\beta}.
\end{equation*}
Here, $\varepsilon$ denotes the strain, $\sigma(\varepsilon)$
the corresponding stress, and $\beta>0$ the strain-limiting
parameter.
Thus, the model problem \eqref{hypc1.1a}--\eqref{hypc1.1c} for $(x,t) \in \Omega_T $ can be expressed as 
\begin{subequations}
\begin{align}
\rho\, \frac{\partial^2 y}{\partial t^2}-\frac{\partial}{\partial x}\big( \sigma(\frac{\partial y}{\partial t}) \big) &=  f(x,t),~~~~~~ \text{in}~~ \quad (x,t)\in \Omega_T, \label{hypc1.1aN}\\
 y(\texttt{a},t)=0,  \quad y(\texttt{b},t)&=\Psi(t),~~~~~~~~~ \text{for}~~ \quad  t \in (0,\texttt{T}],\\
 y(x,0)=\Phi_1(x),  \quad \frac{\partial y}{\partial t}(x,0)&=\Phi_2(x),~~~~~~~~ \text{for}~~ \quad  x \in (\texttt{a},\, \texttt{b}), \label{hypc1.1cN}
\end{align}  
\end{subequations}
For the PINN approximation, we employ a boundary-conforming neural-network representation to satisfy the prescribed Dirichlet boundary conditions exactly, while the governing equation and initial conditions are incorporated through the loss functional.
\begin{definition}[PINN trial approximation]
\label{def:pinn-trial}
Let $\mathcal{N}_\theta: \Omega_T\rightarrow\mathbb R$ be a fully connected neural network with trainable parameters $\theta$. We define the PINN trial approximation by
\begin{equation*}
\label{eq:pinn-trial}
y_\theta(x,t)=\ell(x,t)+(x-a)(b-x)\mathcal{N}_\theta(x,t),
\end{equation*}
where the lifting function $\ell$ satisfies
$\ell(a,t)=0, \; \ell(b,t)=\psi(t).$
Hence, the Dirichlet boundary conditions are imposed exactly, while the initial conditions are enforced through the loss functional.
\end{definition}
Since $(x-a)(b-x)=0$ at $x=a$ and $x=b$, the neural-network correction vanishes at both endpoints. The following result, therefore, follows directly from the definition of the lifting function.
\begin{lemma}[Exact boundary satisfaction]
\label{lem:pinn-bc}
The approximation $y_\theta$ defined by \eqref{eq:pinn-trial}
satisfies $y_\theta(a,t)=0,\; y_\theta(b,t)=\Psi(t)$ for every $\theta$ and every $t\in[0,T]$.
\end{lemma}
Using automatic differentiation, we compute the required derivatives of the neural-network approximation $y_\theta(x,t)$ as
$$y_{\theta,x}:=\frac{\partial y_\theta}{\partial x},
\quad y_{\theta,t}:=\frac{\partial y_\theta}{\partial t}, \quad \text{and} \quad y_{\theta,tt}:=\frac{\partial^2 y_\theta}{\partial t^2},$$
respectively. Then, the corresponding strain and stress are defined by
$$\varepsilon_\theta:=y_{\theta,x}, \quad \text{and} \quad 
\sigma_\theta:=\sigma(\varepsilon_\theta),$$
respectively. Furthermore, the spatial derivative of the stress, required in the governing equation, is evaluated through automatic differentiation as
$$\sigma_{\theta,x}:= \frac{\partial}{\partial x}\sigma(\varepsilon_\theta).$$
The following lemma establishes the monotonicity of the constitutive law and characterizes the corresponding tangent wave speed.
\begin{lemma}
\label{lem:monotonicity-wave-speed}
Let
$$\sigma(\varepsilon)=\frac{\varepsilon}{\sqrt{1-\beta^2\varepsilon^2}}, \qquad |\varepsilon|<\frac{1}{\beta},\quad \text{with} \quad  \beta>0.$$
Then $$\sigma'(\varepsilon)=\left(1-\beta^2\varepsilon^2\right)^{-3/2}>0, \quad
|\varepsilon|<\frac{1}{\beta}.$$
Hence, $\sigma$ is strictly increasing on $(-1/\beta,1/\beta)$.

Consequently, for any admissible reference strain
$\varepsilon_\theta$ satisfying
$|\varepsilon_\theta|<1/\beta$, the corresponding tangent wave
speed is well defined, and is given by
\begin{equation*}
\label{eq:tangent-wave-speed}
c_\theta = \sqrt{\frac{1}{\rho}\sigma'(\varepsilon_\theta)}
=\frac{1}{\sqrt{\rho}} \left(1-\beta^2\varepsilon_\theta^2\right)^{-3/4}>0.
\end{equation*}
\end{lemma}
Let $\varepsilon_\theta:=y_{\theta,x}$ and $\sigma_\theta:=\sigma(\varepsilon_\theta)$, 
Thus, the strong-form residual associated with the governing equation is
\begin{equation*}
\mathcal{R}_\theta(x,t)= \rho\,y_{\theta,tt}(x,t)
-\partial_x\sigma\!\left(y_{\theta,x}(x,t)\right)-f(x,t).
\end{equation*}
Further,  we define the strong residual and PINN losses for interior collocation points $\{(x_r^j,t_r^j)\}_{j=1}^{N_r}$ and initial points $\{x_0^j\}_{j=1}^{N_0}$, as
\begin{equation*}
\mathcal{L}_r = \frac{1}{N_r} \sum_{j=1}^{N_r}
\left| \mathcal{R}_\theta(x_r^j,t_r^j) \right|^2.
\end{equation*}
The initial-displacement and initial-velocity losses are defined by
\begin{align*}
\mathcal{L}_{y_0}&=\frac{1}{N_0}
\sum_{j=1}^{N_0}
\left|y_\theta(x_0^j,0)-\Phi_1(x_0^j)\right|^2,\\
\mathcal{L}_{v_0}&=\frac{1}{N_0}\sum_{j=1}^{N_0}\left|
y_{\theta,t}(x_0^j,0)-\Phi_2(x_0^j)\right|^2.
\end{align*}
To discourage the network from approaching the singular
constitutive regime, we introduce the admissibility penalty
\begin{equation*} \label{admpen}
\mathcal{L}_{\mathrm{adm}} =
\frac{1}{N_r} \sum_{j=1}^{N_r}
\left[ \max\left\{ \beta^2\left|\varepsilon_\theta(x_r^j,t_r^j)\right|^2
-(1-\delta_{\mathrm{adm}}),\,0\right\}\right]^2,
\end{equation*}
where $\delta_{\mathrm{adm}}>0$ denotes a prescribed safety margin. Then, the total PINN loss is defined by
\begin{equation*}
 \mathcal{L}(\theta):=\lambda_r\mathcal{L}_r
+\lambda_{y_0}\mathcal{L}_{y_0}+\lambda_{v_0}\mathcal{L}_{v_0}+\lambda_{\mathrm{adm}}\mathcal{L}_{\mathrm{adm}}.  \label{totalloss}
\end{equation*}
\begin{theorem}[Consistency at collocation points]
Assume that the PINN approximation $y_\theta$ is
sufficiently differentiable and that the constitutive
mapping is well defined at the collocation points.
If the total loss satisfies
$\mathcal{L}(\theta^*)=0$, with all loss weights
strictly positive, then
\begin{align*}
R_{\theta^*}(x_r^j,t_r^j)=0, \qquad j=1,\ldots,N_r,
\end{align*}
and
\begin{align*}
y_{\theta^*}(x_0^j,0)=\Phi_1(x_0^j),\qquad 
\partial_t y_{\theta^*}(x_0^j,0) =\Phi_2(x_0^j), \qquad j=1,\ldots,N_0.
\end{align*}
Furthermore, the construction of the PINN approximation precisely satisfy the specified Dirichlet boundary conditions.
\end{theorem}

\begin{proof}
Each component of the loss functional is nonnegative,
and all corresponding weights are strictly positive.
Therefore, $\mathcal{L}(\theta^*)=0$ implies
\begin{align*}
\mathcal{L}_{r} =\mathcal{L}_{y_0} =\mathcal{L}_{v_0} =\mathcal{L}_{\mathrm{adm}}=0.
\end{align*}
Since these loss components are defined as finite sums
of nonnegative terms, we obtain
\begin{align*}
\mathcal{R}_{\theta^*}(x_r^j,t_r^j)=0,
\qquad j=1,\ldots,N_r,
\end{align*}
and
\begin{align*}
y_{\theta^*}(x_0^j,0)=\Phi_1(x_0^j),\qquad 
\partial_t y_{\theta^*}(x_0^j,0) =\Phi_2(x_0^j), \qquad j=1,\ldots,N_0.
\end{align*}
Moreover, $\mathcal{L}_{\mathrm{adm}}=0$ yields
\begin{align*}
\beta^2 \left|\partial_x y_{\theta^*}(x_r^j,t_r^j) \right|^2
\leq 1-\delta_{\mathrm{adm}}<1, \qquad j=1,\ldots,N_r,
\end{align*}
so the strain satisfies the prescribed admissibility condition at the sampled residual points.

Finally, the Dirichlet boundary conditions are
satisfied identically by construction, as established
in Lemma~\ref{lem:pinn-bc}. Thus, the PINN approximation
satisfies the governing equation and initial conditions
at the corresponding collocation points, while the
boundary conditions hold exactly.
\end{proof}
\begin{remark}[Training and post-processing]
\label{rem:pinn-training}
The minimization of the total loss functional
\eqref{totalloss} is performed in two stages.
First, the Adam optimizer is employed for pretraining using randomly
sampled interior and initial points. Subsequently, L-BFGS is applied
on fixed collocation sets to refine the network parameters.

Once the optimized parameters $\theta^\star$ are obtained, automatic
differentiation is used to evaluate the trained displacement
$y_{\theta^\star}$ and the associated quantities
\begin{align*}
y_{\theta^\star,t},\qquad y_{\theta^\star,tt},
\qquad \varepsilon_{\theta^\star} = y_{\theta^\star,x},
\qquad \sigma_{\theta^\star}
 = \sigma(\varepsilon_{\theta^\star}), \qquad
c_{\theta^\star} = c(\varepsilon_{\theta^\star}).
\end{align*}
These quantities are subsequently used to compute the corresponding mechanical-energy measures and error norms. Algorithm~\ref{alg:pinn_strain_limiting} provides a summary of the whole training and post-processing process.
\end{remark}
We will use the following algorithm to compute the solution. \vspace{0.2cm}
\begin{breakablealgorithm}
\caption{PINN approximation}
\label{alg:pinn_strain_limiting}
\begin{algorithmic}[1]

\State \textbf{Input:} Spatial interval $[a,b]$, final time $T$,
physical parameters $\rho$ and $\beta$, source term $f$, boundary data
$\Psi$, initial data $\Phi_1$ and $\Phi_2$, network architecture,
loss weights, collocation parameters, admissibility parameters
$\varepsilon_{\mathrm{safe}}$ and $\delta_{\mathrm{adm}}$, and
optimization parameters

\State \textbf{Output:} Trained PINN approximation
$y_{\theta^\star}(x,t)$

\State Initialize the fully connected neural network
$\mathcal{N}_{\theta}(x,t)$ using Xavier initialization

\State Construct the boundary-conforming PINN approximation
\Statex
\begin{align*}
y_{\theta}(x,t)
=
\ell(x,t)
+
(x-a)(b-x)\mathcal{N}_{\theta}(x,t),
\end{align*}
where the lifting function $\ell$ satisfies
\Statex
\begin{align*}
\ell(a,t)=0,
\qquad
\ell(b,t)=\Psi(t)
\end{align*}

\Statex
\For{$k=1,\ldots,N_{\mathrm{Adam}}$}

    \State Sample interior collocation points
    \Statex
    \begin{align*}
    (x_i,t_i)
    \sim
    \mathcal{S}\bigl([a,b]\times[0,T]\bigr)
    \end{align*}

    \State Sample initial points
    \Statex
    \begin{align*}
    (x_j,0),
    \qquad
    x_j\sim\mathcal{S}([a,b])
    \end{align*}

    \State Evaluate the required derivatives using automatic differentiation:
    \Statex
    \begin{align*}
    y_{\theta,x},
    \qquad
    y_{\theta,t},
    \qquad
    y_{\theta,tt}
    \end{align*}

    \State Compute the strain and constitutive stress
    \Statex
    \begin{align*}
    \varepsilon_{\theta}
    &=
    y_{\theta,x},
    &
    \sigma_{\theta}
    &=
    \sigma(\varepsilon_{\theta})
    =
    \frac{\varepsilon_{\theta}}
    {\sqrt{1-\beta^2\varepsilon_{\theta}^{\,2}}},
    \qquad
    |\beta\varepsilon_{\theta}|<1
    \end{align*}

    \State Evaluate $\partial_x\sigma_{\theta}$ using automatic differentiation

    \State Compute the strong-form residual
    \Statex
    \begin{align*}
    \mathcal{R}_{\theta}
    =
    \rho\,y_{\theta,tt}
    -
    \partial_x\sigma_{\theta}
    -
    f
    \end{align*}

    \State Compute the residual, initial-displacement,
    initial-velocity, and admissibility losses
    \Statex
    \begin{align*}
    \mathcal{L}_{r},
    \qquad
    \mathcal{L}_{y_0},
    \qquad
    \mathcal{L}_{v_0},
    \qquad
    \mathcal{L}_{\mathrm{adm}}
    \end{align*}

    \State Form the weighted total loss
    \Statex
    \begin{align*}
    \mathcal{L}(\theta)
    &=
    \lambda_r\mathcal{L}_r
    +
    \lambda_{y_0}\mathcal{L}_{y_0}
    +
    \lambda_{v_0}\mathcal{L}_{v_0}
    +
    \lambda_{\mathrm{adm}}\mathcal{L}_{\mathrm{adm}}
    \end{align*}

    \State Update the network parameters $\theta$ using the Adam optimizer

\EndFor

\State Generate fixed interior and initial-point sets for the
L-BFGS refinement stage

\State Refine $\theta$ using L-BFGS with a strong-Wolfe line search

\State Set the optimized parameters $\theta^\star\leftarrow\theta$

\State Evaluate the trained PINN solution and derived quantities
\Statex
\begin{align*}
y_{\theta^\star},
\qquad
y_{\theta^\star,t},
\qquad
y_{\theta^\star,tt},
\qquad
\varepsilon_{\theta^\star},
\qquad
\sigma_{\theta^\star},
\qquad
c_{\theta^\star}
\end{align*}
together with the corresponding kinetic, strain, and total
mechanical energies

\State Compute the $\mathrm{L}^2$, $\mathrm{H}^1$, and
$\mathrm{L}^{\infty}$ errors whenever an exact solution is available

\State If FEM data are available, construct Exact--FEM--PINN comparisons

\State Save the trained model, loss histories, numerical errors,
energy data, figures, tables, and runtime information

\end{algorithmic}
\end{breakablealgorithm}

\section{Numerical Analysis}
\label{sec:numerical}
This section includes two numerical examples to
investigate the accuracy of the finite element and PINN
approximations under homogeneous and nonhomogeneous
Dirichlet boundary conditions, respectively. The numerical
methods developed in the preceding sections are employed
for both examples. For the PINN computations, we use
$\varepsilon_{\mathrm{safe}}=10^{-12}$ as a numerical
safeguard in evaluating the constitutive law and
$\delta_{\mathrm{adm}}=10^{-3}$ in the admissibility
penalty to discourage strains approaching the limiting
value.

Further, let $h_\ell$ and $h_{\ell+1}$ be two successive mesh sizes, then we evaluate the  $\mbox{L}^2$ and $\mbox{H}^1$-errors at $t=t_n$, for $n \in [0:\texttt{N}_\texttt{T}]$,  by
\begin{equation}
	\texttt{E}_{\mbox{L}^2}(h_\ell) = \| u(t_n) - u_{h_\ell}^n \|_{\mbox{L}^2([\texttt{a}, \texttt{b}])}, \quad \text{and}
	\quad \texttt{E}_{\mbox{H}^1}(h_\ell) = \| u(t_n) - u_{h_\ell}^n \|_{\mbox{H}^1([\texttt{a}, \texttt{b}])}, ~ \text{respectively}.
\end{equation}
Furthermore, we use the following formula, to compute the  $\mbox{L}^2$- and  $\mbox{H}^1$- order of convergence,  
\begin{equation}
	\text{EOC}_{\mbox{L}^2} 
	= \frac{\log \left( \texttt{E}_{\mbox{L}^2}(h_\ell) / \texttt{E}_{\mbox{L}^2}(h_{\ell+1}) \| \right)}{\log \left(h_\ell / h_{\ell+1} \right)} \quad \text{and} \quad \text{EOC}_{\mbox{H}^1} 
	= \frac{\log \left( \texttt{E}_{\mbox{H}^1}(h_\ell) / \texttt{E}_{\mbox{H}^1}(h_{\ell+1}) \| \right)}{\log \left(h_\ell / h_{\ell+1} \right)},
\end{equation}
respectively.\smallskip\\

\smallskip
\noindent
\textit{Effect of the strain-limiting parameter $\beta$.}
The parameter $\beta>0$ determines the limiting strain
$1/\beta$ and influences the nonlinear constitutive
response. To assess the proximity of the computed strain
to its limiting value, we introduce the indicator
\begin{equation}
\eta_\beta:=\beta\max_{(x,t)\in[\texttt{a},\texttt{b}]
\times[0,\texttt{T}]}
|\partial_x y_h(x,t)|.
\end{equation}
The constitutive admissibility condition requires
$\eta_\beta<1$, with values approaching unity indicating
increasing proximity to the limiting strain.

\subsection{A comparative numerical analysis of FEM and PINNs for problem with homogeneous Dirichlet boundary conditions}\label{exmpl1}
We consider the nonlinear dynamic problem
\begin{equation*}
\rho y_{tt} -\frac{\partial}{\partial x}
\left( \frac{y_x}{\sqrt{1-\beta^2 y_x^2}} \right)=f(x,t), \qquad (x,t)\in(0,1)\times(0,T],
\label{eq:ex1_model}
\end{equation*}
subject to the homogeneous Dirichlet and initial conditions
\begin{align*}
y(0,t)&=y(1,t)=0, t\in[0,T],  \qquad  y(x,0)=y_0(x), y_t(x,0)=v_0(x),  x\in[0,1].
\end{align*}
We prescribe the manufactured solution
\begin{equation*}
y_{\mathrm{ex}}(x,t) =A\sin(\pi x)\cos(\omega t), \label{eq:ex1_exact}
\end{equation*}
where $A>0$ and $\omega>0$. The corresponding initial data are
\begin{equation*}
y_0(x)=A\sin(\pi x), \qquad v_0(x)=0. \label{eq:ex1_initial_data}
\end{equation*}
Substituting \eqref{eq:ex1_exact} into
\eqref{eq:ex1_model}, the forcing function is obtained as
\begin{equation*}
\begin{aligned}
f(x,t)={}-\rho A\omega^2\sin(\pi x)\cos(\omega t)
+\frac{A\pi^2\sin(\pi x)\cos(\omega t)}{\left[
1-\beta^2A^2\pi^2\cos^2(\pi x)\cos^2(\omega t)\right]^{3/2}}.
\end{aligned}
\label{eq:ex1_forcing}
\end{equation*}
For the numerical experiment, we choose
\begin{equation*}
\rho=1,\qquad \beta=0.25,\qquad A=0.1,\qquad\omega=\pi,\qquad T=0.25.
\end{equation*}
Since
\begin{equation*}
\max_{(x,t)\in[0,1]\times[0,T]} |\partial_x y_{\mathrm{ex}}(x,t)| =A\pi,
\end{equation*}
the exact-solution admissibility indicator satisfies
\begin{equation*}
\eta_\beta^{\mathrm{ex}}=\beta A\pi=\frac{\pi}{40} \approx0.07854<1.
\end{equation*}
Thus, the prescribed exact solution remains within the admissible strain range. \smallskip\\

\noindent
\textit{PINN approximation.}
Following Section~\ref{sec:PINN}, we employ the boundary-conforming trial function
\begin{equation*}
y_\theta(x,t) =x(1-x)\mathcal{N}_\theta(x,t), \label{eq:ex1_nn_ansatz}
\end{equation*}
where $\mathcal{N}_\theta$ is a fully connected neural network. The homogeneous Dirichlet boundary conditions precisely satisfy by exactly construction, while the initial conditions are imposed through the corresponding loss terms.

The nonlinear momentum residual is defined by
\begin{equation*}
r_\theta(x,t) = \rho(y_\theta)_{tt} -\frac{\partial}{\partial x} \left( \frac{(y_\theta)_x}
{\sqrt{\max\{ 1-\beta^2(y_\theta)_x^2, \varepsilon_{\mathrm{safe}} \}}}
\right) -f(x,t), \label{eq:ex1_residual}
\end{equation*}
where $\varepsilon_{\mathrm{safe}}>0$ is a numerical safeguard. The training objective is given by \eqref{totalloss}, including the admissibility penalty \eqref{admpen}. Network parameters are optimized using Adam followed by L-BFGS.

\noindent
\textit{Error measures.}
At the final time $t=T$, the absolute errors are defined by
\begin{align*}
e_{\mbox{L}^2} &= \left( \int_0^1 |y_\theta(x,T)-y_{\mathrm{ex}}(x,T)|^2
\,\mathrm{d}x \right)^{1/2}, \\
e_{\mbox{H}^1} &= \left( e_{\mbox{L}^2}^2
+ \int_0^1 |(y_\theta)_x(x,T) -(y_{\mathrm{ex}})_x(x,T)|^2 \,\mathrm{d}x \right)^{1/2}.
\end{align*}
The corresponding velocity and acceleration errors are evaluated by replacing $y$ with $y_t$ and $y_{tt}$, respectively.

\begin{table}[H]
\centering
\caption{Spatial convergence of the $P_1$ finite element approximation
for Example~1 at the final simulation time $t=0.25$. The time step is
fixed at $\Delta t=6.25\times10^{-4}$.}
\label{tab:ex1_fem_mesh_convergence}
\renewcommand{\arraystretch}{1.15}
\begin{tabular}{cccccccc}
\toprule
$N_e$ & DOFs & $h$ &
$\|y-y_h\|_{\mbox{L}^2}$ & EOC &
$|y-y_h|_{\mbox{H}^1}$ & EOC &
$\|y-y_h\|_{\mbox{L}^\infty}$ \\
\midrule
25  & 26  & 0.0400 &
$8.002\times10^{-4}$ & -- &
$5.697\times10^{-2}$ & -- &
$1.639\times10^{-4}$ \\

50  & 51  & 0.0200 &
$2.000\times10^{-4}$ & 2.000 &
$2.849\times10^{-2}$ & 1.000 &
$4.120\times10^{-5}$ \\

100 & 101 & 0.0100 &
$4.992\times10^{-5}$ & 2.002 &
$1.425\times10^{-2}$ & 1.000 &
$1.023\times10^{-5}$ \\

200 & 201 & 0.0050 &
$1.240\times10^{-5}$ & 2.010 &
$7.123\times10^{-3}$ & 1.000 &
$2.471\times10^{-6}$ \\

400 & 401 & 0.0025 &
$3.018\times10^{-6}$ & 2.039 &
$3.561\times10^{-3}$ & 1.000 &
$5.301\times10^{-7}$ \\
\bottomrule
\end{tabular}
\end{table}
Table~\ref{tab:ex1_fem_mesh_convergence} reports the spatial convergence of the $P_1$ finite element approximation at the fixed final time $T=0.25$. As the mesh is successively refined, the $\mathrm{L}^2$ error decreases from $8.002\times10^{-4}$ for $N_e=25$ to $3.018\times10^{-6}$ for $N_e=400$. The corresponding EOCs remain close to two, while the $\mathrm{H}^1$seminorm errors exhibit an EOC of approximately one. These results confirm the expected second-order $\mathrm{L}^2$ and first-order $\mathrm{H}^1$ spatial convergence rates for the $P_1$ finite element approximation.

\begin{table}[H]
\centering
\caption{Temporal evolution of the finite element errors for Example~1
using $N_e=200$ elements.}
\label{tab:ex1_fem_temporal_errors}
\renewcommand{\arraystretch}{1.15}
\begin{tabular}{cccc}
\toprule
$t$ &
$\|y-y_h\|_{\mbox{L}^2}$ &
$|y-y_h|_{\mbox{H}^1}$ &
$\|y-y_h\|_{\mbox{L}^\infty}$ \\
\midrule
0.00 & $1.593\times10^{-5}$ & $1.007\times10^{-2}$ & $1.225\times10^{-16}$ \\
0.05 & $1.569\times10^{-5}$ & $9.949\times10^{-3}$ & $5.406\times10^{-7}$ \\
0.10 & $1.501\times10^{-5}$ & $9.580\times10^{-3}$ & $1.221\times10^{-6}$ \\
0.15 & $1.391\times10^{-5}$ & $8.975\times10^{-3}$ & $1.374\times10^{-6}$ \\
0.20 & $1.248\times10^{-5}$ & $8.149\times10^{-3}$ & $1.791\times10^{-6}$ \\
0.25 & $1.077\times10^{-5}$ & $7.123\times10^{-3}$ & $2.607\times10^{-6}$ \\
\bottomrule
\end{tabular}
\end{table}
The evolution of the finite element errors over the simulation
interval is presented in Table~\ref{tab:ex1_fem_temporal_errors}.
For the fixed spatial and temporal discretization, the errors remain  small throughout the interval $0\leq t\leq0.25$. In particular, at $t=0.25$, the $\mbox{L}^2$ error, $\mbox{H}^1$-seminorm error, and $\mbox{L}^\infty$ error are $1.077\times10^{-5}$, $7.123\times10^{-3}$, and $2.607\times10^{-6}$, respectively.

\begin{sidewaystable}[p]
\centering
\caption{Sensitivity of the PINN approximation for Example~1 to the number of neurons per hidden layer. All networks contain four hidden layers and use the same training strategy and remaining numerical parameters. The errors are evaluated at the final simulation time $t=0.25$.}
\label{tab:ex1_pinn_width_sensitivity}
\renewcommand{\arraystretch}{1.20}
\begin{tabular}{ccccccc}
\toprule
Neurons &
Parameters &
Abs. $\mbox{L}^2$ &
Rel. $\mbox{L}^2$ &
Abs. $\mbox{H}^1$ &
Rel. $\mbox{H}^1$ &
Training time (s) \\
\midrule
20 &
1,341 &
$1.615\times10^{-6}$ &
$3.230\times10^{-6}$ &
$2.525\times10^{-5}$ &
$1.531\times10^{-5}$ &
114.22 \\

40 &
5,081 &
$1.745\times10^{-6}$ &
$3.490\times10^{-6}$ &
$3.059\times10^{-5}$ &
$1.856\times10^{-5}$ &
123.90 \\

60 &
11,221 &
$3.084\times10^{-6}$ &
$6.169\times10^{-6}$ &
$6.025\times10^{-5}$ &
$3.655\times10^{-5}$ &
105.44 \\

80 &
19,761 &
$1.020\times10^{-6}$ &
$2.040\times10^{-6}$ &
$2.338\times10^{-5}$ &
$1.418\times10^{-5}$ &
106.90 \\

100 &
30,701 &
$1.242\times10^{-6}$ &
$2.484\times10^{-6}$ &
$2.541\times10^{-5}$ &
$1.541\times10^{-5}$ &
112.68 \\

128 &
50,049 &
$1.571\times10^{-6}$ &
$3.143\times10^{-6}$ &
$3.386\times10^{-5}$ &
$2.054\times10^{-5}$ &
116.51 \\

160 &
77,921 &
$\mathbf{8.543\times10^{-7}}$ &
$\mathbf{1.709\times10^{-6}}$ &
$\mathbf{1.641\times10^{-5}}$ &
$\mathbf{9.955\times10^{-6}}$ &
168.50 \\
\bottomrule
\end{tabular}
\end{sidewaystable}
\begin{table}[htpb]
\centering
\caption{Temporal evolution of the displacement errors for the selected PINN architecture with four hidden layers and $160$ neurons per hidden
layer in Example~1.}
\label{tab:ex1_pinn_temporal_errors}
\renewcommand{\arraystretch}{1.15}
\begin{tabular}{cccccc}
\toprule
$t$ &
Abs. $\mbox{L}^2$ &
Rel. $\mbox{L}^2$ &
Abs. $\mbox{H}^1$ &
Rel. $\mbox{H}^1$ &
$\mbox{L}^\infty$ \\
\midrule
0.00 &
$0$ & $0$ & $0$ & $0$ & $0$ \\

0.05 &
$8.168\times10^{-7}$ &
$1.170\times10^{-6}$ &
$1.405\times10^{-5}$ &
$6.103\times10^{-6}$ &
$2.086\times10^{-6}$ \\

0.10 &
$1.161\times10^{-6}$ &
$1.726\times10^{-6}$ &
$1.809\times10^{-5}$ &
$8.158\times10^{-6}$ &
$2.027\times10^{-6}$ \\

0.15 &
$1.656\times10^{-6}$ &
$2.628\times10^{-6}$ &
$2.474\times10^{-5}$ &
$1.191\times10^{-5}$ &
$3.248\times10^{-6}$ \\

0.20 &
$8.822\times10^{-7}$ &
$1.542\times10^{-6}$ &
$1.506\times10^{-5}$ &
$7.987\times10^{-6}$ &
$2.205\times10^{-6}$ \\

0.25 &
$8.543\times10^{-7}$ &
$1.709\times10^{-6}$ &
$1.641\times10^{-5}$ &
$9.955\times10^{-6}$ &
$1.848\times10^{-6}$ \\
\bottomrule
\end{tabular}
\end{table}

The influence of the network width on the PINN accuracy is examined in Table~\ref{tab:ex1_pinn_width_sensitivity}. The dependence on the number of neurons is non-monotone, as is commonly observed in nonlinear neural-network optimization. Among the tested architectures, the network with $160$ neurons per hidden layer provides the smallest final-time errors, with absolute $\mbox{L}^2$ and $\mbox{H}^1$ errors of $8.543\times10^{-7}$ and $1.641\times10^{-5}$, respectively. This architecture is therefore selected for the subsequent detailed error and energy analyses.

\begin{table}[h]
\centering
\caption{Comparison of the exact and PINN mechanical energies for
Example~1 at selected time levels. The PINN results correspond to the
selected network with $160$ neurons per hidden layer.}
\label{tab:ex1_pinn_energy}
\renewcommand{\arraystretch}{1.15}
\begin{adjustbox}{max width=\textwidth}
\begin{tabular}{ccccccc}
\toprule
$t$ &
$\mathcal{K}_{\mathrm{ex}}$ &
$\mathcal{K}_{\mathrm{PINN}}$ &
$\mathcal{U}_{\mathrm{ex}}$ &
$\mathcal{U}_{\mathrm{PINN}}$ &
$\mathrm{E}_{\mathrm{ex}}$ &
Relative energy error \\
\midrule
0.00 &
0.000000 & 0.000000 &
2.868112 & 2.868112 &
2.868112 &
$0$ \\

0.05 &
0.060382 & 0.060383 &
2.784028 & 2.784030 &
2.844409 &
$1.173\times10^{-6}$ \\

0.10 &
0.235616 & 0.235617 &
2.545767 & 2.545767 &
2.781383 &
$6.000\times10^{-7}$ \\

0.15 &
0.508550 & 0.508543 &
2.189887 & 2.189888 &
2.698437 &
$2.386\times10^{-6}$ \\

0.20 &
0.852466 & 0.852468 &
1.763905 & 1.763905 &
2.616371 &
$7.290\times10^{-7}$ \\

0.25 &
1.233701 & 1.233697 &
1.316143 & 1.316144 &
2.549844 &
$9.350\times10^{-7}$ \\
\bottomrule
\end{tabular}
\end{adjustbox}
\end{table}
Having selected the $160$-neuron architecture, we next examine the
temporal behavior of the displacement error. As shown in
Table~\ref{tab:ex1_pinn_temporal_errors}, the PINN approximation
maintains small errors throughout the simulation interval. At the
final time $t=0.25$, the absolute and relative $\mbox{L}^2$ errors are
$8.543\times10^{-7}$ and $1.709\times10^{-6}$, respectively,
while the absolute $\mbox{H}^1$ error is $1.641\times10^{-5}$.

\begin{table}[htpb]
\centering
\caption{Final-time errors of the principal physical quantities for Example~1 obtained with the selected PINN architecture with four hidden layers and $160$ neurons per hidden layer at $t=0.25$.}
\label{tab:ex1_pinn_final_field_errors}
\renewcommand{\arraystretch}{1.15}
\begin{tabular}{lccc}
\toprule
Field &
Absolute $\mbox{L}^2$ error &
Relative $\mbox{L}^2$ error &
$\mbox{L}^\infty$ error \\
\midrule

Displacement $u$
& $8.543\times10^{-7}$
& $1.709\times10^{-6}$
& $1.848\times10^{-6}$ \\

Velocity $u_t$
& $2.550\times10^{-5}$
& $1.624\times10^{-5}$
& $5.728\times10^{-5}$ \\

Acceleration $u_{tt}$
& $2.572\times10^{-3}$
& $5.212\times10^{-4}$
& $4.519\times10^{-3}$ \\

Strain $\varepsilon$
& $1.639\times10^{-5}$
& $1.043\times10^{-5}$
& $3.342\times10^{-5}$ \\

Stress $\sigma$
& $2.160\times10^{-5}$
& $1.200\times10^{-5}$
& $5.341\times10^{-5}$ \\

Wave speed $c$
& $3.737\times10^{-6}$
& $3.244\times10^{-6}$
& $1.216\times10^{-5}$ \\

\bottomrule
\end{tabular}
\end{table}
For the displacement field, the corresponding absolute and relative
$\mbox{H}^1$ errors at $t=0.25$ are
$$|y-y_\theta|_{\mbox{H}^1}
=1.641\times10^{-5},\qquad\frac{|y-y_\theta|_{\mbox{H}^1}}{|y|_{\mbox{H}^1}} =9.955\times10^{-6},$$ respectively.

Finally, the physical consistency of the PINN approximation is
examined through the mechanical energy. Table~
\ref{tab:ex1_pinn_energy} compares the exact and PINN kinetic,
stored, and total mechanical energies at selected time levels.
Excellent agreement is observed throughout the simulation. In
particular, the relative total-energy error remains of order
$10^{-6}$ or smaller at all reported times, reaching
$9.350\times10^{-7}$ at $t=0.25$. This agreement provides an
additional validation of the trained PINN beyond pointwise solution
accuracy.

\begin{sidewaystable}[p]
\centering
\caption{Optimization statistics for the PINN network-width sensitivity
study in Example~1. All networks are trained using Adam followed by
L-BFGS under otherwise identical training settings.}
\label{ex1_pinn_training_statistics}
\renewcommand{\arraystretch}{1.15}
\begin{tabular}{ccccccccc}
\toprule
Neurons &
Parameters &
Adam iter. &
Adam loss &
Adam time (s) &
L-BFGS iter. &
L-BFGS loss &
L-BFGS time (s) &
Total time (s) \\
\midrule
20  & 1,341  & 10000 & $1.029\times10^{-4}$ & 96.18
    & 450 & $3.335\times10^{-7}$ & 17.78 & 114.22 \\

40  & 5,081  & 10000 & $5.227\times10^{-5}$ & 99.72
    & 600 & $3.600\times10^{-7}$ & 23.92 & 123.90 \\

60  & 11,221 & 10000 & $1.379\times10^{-5}$ & 97.34
    & 200 & $1.156\times10^{-6}$ & 7.85 & 105.44 \\

80  & 19,761 & 10000 & $3.289\times10^{-3}$ & 99.40
    & 150 & $1.064\times10^{-6}$ & 7.25 & 106.90 \\

100 & 30,701 & 10000 & $7.862\times10^{-4}$ & 101.80
    & 250 & $2.933\times10^{-7}$ & 10.63 & 112.68 \\

128 & 50,049 & 10000 & $1.037\times10^{-3}$ & 109.58
    & 150 & $5.115\times10^{-7}$ & 6.68 & 116.51 \\

160 & 77,921 & 10000 & $3.049\times10^{-5}$ & 156.99
    & 200 & $1.183\times10^{-6}$ & 11.25 & 168.50 \\
\bottomrule
\end{tabular}
\end{sidewaystable}

To assess whether the accuracy of the trained network extends beyond
the primary displacement variable, Table
\ref{tab:ex1_pinn_final_field_errors} reports the final-time errors
for the principal derived physical quantities. Small errors are
obtained for displacement, velocity, strain, stress, and wave speed.
The acceleration exhibits a comparatively larger error, which is
expected to be more sensitive to approximation errors because it
involves the second temporal derivative of the neural-network
solution.

Table \ref{ex1_pinn_training_statistics} presents the optimization statistics for the PINN network-width sensitivity study in Example~1. All networks are trained using $10,000$ Adam iterations and then follow L-BFGS optimization under otherwise identical training settings. The results show that the L-BFGS stage substantially reduces the loss obtained after Adam training for all considered network widths. In particular, the smallest final loss of $2.933\times10^{-7}$ is achieved with $100$ neurons per hidden layer, whereas the network with $128$ neurons requires the fewest L-BFGS iterations ($150$) and the shortest L-BFGS time ($6.68$ seconds). The total training time varies between $105.44$ and $168.50$ seconds, with the largest computational cost observed for the $160$-neuron network. Although increasing the network width generally increases the number of trainable parameters, neither the final optimization loss nor the training time exhibits a strictly monotonic dependence on network width. These results show the effectiveness of the combined Adam-L-BFGS optimization strategy and that network width affects both optimization performance and computational efficiency.

\begin{table}[H]
\centering
\caption{Architecture and training configuration used for the PINN
network-width sensitivity study in Example \ref{exmpl1}.}
\label{tab:ex1_pinn_configuration}
\renewcommand{\arraystretch}{1.15}
\begin{tabular}{lc}
\toprule
Quantity & Value \\
\midrule

Network inputs
& $(x,t)$ \\

Input dimension
& $2$ \\

Approximate displacement
& $y_\theta(x,t)$ \\

Output dimension
& $1$ \\

Hidden layers
& $4$ \\

Hidden-layer width
& $20,\ 40,\ 60,\ 80,\ 100,\ 128,\ 160$ \\

Activation function
& Hyperbolic tangent (\texttt{tanh}) \\

Parameter initialization
& Xavier normal \\

PINN trial function
& $\sin(\pi x)+x(1-x) \mathcal{N}_\theta(x,t)$ \\

Enforcement of boundary conditions
& Through the trial solution \\

Interior training points
& $5000$ \\

Adam iterations
& $10000$ \\

Adam learning rate
& $10^{-3}$ \\

L-BFGS maximum iterations
& $1000$ \\

Optimization strategy
& Adam followed by L-BFGS \\

Random seed
& $1234$ \\

Computational device
& Apple MPS \\

Final simulation time
& $T=0.25$ \\

Evaluation time spacing
& $\Delta t_{\mathrm{eval}}=0.05$ \\

Spatial evaluation points
& $401$ \\

\bottomrule
\end{tabular}
\end{table}

The architecture and training parameters used in the network-width sensitivity study are summarized in Table~\ref{tab:ex1_pinn_configuration}. All configurations employ four hidden layers with varying numbers of neurons per layer, hyperbolic tangent activation functions, and Xavier-normal initialization. The Dirichlet boundary conditions used exactly through the trial solution, whereas the initial conditions are incorporated through the corresponding loss terms. The network parameters are optimized using Adam followed by L-BFGS. Based on the
network-width sensitivity results, we select $160$ neurons per hidden layer for the subsequent error and energy analyses.

\begin{sidewaystable}[p]
\centering
\caption{Sensitivity of the PINN approximation for Example~1 to the
number of neurons per hidden layer. All networks contain four hidden
layers and are trained using the same collocation points, optimization
strategy, and stopping criteria. The errors are evaluated at the final
simulation time $t=0.25$.}
\label{ex1pinn_width_sensitivity}
\renewcommand{\arraystretch}{1.2}
\begin{tabular}{ccccccc}
\toprule
Neurons &
Trainable parameters &
Absolute $\mbox{L}^2$ error &
Relative $\mbox{L}^2$ error &
Absolute $\mbox{H}^1$ error &
Relative $\mbox{H}^1$ error &
Training time (s) \\
\midrule

20 &
1,341 &
$1.615\times10^{-6}$ &
$3.230\times10^{-6}$ &
$2.525\times10^{-5}$ &
$1.531\times10^{-5}$ &
114.22 \\

40 &
5,081 &
$1.745\times10^{-6}$ &
$3.490\times10^{-6}$ &
$3.059\times10^{-5}$ &
$1.856\times10^{-5}$ &
123.90 \\

60 &
11,221 &
$3.084\times10^{-6}$ &
$6.169\times10^{-6}$ &
$6.025\times10^{-5}$ &
$3.655\times10^{-5}$ &
105.44 \\

80 &
19,761 &
$1.020\times10^{-6}$ &
$2.040\times10^{-6}$ &
$2.338\times10^{-5}$ &
$1.418\times10^{-5}$ &
106.90 \\

100 &
30,701 &
$1.242\times10^{-6}$ &
$2.484\times10^{-6}$ &
$2.541\times10^{-5}$ &
$1.541\times10^{-5}$ &
112.68 \\

128 &
50,049 &
$1.571\times10^{-6}$ &
$3.143\times10^{-6}$ &
$3.386\times10^{-5}$ &
$2.054\times10^{-5}$ &
116.51 \\

160 &
77,921 &
$\mathbf{8.543\times10^{-7}}$ &
$\mathbf{1.709\times10^{-6}}$ &
$\mathbf{1.641\times10^{-5}}$ &
$\mathbf{9.955\times10^{-6}}$ &
168.50 \\

\bottomrule
\end{tabular}
\end{sidewaystable}

Table~\ref{ex1pinn_width_sensitivity} investigates the
sensitivity of the PINN approximation to the number of
neurons per hidden layer for Example~1. All networks
consist of four hidden layers and are trained using
the same collocation points, optimization strategy,
and stopping criteria, with the errors evaluated at
the final simulation time $t=0.25$. The results
indicate that the approximation accuracy does not
improve monotonically with increasing network width.
In particular, increasing the number of neurons
from $20$ to $160$ reduces the absolute $L^2$-error
from $1.615\times10^{-6}$ to $8.543\times10^{-7}$,
while the absolute $H^1$-error decreases from
$2.525\times10^{-5}$ to $1.641\times10^{-5}$.
The network with $160$ neurons per hidden layer
achieves the smallest errors among the configurations
considered, although its training time increases to
$168.50$ seconds, compared with $114.22$ seconds
for the $20$-neuron network. The experimental results demonstrate that the approximation accuracy can be improved by increasing the network capacity, but the improvements are not monotonous and are associated with increased computational costs. The results show that the PINN approximation is robust to the width of the network and draw attention to the trade-off between accuracy and computational cost.

\begin{figure}[htpb]
    \centering   \includegraphics[width=0.48\linewidth, height=0.25\textheight]{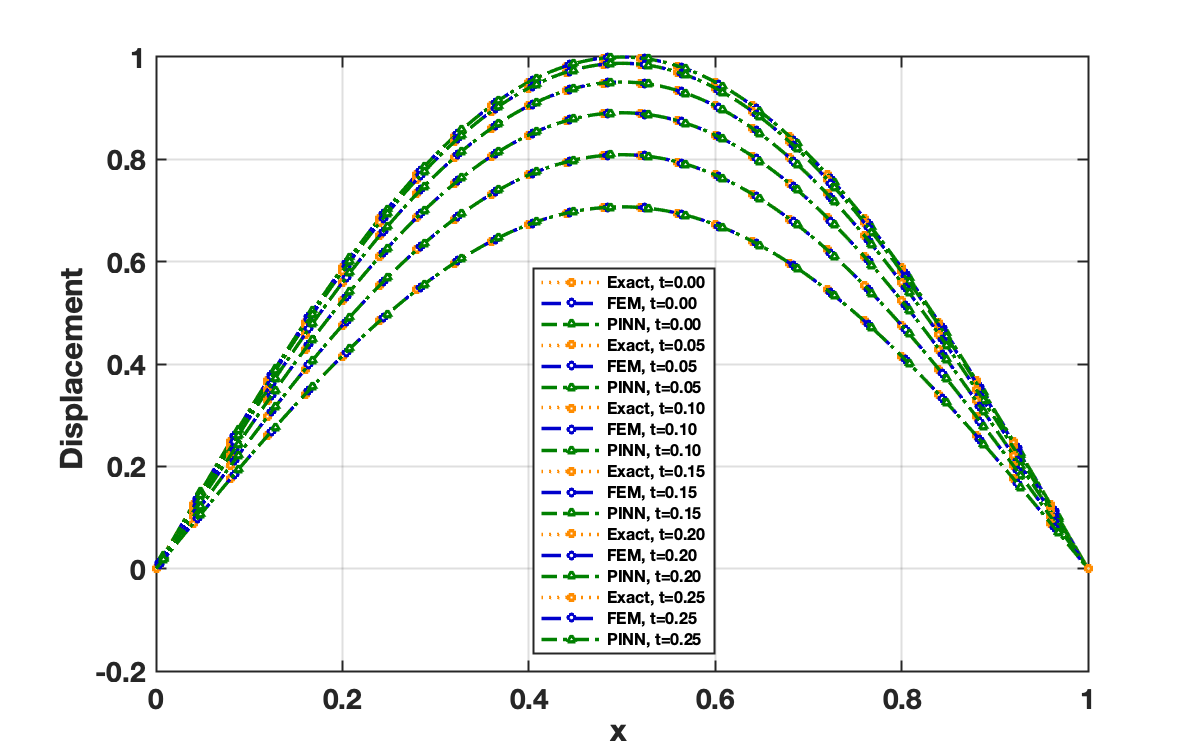}
    \hfill
   \includegraphics[width=0.48\linewidth, height=0.25\textheight]{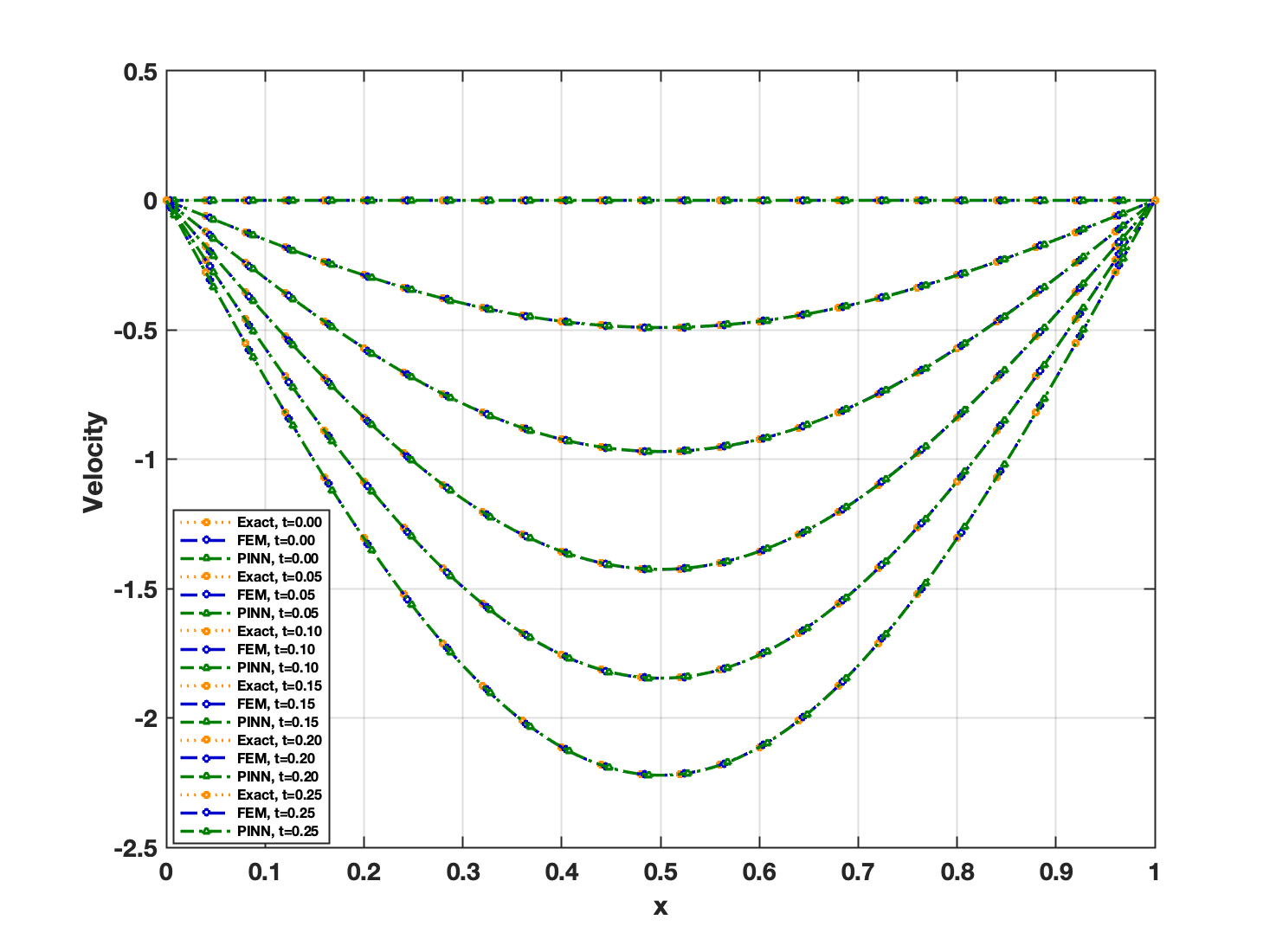}
    \caption{Displacement and Velocity.}
    \label{DisVelo}
\end{figure}

\begin{figure}[htpb]
    \centering   \includegraphics[width=0.48\linewidth, height=0.25\textheight]{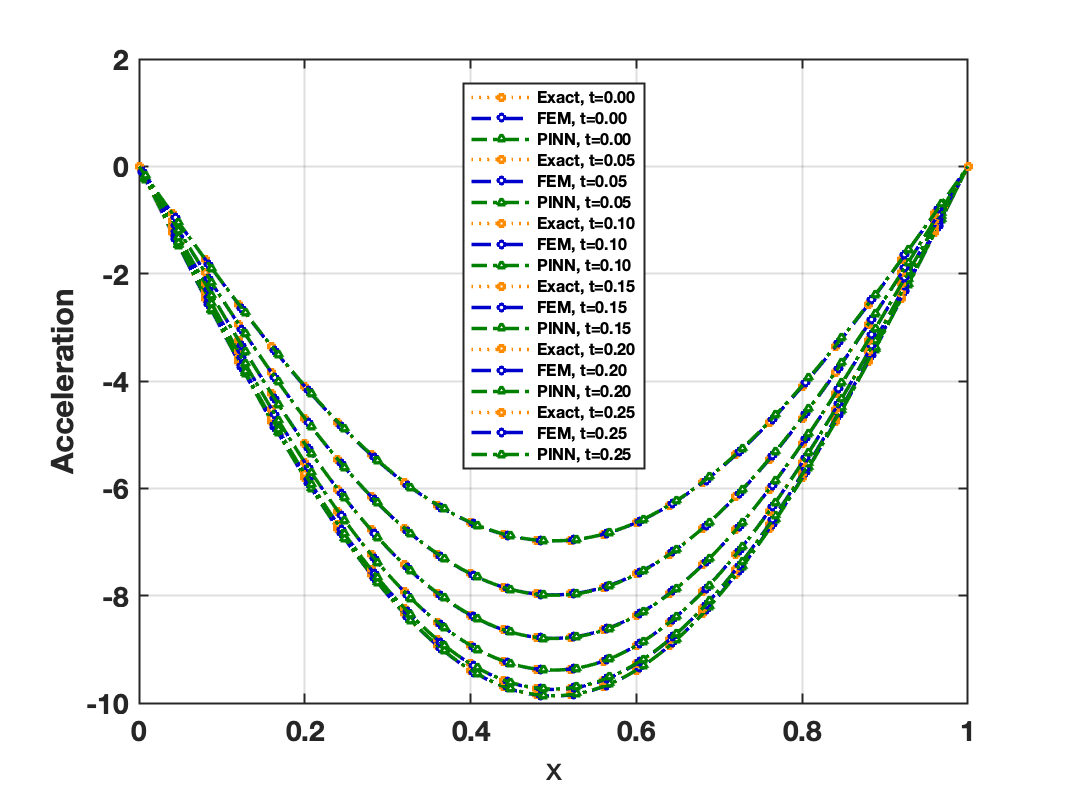}
    \hfill
   \includegraphics[width=0.48\linewidth, height=0.25\textheight]{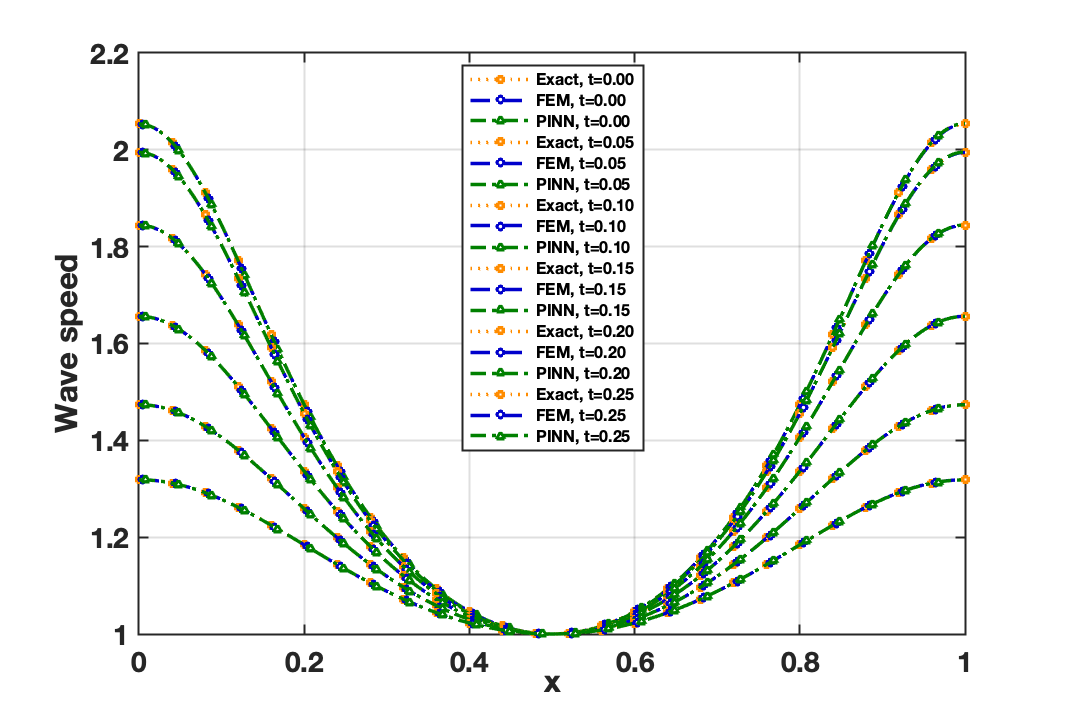}
    \caption{Acceleration and Wave Speed.}
    \label{AccWave}
\end{figure}

Figures~\ref{DisVelo}--\ref{AccWave} show the reliable FEM and PINN solutions at the specified temporal points $t=0,0.05,0.10,0.15,0.20$, and $0.25$. The displacement profiles are symmetric about $x=0.5$. The amplitude decays with time. The velocity and acceleration profiles are negative inside and reach their maximum magnitudes close to the center of the domain.
The wave speed exhibits a different spatial behavior, attaining its minimum near $x=0.5$ and increasing toward the boundaries, consistent with its nonlinear dependence on the strain. Overall, the close agreement among the exact, FEM, and PINN profiles indicates that both numerical methods accurately reproduce the displacement, its temporal derivatives, and the strain-dependent wave speed.

\begin{figure}[htpb]
    \centering   \includegraphics[width=0.48\linewidth, height=0.25\textheight]{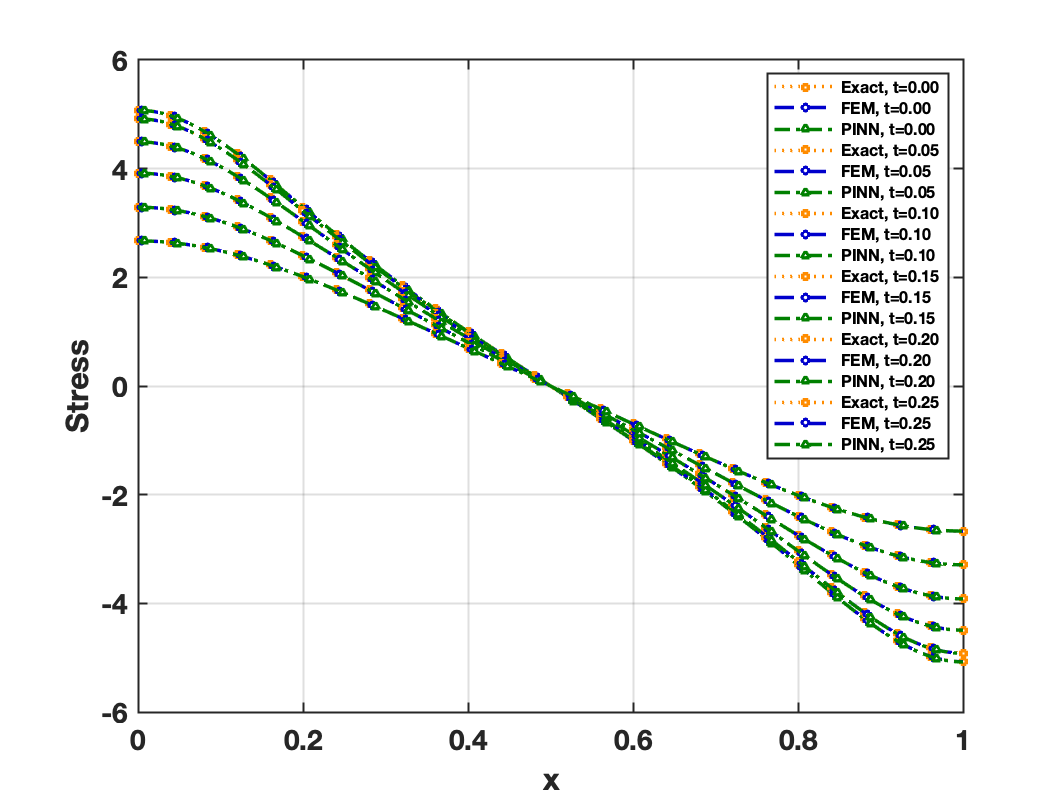}
    \hfill
   \includegraphics[width=0.48\linewidth, height=0.25\textheight]{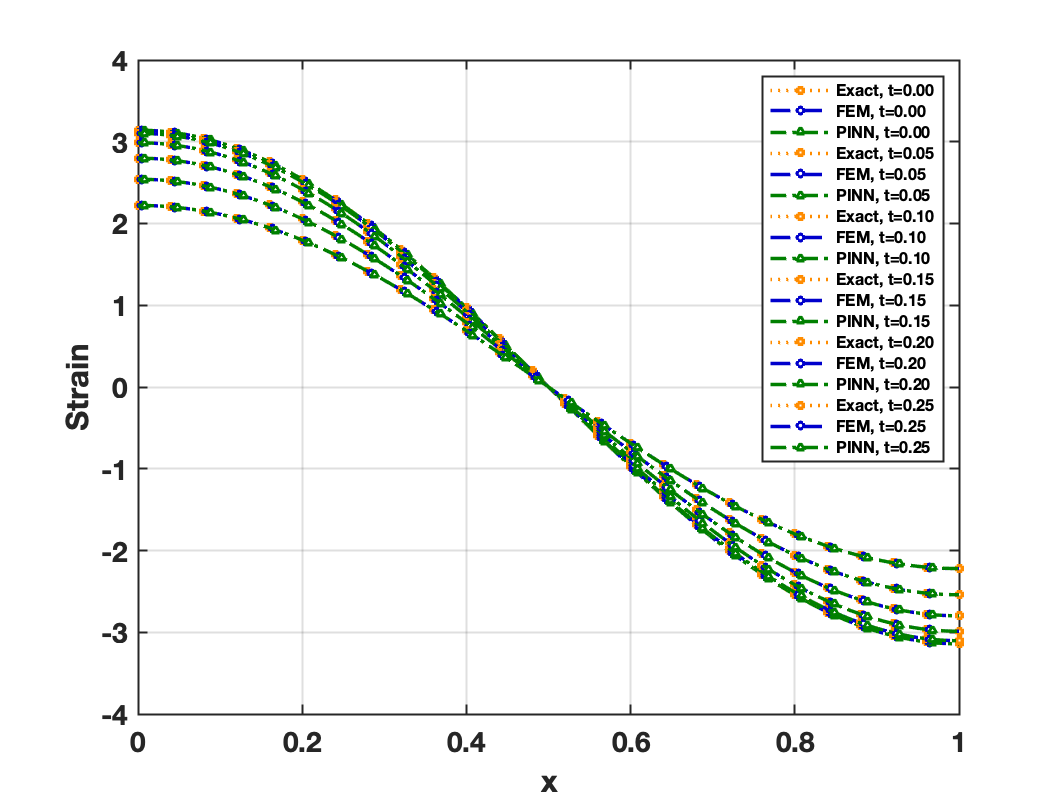}
    \caption{Stress and Strain.}
    \label{StressStrainex1}
\end{figure}

Figure~\ref{StressStrainex1} compares the stress and
strain profiles obtained from the exact, FEM, and PINN
solutions. Both quantities decrease spatially from
positive to negative values, vanishing at $x=0.5$,
while their magnitudes decrease with time.
The close agreement among the profiles indicates
that both numerical methods accurately approximate
the strain and nonlinear constitutive response.
\begin{figure}[htpb]
    \centering   \includegraphics[width=0.48\linewidth, height=0.25\textheight]{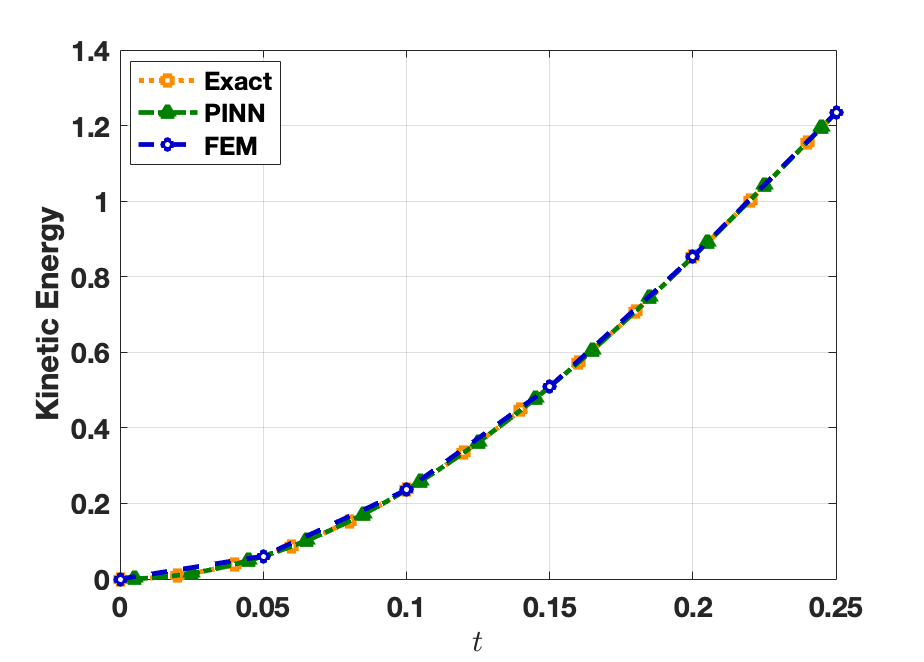}
    \hfill
   \includegraphics[width=0.48\linewidth, height=0.25\textheight]{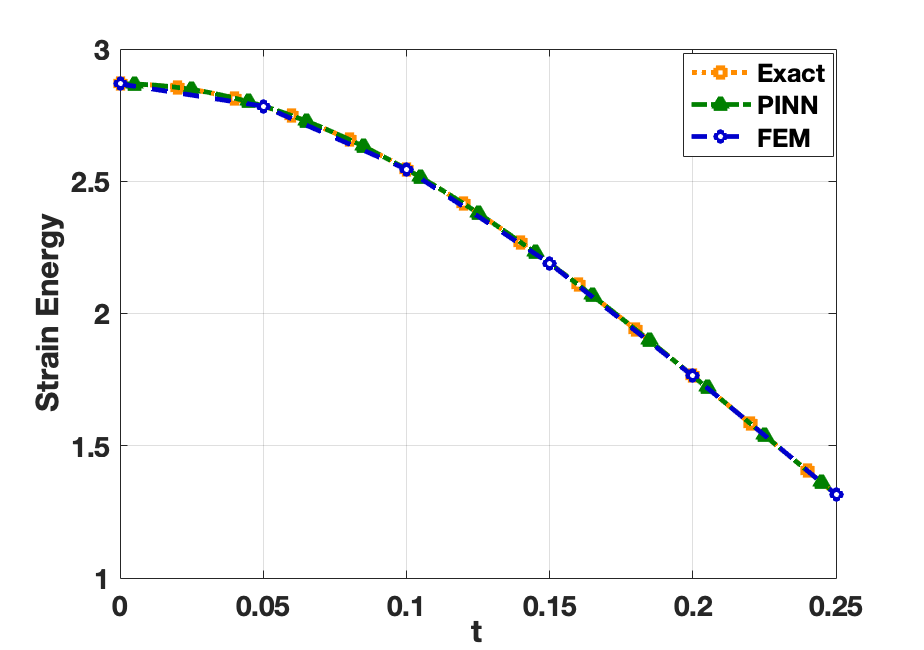}
    \caption{Kinetic Energy and Strain Energy.}
    \label{KEStex1}
\end{figure}
\begin{figure}[htpb]
    \centering   \includegraphics[width=0.8\linewidth, height=0.25\textheight]{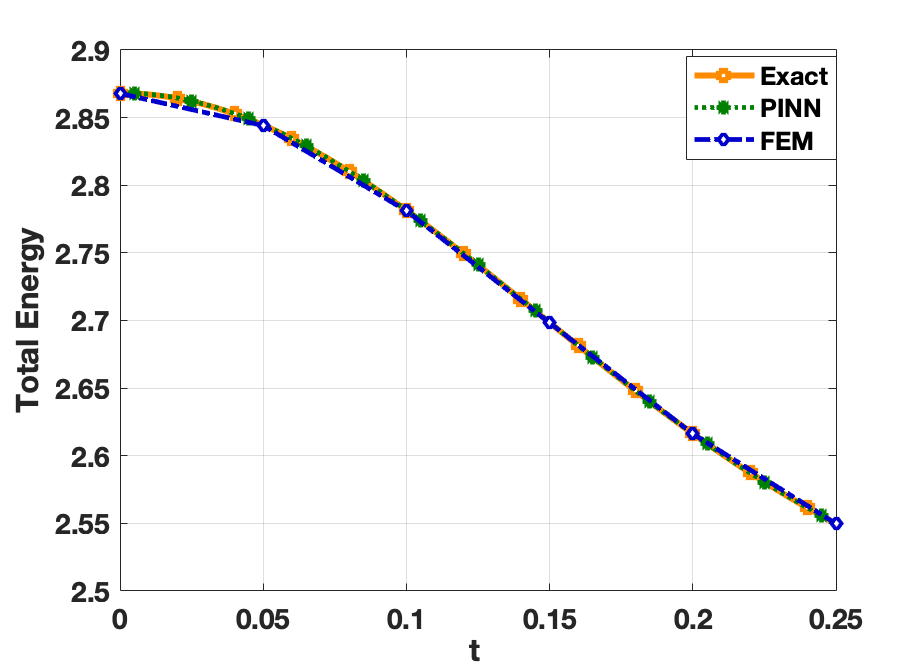}
    \caption{Total Energy.}
    \label{TeLhex1}
\end{figure}

Figure~\ref{KEStex1} presents the evolution of the
kinetic and strain energies. The kinetic energy
increases with time, whereas the strain energy
decreases. The close agreement among the exact,
FEM, and PINN energy curves provides an additional
assessment of the accuracy of both numerical methods.

Figure~\ref{TeLhex1} depicts the time evolution of the total energy and the training-loss trajectory of the PINN. The total energy decreases slowly in the considered time interval from about $2.87$ at $t=0$ to $2.55$ at $t=0.25$. The graphs from the exact, FEM, and PINN methods are almost identical for the whole simulation time, which means that both numerical methods are capable of capturing the general energy dynamics of the system very well. In particular we have $\mathrm{E}_{\mathrm{tot}}^{\mathrm{FEM}} \approx \mathrm{E}_{\mathrm{tot}}^{\mathrm{PINN}} \approx \mathrm{E}_{\mathrm{tot}}^{\mathrm{exact}}$. This provides a global validation as a complement to the local validation of displacement, velocity, strain, and stress.

\begin{figure}[H]
    \centering   \includegraphics[width=0.48\linewidth, height=0.25\textheight]{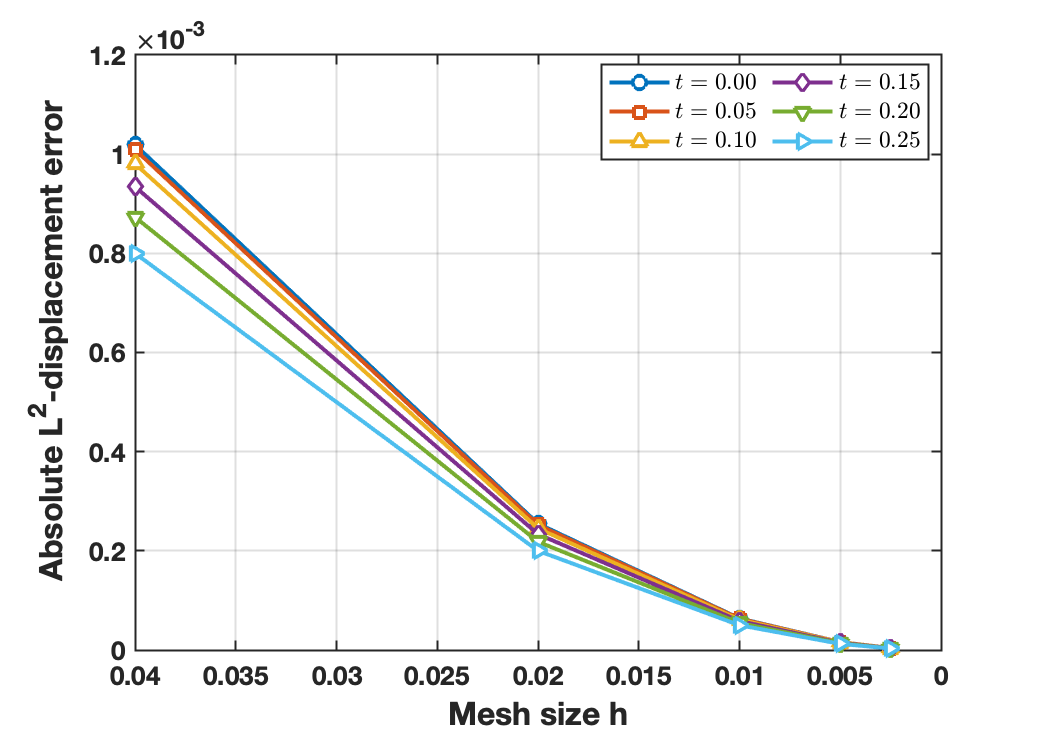}
    \hfill
   \includegraphics[width=0.48\linewidth, height=0.25\textheight]{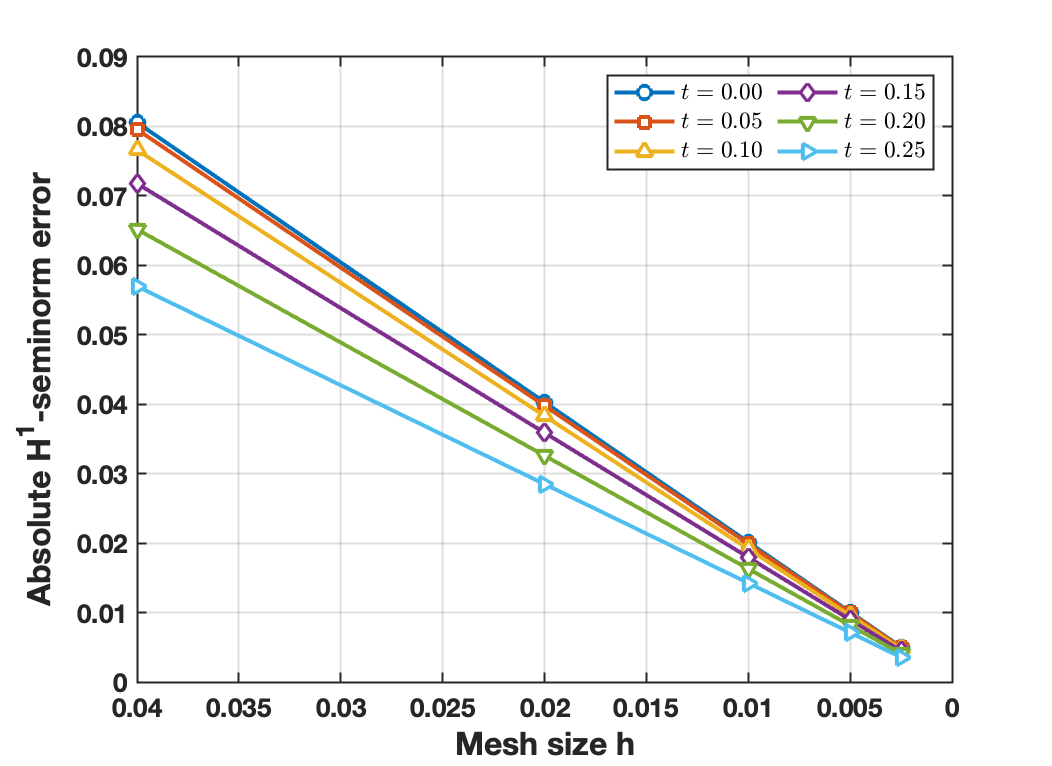}
    \caption{Absolute $\mbox{L}^2$ and $\mbox{H}^1$-errors.}
    \label{L2H1errex1}
\end{figure}

Figure~\ref{L2H1errex1} displays the absolute errors in the $\mbox{L}^2$-displacement and $\mbox{H}^1$-seminorm at the time levels $t=0,\,0.05,\,0.10,\,0.15,\,0.20$ and $0.25$ for different mesh sizes. In both cases the errors decrease monotonically with the refinement of the mesh, which indicates the convergence of the FEM approximation. The $\mbox{L}^2$-error diminishes more swiftly in relation to the mesh size compared to the $\mbox{H}^1$-seminorm error. Moreover, the same degradation patterns are observed at all temporal stages studied, which means that the spatial accuracy of the method is maintained over the whole simulated period.

\begin{figure}[htpb]
    \centering   \includegraphics[width=0.48\linewidth, height=0.25\textheight]{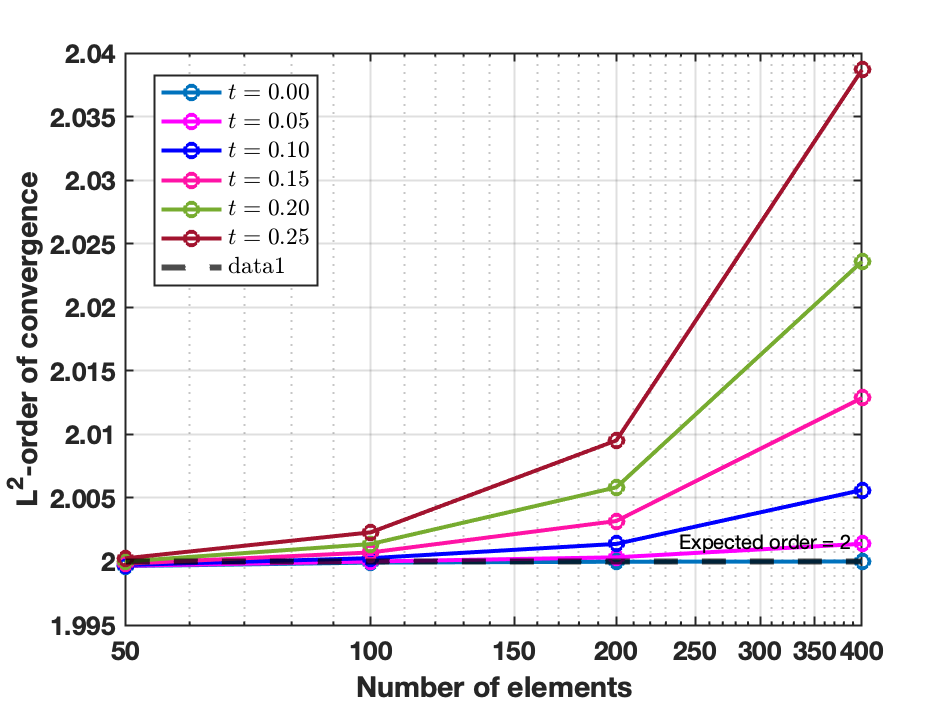}
    \hfill
   \includegraphics[width=0.48\linewidth, height=0.25\textheight]{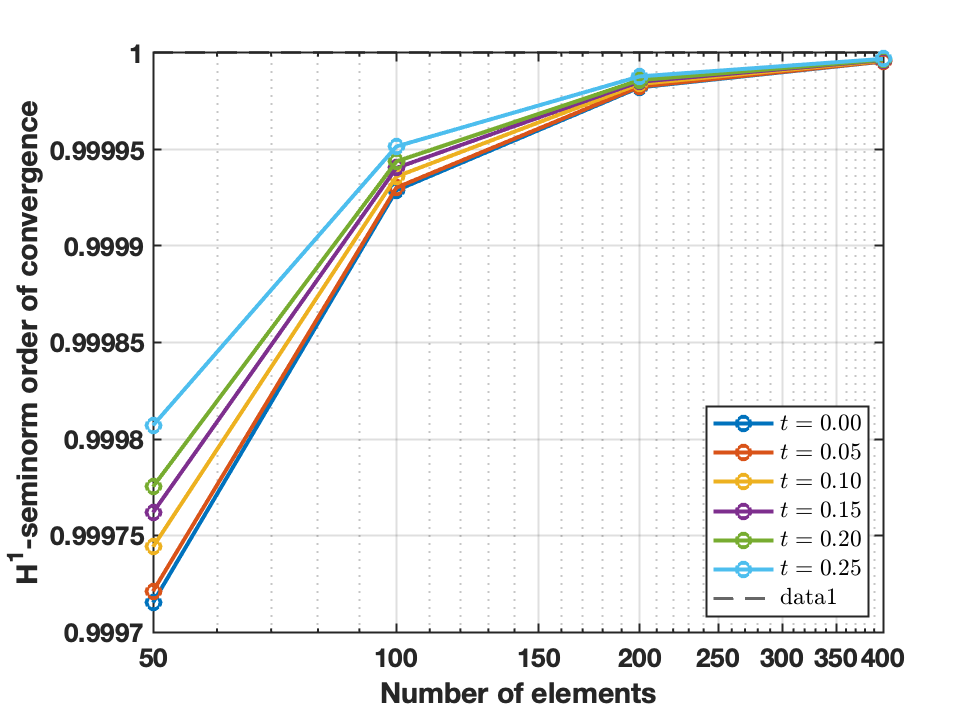}
    \caption{$\mbox{L}^2$ and $\mbox{H}^1$-order of convergence.}
    \label{L2H1conex1}
\end{figure}

Figures~\ref{L2H1errex1}--\ref{L2H1conex1} depict the spatial convergence of the $P_1$ finite element approximation at the designated temporal intervals. The $\mbox{L}^2$-displacement and $\mbox{H}^1$-seminorm inaccuracies diminish uniformly with mesh refinement, exhibiting experimentally determined rates of convergence that fulfilll the following equation.The estimated order of convergence in the $\mbox{L}^2$-norm is around $2$, whereas in the $\mbox{H}^1$-norm, it is approximately $1$. These results are consistent with the expected spatial approximation properties of piecewise linear finite elements and agree with the numerical results shown in Table~\ref{tab:ex1_fem_mesh_convergence}.

\begin{figure}[H]
    \centering   \includegraphics[width=0.48\linewidth, height=0.25\textheight]{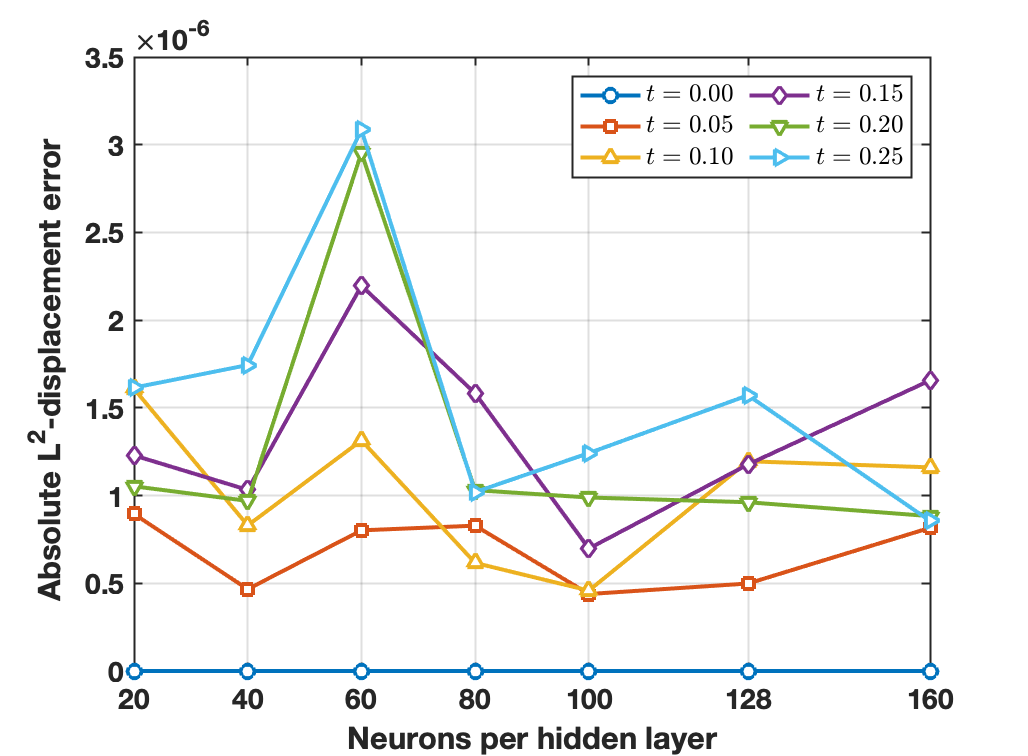}
    \hfill
   \includegraphics[width=0.48\linewidth, height=0.25\textheight]{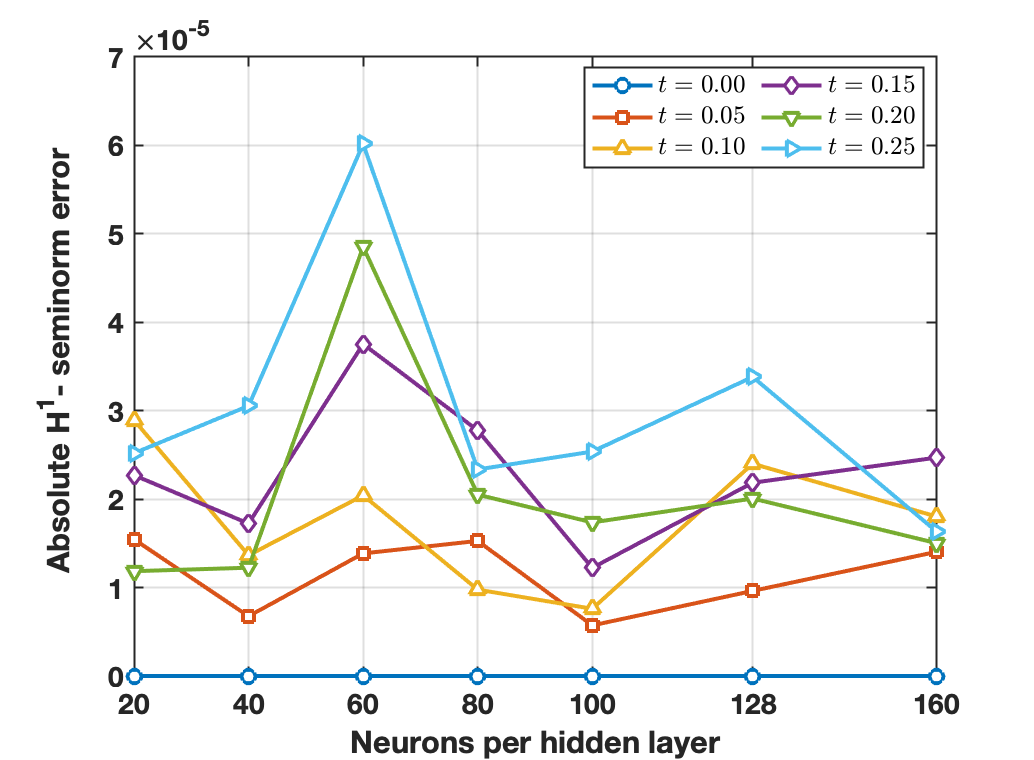}
    \caption{PINN width sensitivity.}
    \label{Ex1H1NSens}
\end{figure}

Figure~\ref{Ex1H1NSens} shows the sensitivity of the PINN approximation to the neuron count inside each hidden layer. The total $\mbox{L}^2$-displacement and $\mbox{H}^1$-seminorm inaccuracies are documented for network widths of $20$, $40$, $60$, $80$, $100$, $128$, and $160$ for the specified time intervals $t=0$, $0.05$, $0.10$, $0.15$, $0.20$, and $0.25$. The inaccuracies persist mostly at magnitudes of $10^{-6}$ and $10^{-5}$, respectively, across the examined network configurations. However, increasing the width of the network does not necessarily lead to a monotonic decrease of either error metric, perhaps due to the effect of network initialization and the nonconvex nature of the optimization problem. These results show that just increasing the capacity of the network does not necessarily improve the approximation accuracy.
\begin{figure}[H]
    \centering   \includegraphics[width=1.0\linewidth, height=0.25\textheight]{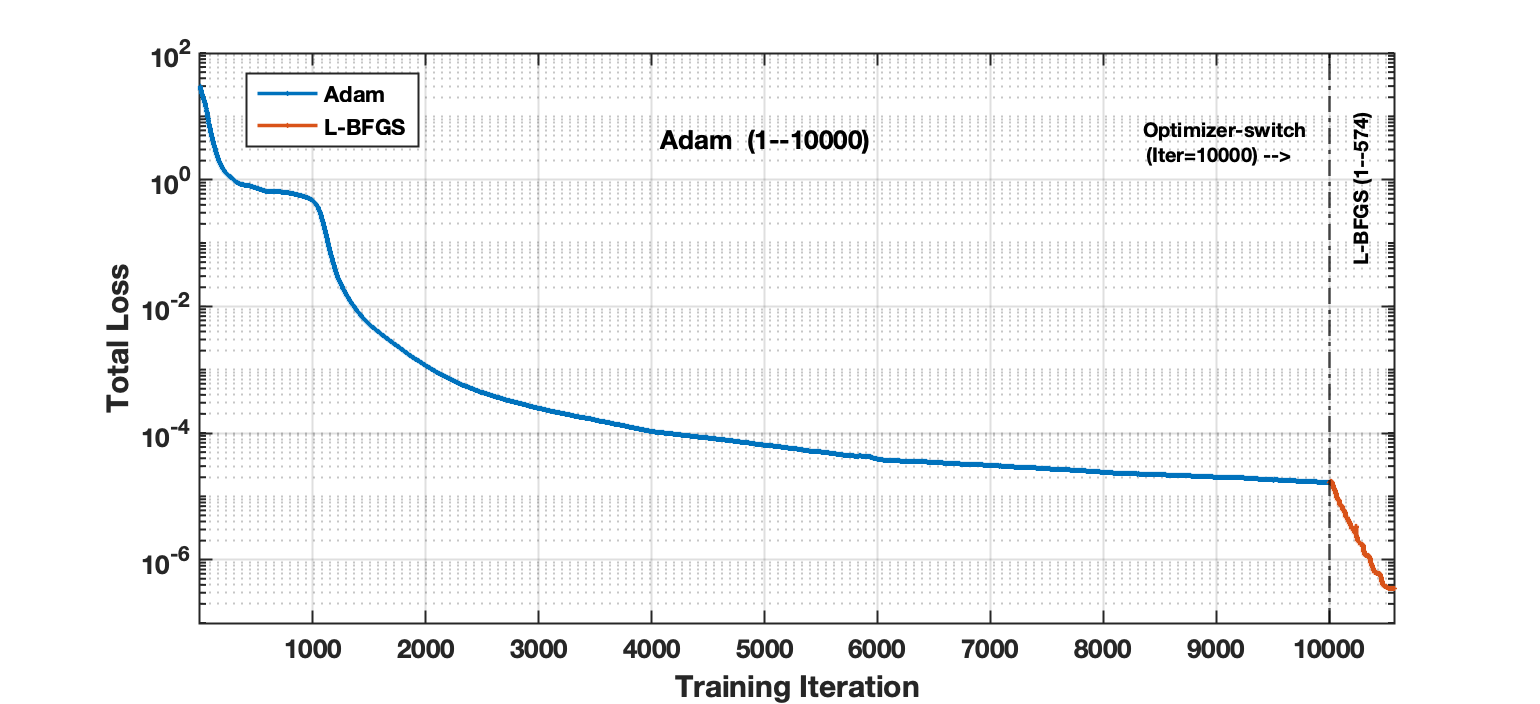}
    \caption{Evolution of the total PINN training loss during Adam and L-BFGS optimization}
    \label{HomTLossEx1}
\end{figure}

Figure~\ref{HomTLossEx1} displays the PINN training-loss history on a logarithmic scale. The total loss decreases substantially during the Adam optimization and is further reduced during the subsequent L-BFGS refinement. After $10,000$ Adam iterations, the total loss reaches $1.204719\times10^{-5}$. The next stage of L-BFGS, with more $574$ recorded loss evaluations, decreases the loss to $5.482516\times 10^{-7}$, corresponding to an additional decrease by a factor of about $21.97$. These results demonstrate the efficiency of the Adam-L-BFGS combined optimization strategy in minimizing the training loss.

To summarize, the numerical results of Example \ref{exmpl1} show a great agreement between the exact, FEM and PINN solutions. The FEM shows the expected spatial convergence rates while the PINN is able to accurately recover the displacement, temporal derivatives of the displacement and the nonlinear constitutive response. The equality of the mechanical energies shows the accuracy of the two techniques for the smooth-built solution.

\subsection{PINN and Finite Element Approximations  for Non-Homogeneous Dirichlet  Boundary} \label{exmple2}
We consider the nonlinear hyperbolic problem on
$\Omega_{\texttt{T}}=(0,1)\times(0,\texttt{T})$:
\begin{equation*}\label{eq:ex-pde}
\partial_{tt}y(x,t)
-\partial_x\left(
\frac{\partial_x y(x,t)}
{\left[1-\beta^2|\partial_x y(x,t)|^2\right]^{1/2}}
\right)
=f(x,t),
\qquad (x,t)\in\Omega_{\texttt{T}},
\end{equation*}
subject to the nonhomogeneous Dirichlet boundary conditions
\begin{equation*}\label{eq:ex-bc}
y(0,t)=0,\qquad y(1,t)=\psi(t), \qquad t\in(0,\texttt{T}),
\end{equation*}
and initial conditions
\begin{equation*}\label{eq:ex-ic}
y(x,0)=\Phi_1(x),\qquad y_t(x,0)=\Phi_2(x), \qquad x\in(0,1).
\end{equation*}

We prescribe the manufactured solution
\begin{equation*}\label{eq:ex-uex}
y_{\mathrm{ex}}(x,t) =xt+\sin(\pi x)\cos(\pi t).
\end{equation*}
The corresponding boundary and initial data are
$$\psi(t)=t,\qquad \Phi_1(x)=\sin(\pi x),\qquad \Phi_2(x)=x.$$
The forcing function is obtained by substituting
\eqref{eq:ex-uex} into \eqref{eq:ex-pde}:
\begin{equation*}\label{eq:ex-f}
f(x,t)=\partial_{tt}y_{\mathrm{ex}}(x,t)-\partial_x\left(\frac{\partial_x y_{\mathrm{ex}}(x,t)}{\left[1-\beta^2|\partial_x y_{\mathrm{ex}}(x,t)|^2\right]^{1/2}}\right).
\end{equation*}

To deal with nonhomogeneous boundary conditions,  we define the lifting function as $\tilde{\Psi}(x,t)=x\psi(t)=xt.$ The transformed variable $w=y-\tilde{\Psi}$ satisfies $w(0,t)=w(1,t)=0$, with the exact transformed solution $w_{\mathrm{ex}}(x,t)=\sin(\pi x)\cos(\pi t).$ For the prescribed exact solution $\partial_x y_{\mathrm{ex}}(x,t) =t+\pi\cos(\pi x)\cos(\pi t).$ Consequently, for $\beta=0.25$ and $\texttt{T}=0.25$, the exact-solution admissibility indicator satisfies
\begin{equation*}
\eta_\beta^{\mathrm{ex}} =\beta \operatorname*\max_{(x,t)\in[0,1]\times[0,\texttt{T}]}
|\partial_x y_{\mathrm{ex}}(x,t)| =\frac{\pi+0.25}{4} \approx0.8479<1.
\end{equation*}
As a result, the specified precise solution stays within the acceptable strain range.

The spatial convergence of the $P_1$ finite element approximation at $t=0.25$ for the fixed time step $\Delta t=6.25\times10^{-4}$ is shown in Table~\ref{tab:ex2_fem_spatial_convergence}. As the number of elements increases from $N_e=25$ to $N_e=400$, the $\mbox{L}^2$ error decreases from $7.980\times10^{-4}$ to $3.000\times10^{-6}$, while the $\mbox{H}^1$-seminorm error decreases from $5.6972\times10^{-2}$ to $3.5610\times10^{-3}$. The corresponding experimental orders of convergence are approximately two in the $\mbox{L}^2$ norm and one in the $\mbox{H}^1$ seminorm, consistent with the theoretical convergence rates of the $P_1$ finite element method. A similar reduction is observed in the $\mbox{L}^\infty$ error, which decreases from $1.8083\times10^{-4}$ to $5.9817\times10^{-7}$.

\begin{table}[htbp]
	\centering
	\caption{Spatial convergence of the $P_1$ finite element approximation
		for Example~2 at $t=0.25$ with fixed time step
		$\Delta t=6.25\times10^{-4}$.}
	\label{tab:ex2_fem_spatial_convergence}
	\begin{tabular}{cccccccc}
		\toprule
		$N_e$ &
		DOFs &
		$h$ &
		$\|u-u_h\|_{L^2}$ &
		EOC &
		$|u-u_h|_{H^1}$ &
		EOC &
		$\|u-u_h\|_{L^\infty}$ \\
		\midrule
		
		25 &
		26 &
		0.0400 &
		$7.980\times10^{-4}$ &
		-- &
		$5.6972\times10^{-2}$ &
		-- &
		$1.8083\times10^{-4}$ \\
		
		50 &
		51 &
		0.0200 &
		$2.000\times10^{-4}$ &
		1.996 &
		$2.8490\times10^{-2}$ &
		1.000 &
		$4.5661\times10^{-5}$ \\
		
		100 &
		101 &
		0.0100 &
		$5.000\times10^{-5}$ &
		2.000 &
		$1.4245\times10^{-2}$ &
		1.000 &
		$1.1338\times10^{-5}$ \\
		
		200 &
		201 &
		0.0050 &
		$1.200\times10^{-5}$ &
		2.059 &
		$7.1230\times10^{-3}$ &
		1.000 &
		$2.7459\times10^{-6}$ \\
		
		400 &
		401 &
		0.0025 &
		$3.000\times10^{-6}$ &
		2.000 &
		$3.5610\times10^{-3}$ &
		1.000 &
		$5.9817\times10^{-7}$ \\
		
		\bottomrule
	\end{tabular}
\end{table}

Furthermore, Table~\ref{tab:ex2_fem_temporal_errors} presents the temporal evolution of the errors for $N_e=100$ and $\Delta t=2.5\times10^{-3}$. Over the interval $0\leq t\leq0.25$, the $\mbox{L}^2$ and $\mbox{H}^1$-seminorm errors decrease from $1.593\times10^{-5}$ and $1.007\times10^{-2}$ to $1.077\times10^{-5}$ and $7.123\times10^{-3}$, respectively, while the $\mbox{L}^\infty$ error remains of order $10^{-6}$ at the positive evaluation times. These results demonstrate the expected spatial convergence and consistently small temporal errors of the finite element approximation used for comparison with the PINN solution.
\begin{table}[h!]
	\centering
	\caption{Temporal evolution of the finite element errors 
	using $N_e=100$ elements.} 
	\label{tab:ex2_fem_temporal_errors}
	\renewcommand{\arraystretch}{1.15}
	\begin{tabular}{cccc}
		\toprule
		$t$ &
		$\|u-u_h\|_{\mbox{L}^2}$ &
		$|u-u_h|_{\mbox{H}^1}$ &
		$\|u-u_h\|_{\mbox{L}^\infty}$ \\
		\midrule
		0.00 & $1.593\times10^{-5}$ & $1.007\times10^{-2}$ & $1.225\times10^{-16}$ \\
		0.05 & $1.569\times10^{-5}$ & $9.949\times10^{-3}$ & $5.562\times10^{-7}$ \\
		0.10 & $1.501\times10^{-5}$ & $9.580\times10^{-3}$ & $1.234\times10^{-6}$ \\
		0.15 & $1.391\times10^{-5}$ & $8.975\times10^{-3}$ & $1.421\times10^{-6}$ \\
		0.20 & $1.248\times10^{-5}$ & $8.149\times10^{-3}$ & $1.952\times10^{-6}$ \\
		0.25 & $1.077\times10^{-5}$ & $7.123\times10^{-3}$ & $2.696\times10^{-6}$ \\
		\bottomrule
	\end{tabular}
\end{table}

\begin{table}[h!]
	\centering
	\caption{PINN architecture and training parameters for Example~2.}
	\label{tab:ex2_pinn_configuration}
	\renewcommand{\arraystretch}{1.13}
	\begin{tabular}{ll}
		\toprule
		Quantity & Value \\
		\midrule
		Input variables & $(x,t)$ \\
		Hidden layers & $4$ \\
		Neurons per hidden layer & $64$ \\
		Activation function & Hyperbolic tangent (\texttt{tanh}) \\
		Weight initialization & Xavier \\
		Trial solution &
		$y_\theta(x,t)=xt+\sin(\pi x)
		+t^2x(1-x)N_\theta(x,t)$ \\
		Interior collocation points & $4000$ \\
		Initial points & $512$ \\
		Adam iterations & $10000$ \\
		Adam learning rate & $10^{-3}$ \\
		Maximum L-BFGS iterations & $1000$ \\
		Actual L-BFGS iterations & $707$ \\
		Loss weights &
		$\lambda_r=1,\;
		\lambda_y=100,\;
		\lambda_v=100,\;
		\lambda_{\rm adm}=10$ \\
		Random seed & $1234$ \\
		Computational device & Apple MPS \\
		Final time & $\texttt{T}=0.25$ \\
		Evaluation spacing & $\Delta t_{\rm eval}=0.05$ \\
		Spatial evaluation points & $401$ \\
		\bottomrule
	\end{tabular}
\end{table}


\begin{sidewaystable}[htpb]
	\centering
	\caption{Sensitivity of the PINN approximation for Example~2 to the
	number of neurons per hidden layer. All networks consist of four hidden
	layers and are trained using the same collocation-point set,
	optimization strategy, and stopping criteria. The errors are evaluated
	at the final simulation time $t=0.25$.}
	\label{tab:ex2_neuron_sensitivity}
	\renewcommand{\arraystretch}{1.20}

	\begin{tabular}{ccccccc}
		\toprule
		Neurons &
		Trainable parameters &
		Absolute $\mbox{L}^2$ error &
		Relative $\mbox{L}^2$ error &
		Absolute $\mbox{H}^1$ error &
		Relative $\mbox{H}^1$ error &
		Training time (s) \\
		\midrule
		
		20 & 1,341 &
		$3.280\times10^{-6}$ &
		$5.298\times10^{-6}$ &
		$4.266\times10^{-5}$ &
		$2.499\times10^{-5}$ &
		117.81 \\
		
		40 & 5,081 &
		$2.225\times10^{-6}$ &
		$3.593\times10^{-6}$ &
		$3.990\times10^{-5}$ &
		$2.338\times10^{-5}$ &
		105.90 \\
		
		\textbf{60} & \textbf{11,221} &
		$\mathbf{1.091\times10^{-6}}$ &
		$\mathbf{1.762\times10^{-6}}$ &
		$\mathbf{2.314\times10^{-5}}$ &
		$\mathbf{1.356\times10^{-5}}$ &
		109.72 \\
		
		80 & 19,761 &
		$1.402\times10^{-6}$ &
		$2.265\times10^{-6}$ &
		$2.812\times10^{-5}$ &
		$1.647\times10^{-5}$ &
		107.21 \\
		
		100 & 30,701 &
		$1.557\times10^{-6}$ &
		$2.514\times10^{-6}$ &
		$2.613\times10^{-5}$ &
		$1.531\times10^{-5}$ &
		102.85 \\
		
		128 & 50,049 &
		$1.848\times10^{-6}$ &
		$2.984\times10^{-6}$ &
		$3.699\times10^{-5}$ &
		$2.167\times10^{-5}$ &
		107.27 \\
		
		160 & 77,921 &
		$1.721\times10^{-6}$ &
		$2.779\times10^{-6}$ &
		$3.553\times10^{-5}$ &
		$2.081\times10^{-5}$ &
		117.54 \\
		
		\bottomrule
	\end{tabular}
\end{sidewaystable}

\begin{sidewaystable}[htpb]
	\centering
	\caption{Sensitivity of the PINN approximation for Example~2 to the
	number of interior collocation points $N_r$. The network architecture,
	optimizer settings, random seed, and all other training parameters are
	kept fixed. The displacement errors are evaluated at the final time
	$t=0.25$.}
	\label{tab:ex2_collocation_sensitivity}
	\renewcommand{\arraystretch}{1.20}
	
	\begin{tabular}{ccccccc}
		\toprule
		$N_r$ &
		Absolute $\mbox{L}^2$ error &
		Relative $\mbox{L}^2$ error &
		Absolute $\mbox{H}^1$ error &
		Relative $\mbox{H}^1$ error &
		$\mbox{L}^\infty$ error &
		Training time (s) \\
		\midrule
		
		1000 &
		$2.3742\times10^{-6}$ &
		$3.8344\times10^{-6}$ &
		$3.6680\times10^{-5}$ &
		$2.1490\times10^{-5}$ &
		$5.4240\times10^{-6}$ &
		99.37 \\
		
		2000 &
		$1.3424\times10^{-6}$ &
		$2.1680\times10^{-6}$ &
		$2.9966\times10^{-5}$ &
		$1.7557\times10^{-5}$ &
		$2.6226\times10^{-6}$ &
		-- \\
		
		4000 &
		$1.0543\times10^{-6}$ &
		$1.7027\times10^{-6}$ &
		$2.0866\times10^{-5}$ &
		$1.2225\times10^{-5}$ &
		$2.2054\times10^{-6}$ &
		-- \\
		
		8000 &
		$\mathbf{4.6943\times10^{-7}}$ &
		$\mathbf{7.5816\times10^{-7}}$ &
		$\mathbf{1.0578\times10^{-5}}$ &
		$\mathbf{6.1977\times10^{-6}}$ &
		$\mathbf{1.1921\times10^{-6}}$ &
		121.23 \\
		
		12000 &
		$1.0294\times10^{-6}$ &
		$1.6626\times10^{-6}$ &
		$2.0845\times10^{-5}$ &
		$1.2212\times10^{-5}$ &
		$2.2650\times10^{-6}$ &
		124.49 \\
		
		\bottomrule
	\end{tabular}
\end{sidewaystable}
The PINN architecture and training parameters for Example~\ref{exmple2} are summarized in Table~\ref{tab:ex2_pinn_configuration}. The boundary and initial conditions are enforced exactly through the trial solution, and the network is trained using Adam followed by L-BFGS.

Table~\ref{tab:ex2_neuron_sensitivity} examines the influence
of network width on the final-time approximation errors.
The errors vary non-monotonically with the number of neurons
per hidden layer. Among the tested architectures, the
60-neuron network yields the smallest absolute
$\mbox{L}^2$ and $\mbox{H}^1$-seminorm errors of
$1.091\times10^{-6}$ and $2.314\times10^{-5}$,
respectively. This architecture is therefore selected
for the subsequent FEM--PINN comparison.

Table~\ref{tab:ex2_collocation_sensitivity} investigates
the influence of the number of interior collocation points. Increasing $N_r$ from $1000$ to $8000$ generally improves the approximation accuracy. At $N_r=8000$, the smallest reported absolute $\mbox{L}^2$ and $\mbox{H}^1$-seminorm errors are $4.6943\times10^{-7}$ and $1.0578\times10^{-5}$, respectively. Further increasing $N_r$ to $12000$ does not improve the accuracy, indicating that a larger collocation set does not necessarily yield a more accurate PINN approximation.

\begin{table}[htpb]
	\centering
	\caption{Temporal evolution of the displacement errors for the baseline
	PINN approximation of Example~2 with four hidden layers and $64$
	neurons per hidden layer.}
	\label{tab:ex2_pinn_temporal_errors}
	\renewcommand{\arraystretch}{1.15}
	\begin{tabular}{cccccc}
		\toprule
		$t$ &
		Abs.\ $\mbox{L}^2$ &
		Rel.\ $\mbox{L}^2$ &
		Abs.\ $\mbox{H}^1$ &
		Rel.\ $\mbox{H}^1$ &
		$\mbox{L}^\infty$ \\
		\midrule
		
		0.00 & $0$ & $0$ & $0$ & $0$ & $0$ \\
		
		0.05 &
		$4.259\times10^{-7}$ &
		$5.905\times10^{-7}$ &
		$7.584\times10^{-6}$ &
		$3.283\times10^{-6}$ &
		$8.345\times10^{-7}$ \\
		
		0.10 &
		$1.100\times10^{-6}$ &
		$1.531\times10^{-6}$ &
		$1.885\times10^{-5}$ &
		$8.439\times10^{-6}$ &
		$2.265\times10^{-6}$ \\
		
		0.15 &
		$7.102\times10^{-7}$ &
		$1.015\times10^{-6}$ &
		$1.284\times10^{-5}$ &
		$6.102\times10^{-6}$ &
		$1.609\times10^{-6}$ \\
		
		0.20 &
		$6.937\times10^{-7}$ &
		$1.041\times10^{-6}$ &
		$1.216\times10^{-5}$ &
		$6.312\times10^{-6}$ &
		$1.252\times10^{-6}$ \\
		
		0.25 &
		$1.054\times10^{-6}$ &
		$1.703\times10^{-6}$ &
		$2.087\times10^{-5}$ &
		$1.222\times10^{-5}$ &
		$2.205\times10^{-6}$ \\
		
		\bottomrule
	\end{tabular}
\end{table}

Table~\ref{tab:ex2_pinn_temporal_errors} presents the temporal
evolution of the displacement errors for the baseline
64-neuron PINN. The errors vanish at $t=0$ because
the initial conditions are enforced exactly through
the trial solution. Throughout the simulation,
the absolute $\mbox{L}^2$ errors remain of order
$10^{-6}$ or smaller. At $t=0.25$, the absolute
$\mbox{L}^2$ and $\mbox{H}^1$-seminorm errors are
$1.054\times10^{-6}$ and $2.087\times10^{-5}$,
respectively.
\begin{table}[htpb]
	\centering
	\caption{Final-time errors of the principal physical quantities for
	the baseline PINN approximation of Example~2 at $t=0.25$.}
	\label{tab:ex2_pinn_final_field_errors}
	\renewcommand{\arraystretch}{1.15}
	\begin{tabular}{lccc}
		\toprule
		Field &
		Absolute $\mbox{L}^2$ error &
		Relative $\mbox{L}^2$ error &
		$\mbox{L}^\infty$ error \\
		\midrule
		
		Displacement 
		& $1.054\times10^{-6}$
		& $1.703\times10^{-6}$
		& $2.205\times10^{-6}$ \\
		
		Velocity 
		& $1.076\times10^{-5}$
		& $9.141\times10^{-6}$
		& $2.530\times10^{-5}$ \\
		
		Acceleration 
		& $1.235\times10^{-3}$
		& $2.503\times10^{-4}$
		& $3.044\times10^{-3}$ \\
		
		Strain 
		& $2.084\times10^{-5}$
		& $1.310\times10^{-5}$
		& $4.125\times10^{-5}$ \\
		
		Stress 
		& $2.686\times10^{-5}$
		& $1.452\times10^{-5}$
		& $5.984\times10^{-5}$ \\
		
		Wave speed 
		& $4.406\times10^{-6}$
		& $3.793\times10^{-6}$
		& $1.180\times10^{-5}$ \\
		
		\bottomrule
	\end{tabular}
\end{table}

Table~\ref{tab:ex2_pinn_final_field_errors} reports
the final-time errors for the principal physical
quantities. Small errors are observed for displacement,
velocity, strain, stress, and wave speed. The
acceleration exhibits the largest discrepancy,
with absolute $\mbox{L}^2$ and $\mbox{L}^\infty$
errors of $1.235\times10^{-3}$ and
$3.044\times10^{-3}$, respectively, reflecting
the greater sensitivity of the second temporal
derivative of the neural-network approximation.
Overall, the results indicate good agreement
with the exact solution for the considered fields.

\begin{table}[htpb]
	\centering
	\caption{Comparison of the finite element and PINN approximations for
	Example~2 at the final simulation time $t=0.25$. The PINN results
	correspond to the four-hidden-layer architecture with $60$ neurons
	per hidden layer selected from the network-width sensitivity study.}
	\label{tab:ex2_fem_pinn_final}
	\renewcommand{\arraystretch}{1.15}
	\begin{tabular}{lccc}
		\toprule
		Method &
		$\|y-y_{\mathrm{num}}\|_{\mbox{L}^2}$ &
		$|y-y_{\mathrm{num}}|_{\mbox{H}^1}$ &
		$\|y-y_{\mathrm{num}}\|_{\mbox{L}^\infty}$ \\
		\midrule
		
		FEM &
		$1.077\times10^{-5}$ &
		$7.123\times10^{-3}$ &
		$2.696\times10^{-6}$ \\
		
		PINN (60 neurons) &
		$1.091\times10^{-6}$ &
		$2.314\times10^{-5}$ &
		$2.861\times10^{-6}$ \\
		
		\bottomrule
	\end{tabular}
\end{table}

Table~\ref{tab:ex2_fem_pinn_final} compares the FEM and PINN
approximations at $t=0.25$. For the considered configurations,
the 60-neuron PINN yields smaller absolute $\mbox{L}^2$ and
$\mbox{H}^1$-seminorm errors than the FEM, while their
$\mbox{L}^\infty$ errors are comparable. These results
provide a comparison for the particular numerical
configurations considered rather than establishing
the general superiority of either method.
\begin{table}[htpb]
	\centering
	\caption{Mechanical-energy comparison between the exact solution and
	the baseline $64$-neuron PINN for Example~2 at selected times.}
	\label{tab:ex2_energy_selected_times}
	\renewcommand{\arraystretch}{1.15}
	\begin{adjustbox}{max width=\textwidth}
	\begin{tabular}{ccccccc}
		\toprule
		$t$ &
		$\mathcal{K}_{\rm ex}$ &
		$\mathcal{K}_{\rm PINN}$ &
		$\mathcal{U}_{\rm ex}$ &
		$\mathcal{U}_{\rm PINN}$ &
		$\mathrm{E}_{\rm ex}$ &
		$\mathrm{E}_{\rm PINN}$ \\
		\midrule
		
		0.00 & 0.166667 & 0.166667 & 2.868112 & 2.868112 & 3.034779 & 3.034779 \\
		0.05 & 0.070614 & 0.070615 & 2.786621 & 2.786622 & 2.857235 & 2.857237 \\
		0.10 & 0.093266 & 0.093266 & 2.555291 & 2.555289 & 2.648557 & 2.648555 \\
		0.15 & 0.221226 & 0.221223 & 2.208957 & 2.208956 & 2.430183 & 2.430178 \\
		0.20 & 0.431348 & 0.431353 & 1.793826 & 1.793825 & 2.225174 & 2.225178 \\
		0.25 & 0.693261 & 0.693260 & 1.357727 & 1.357726 & 2.050988 & 2.050986 \\
		
		\bottomrule
	\end{tabular}
	\end{adjustbox}
\end{table}

Table~\ref{tab:ex2_energy_selected_times} presents a comparison between the kinetic, stored and total mechanical energies of the accurate and baseline PINN solutions. The corresponding energy terms are also well correlated along the simulation, which means that the PINN is able to reproduce the energy dynamics of the target solution.
\begin{table}[H]
	\centering
	\caption{Summary of the total-energy variation for the exact and
	baseline PINN solutions of Example~2 over the simulation interval.}
	\label{tab:ex2_energy_variation}
	\renewcommand{\arraystretch}{1.15}
	\begin{tabular}{lcc}
		\toprule
		Quantity & Exact & PINN \\
		\midrule
		
		Initial total energy, $\mathrm{E}(0)$
		& 3.034779 & 3.034779 \\
		
		Final total energy, $\mathrm{E}(T)$
		& 2.050988 & 2.050986 \\
		
		Energy change, $\mathrm{E}(T)-\mathrm{E}(0)$
		& $-9.83791\times10^{-1}$
		& $-9.83793\times10^{-1}$ \\
		
		Relative energy change
		& $-3.24172\times10^{-1}$
		& $-3.24173\times10^{-1}$ \\
		
		Final absolute energy error
		& -- & $1.907\times10^{-6}$ \\
		
		Final relative energy error
		& -- & $9.300\times10^{-7}$ \\
		
		\bottomrule
	\end{tabular}
\end{table}

The energy variations during the simulation are presented in Table~\ref{tab:ex2_energy_variation} and are observed to be very large. The total energy decreases from $3.034779$ at $t=0$ to around $2.050988$ at $t=0.25$. The absolute and relative PINN energy inaccuracies are conclusively $1.907\times10^{-6}$ and $9.300\times10^{-7}$ respectively, which validate the consistency with the exact solution.

\begin{table}[htpb]
	\centering
	\caption{Nonlinear solver performance for the finite element
	simulation of Example~2.}
	\label{tab:ex2_fem_newton}
	\renewcommand{\arraystretch}{1.15}
	\begin{tabular}{lc}
		\toprule
		Quantity & Value \\
		\midrule
		
		Number of elements & 100 \\
		Number of time steps & 100 \\
		Time-step size $\Delta t$ & $2.5\times10^{-3}$ \\
		Average Newton iterations per step & 2.00 \\
		Maximum Newton iterations per step & 2 \\
		Maximum Newton correction & $1.822\times10^{-14}$ \\
		Maximum residual norm & $2.348\times10^{-10}$ \\
		
		\bottomrule
	\end{tabular}
\end{table}

The efficiency of the nonlinear solver in relation to the FEM approximation is summarized in Table~\ref{tab:ex2_fem_newton}. The Newton method requires two iterations per time step. The maximum residual norm is $2.348\times10^{-10}$, which is considered as a satisfactory convergence for the given discretization.

\begin{table}[htpb]
	\centering
	\caption{Optimization statistics for the baseline PINN approximation
	of Example~2.}
	\label{tab:ex2_pinn_training_stats}
	\renewcommand{\arraystretch}{1.15}
	\begin{tabular}{lcc}
		\toprule
		Stage & Iterations & Final recorded loss \\
		\midrule
		
		Adam &
		10000 &
		$2.995\times10^{-4}$ \\
		
		L-BFGS &
		707 &
		$2.065\times10^{-7}$ \\
		
		\midrule
		Total PINN training time &
		\multicolumn{2}{c}{129.93 s} \\
		
		\bottomrule
	\end{tabular}
\end{table}


Table~\ref{tab:ex2_pinn_training_stats} reports the
baseline PINN optimization statistics. Following
$10000$ Adam iterations, the L-BFGS refinement
reduces the recorded loss from $2.995\times10^{-4}$
to $2.065\times10^{-7}$ in $707$ iterations.
The total training time is $129.93$s.

\begin{figure}[htpb]
    \centering   \includegraphics[width=0.48\linewidth, height=0.25\textheight]{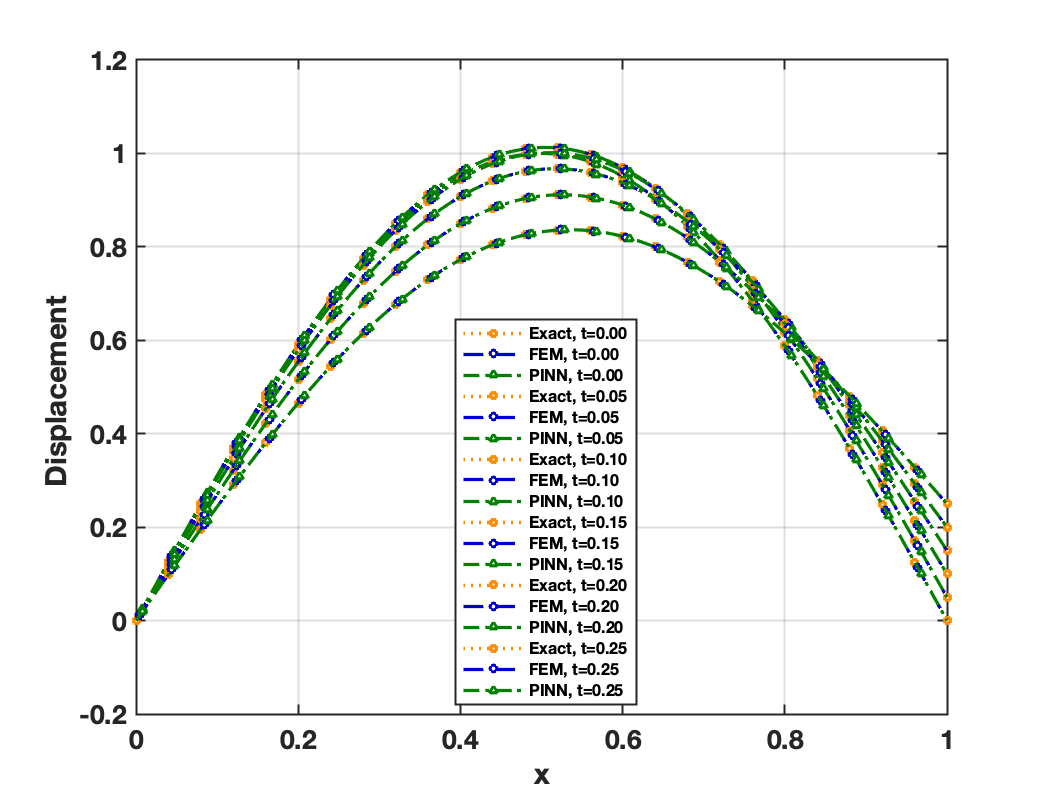}
    \hfill
   \includegraphics[width=0.48\linewidth, height=0.25\textheight]{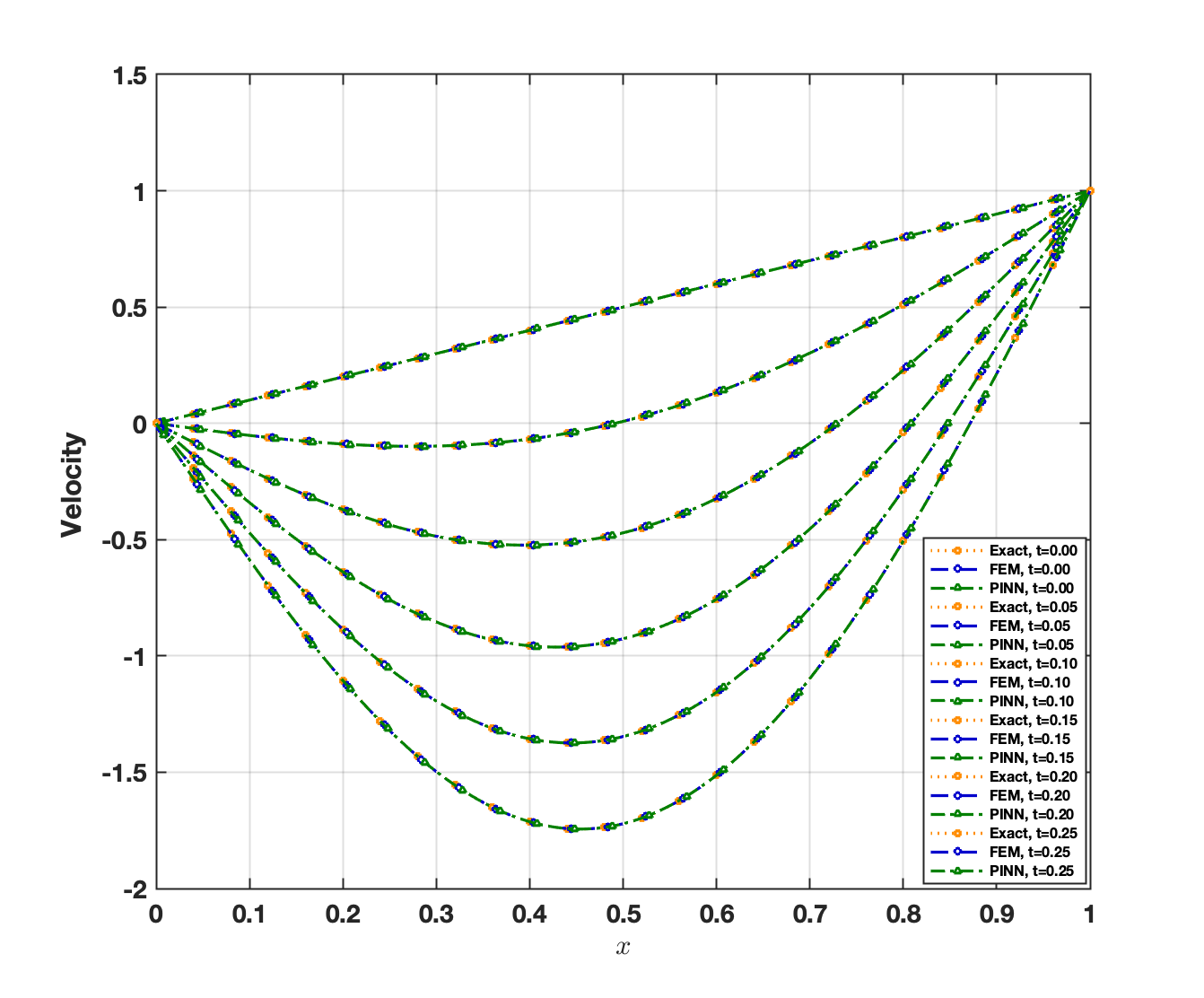}
    \caption{Displacement and Velocity.}
    \label{Ex2DisVelo}
\end{figure}

\begin{figure}[htpb]
    \centering   \includegraphics[width=0.48\linewidth, height=0.25\textheight]{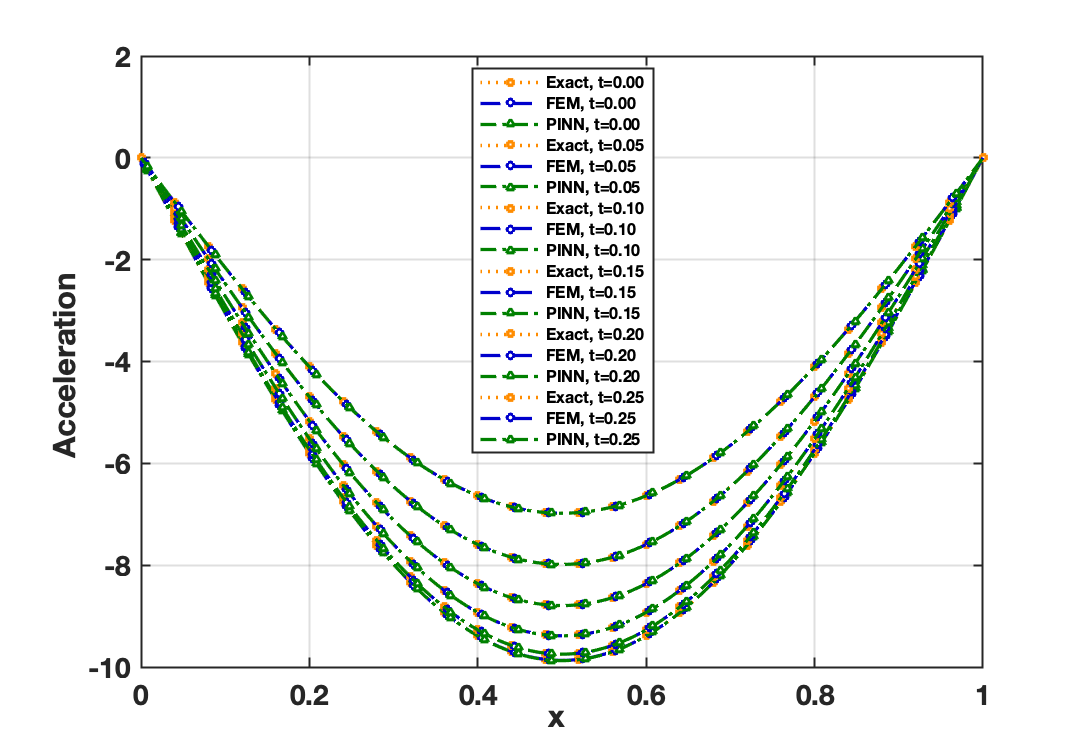}
    \hfill
   \includegraphics[width=0.48\linewidth, height=0.25\textheight]{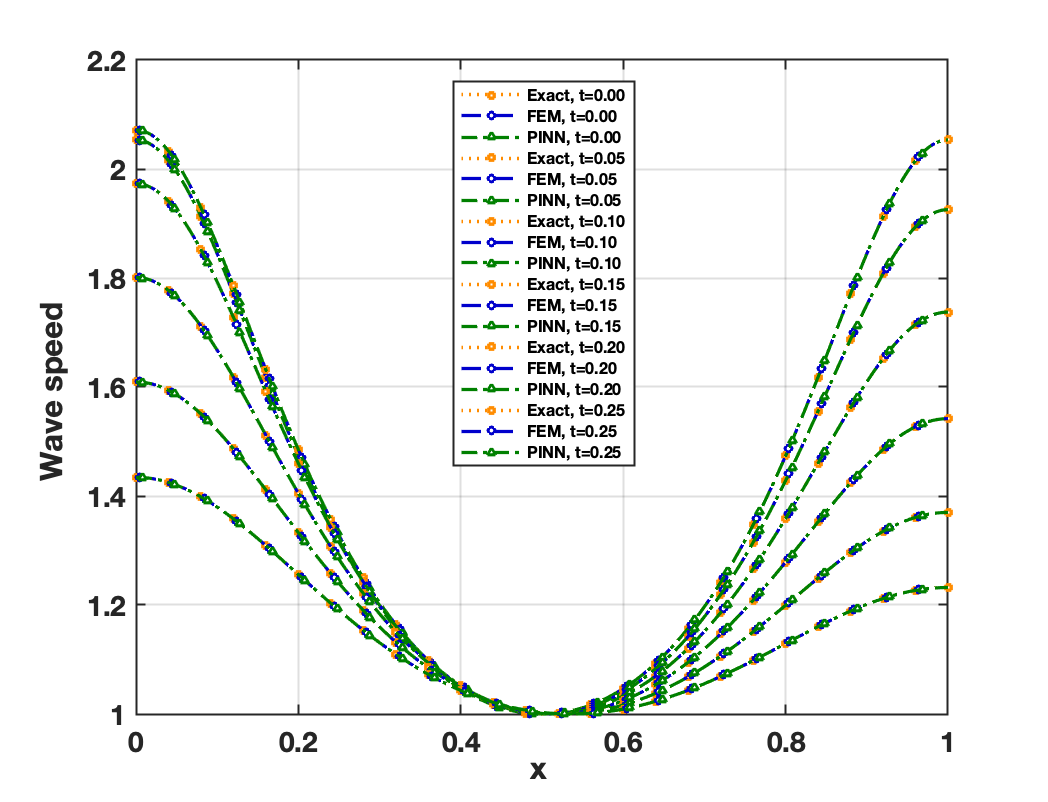}
    \caption{Acceleration and Wave Speed.}
    \label{Ex2AccWave}
\end{figure}

Figures~\ref{Ex2DisVelo}--\ref{Ex2AccWave} compare the exact,
FEM, and PINN solutions at the selected time levels
$t=0,\,0.05,\,0.10,\,0.15,\,0.20,$ and $0.25$.
The displacement and velocity profiles reflect the
nonhomogeneous boundary conditions, while the acceleration
attains its largest magnitude near the midpoint of the domain.
The wave speed varies with space and time due to its nonlinear
dependence on the strain. The close agreement among the
exact, FEM, and PINN profiles indicates that both numerical
methods accurately capture the displacement, its temporal
derivatives, and the strain-dependent wave speed.

\begin{figure}[H]
    \centering   \includegraphics[width=0.48\linewidth, height=0.25\textheight]{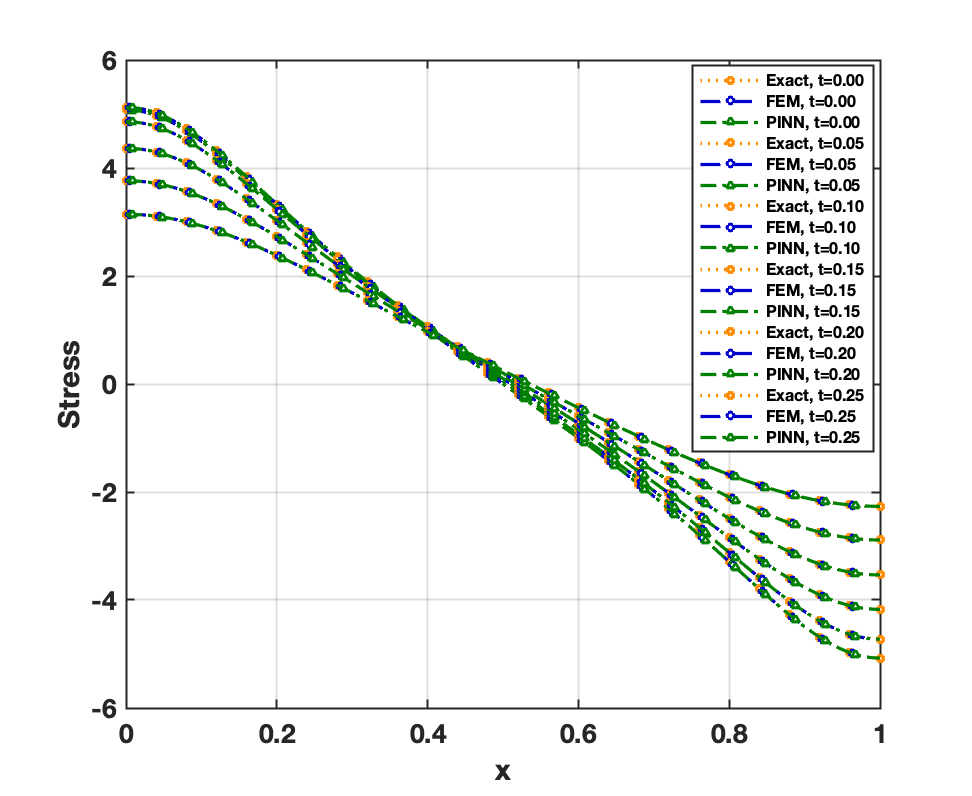}
    \hfill
   \includegraphics[width=0.48\linewidth, height=0.25\textheight]{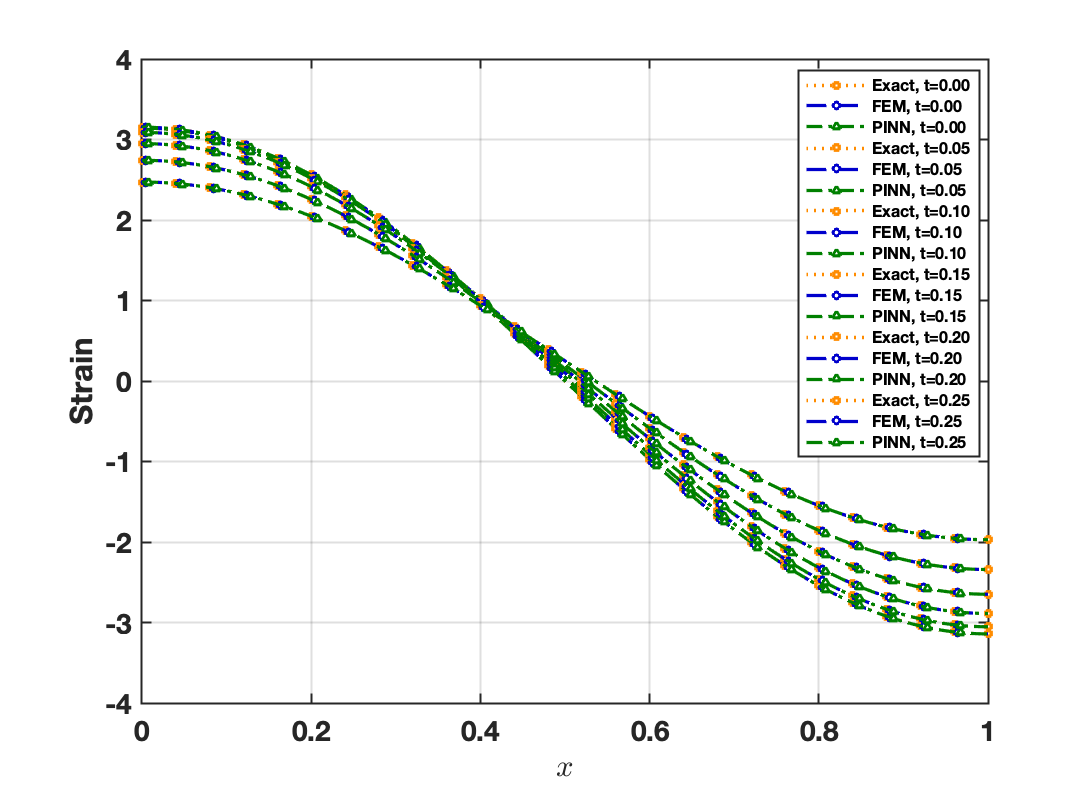}
    \caption{Stress and Strain.}
    \label{Ex2StressStrain}
\end{figure}

Figure~\ref{Ex2StressStrain} compares the stress and strain
profiles at the selected time levels. Both quantities
decrease spatially and change sign near the midpoint
of the domain. The close agreement among the exact,
FEM, and PINN profiles indicates that both numerical
methods accurately capture the nonlinear constitutive
response.

\begin{figure}[htpb]
\centering   
\includegraphics[width=0.48\linewidth, height=0.25\textheight]{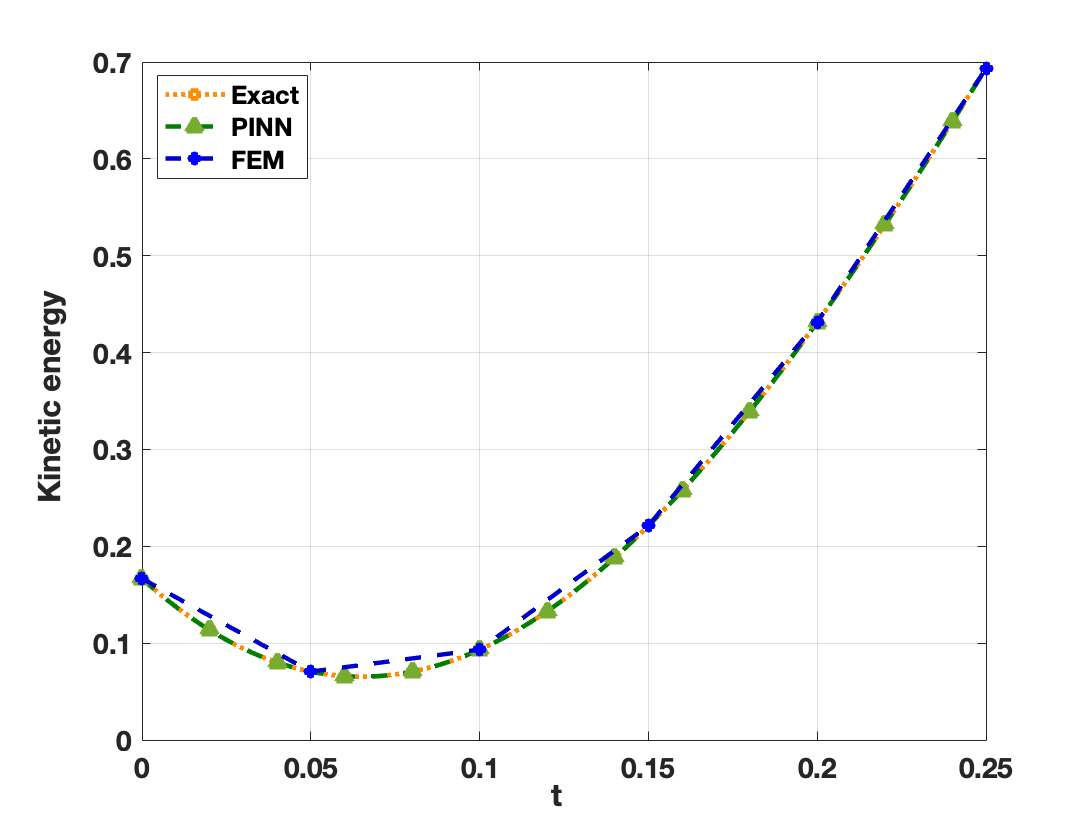}
\hfill
\includegraphics[width=0.48\linewidth, height=0.25\textheight]{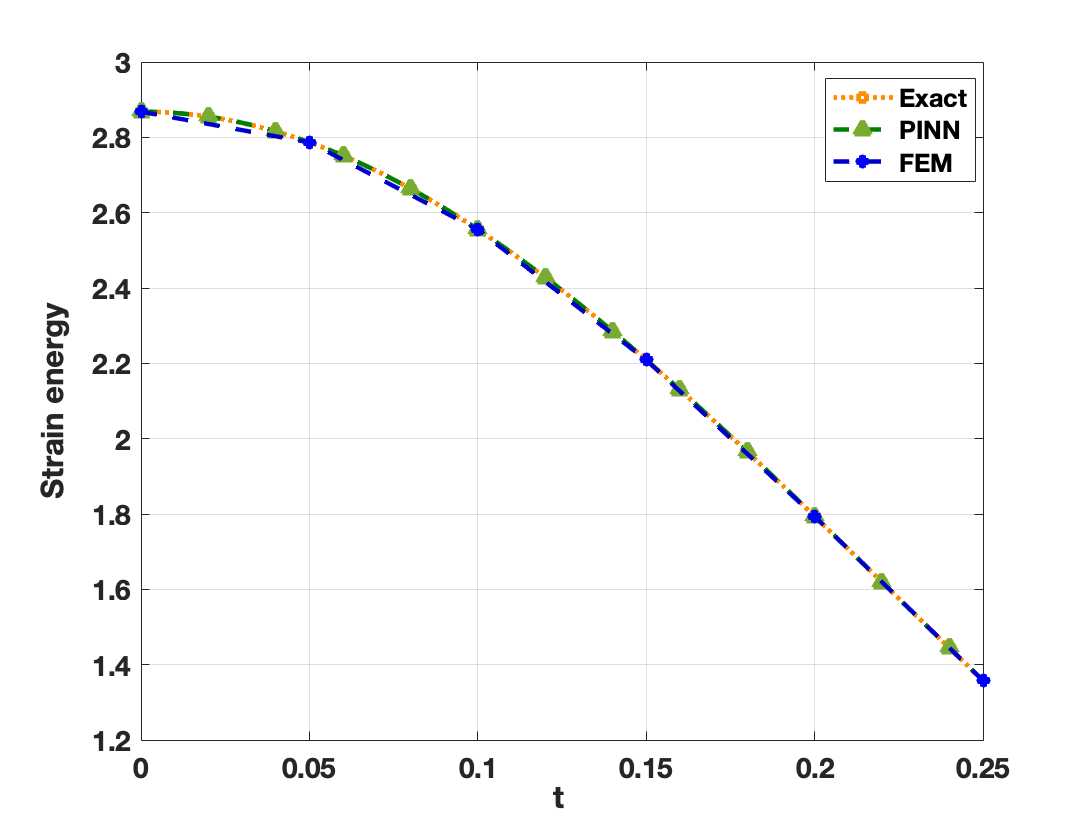}
\caption{Kinetic Energy and Strain Energy.}
\label{Ex2KESt}
\end{figure}

\begin{figure}[h!]
    \centering   \includegraphics[width=0.8\linewidth, height=0.25\textheight]{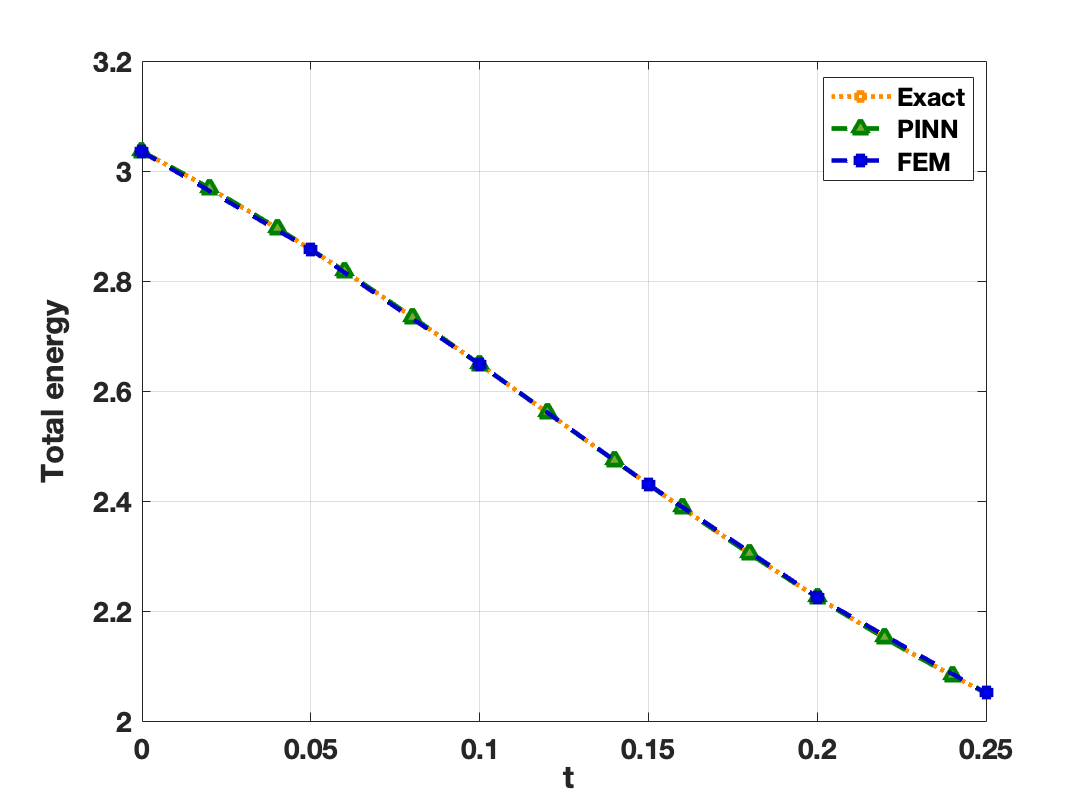}
    \caption{Total Energy.}
    \label{Ex2TeLh}
\end{figure}

\begin{figure}[h!]
    \centering   \includegraphics[width=0.48\linewidth, height=0.25\textheight]{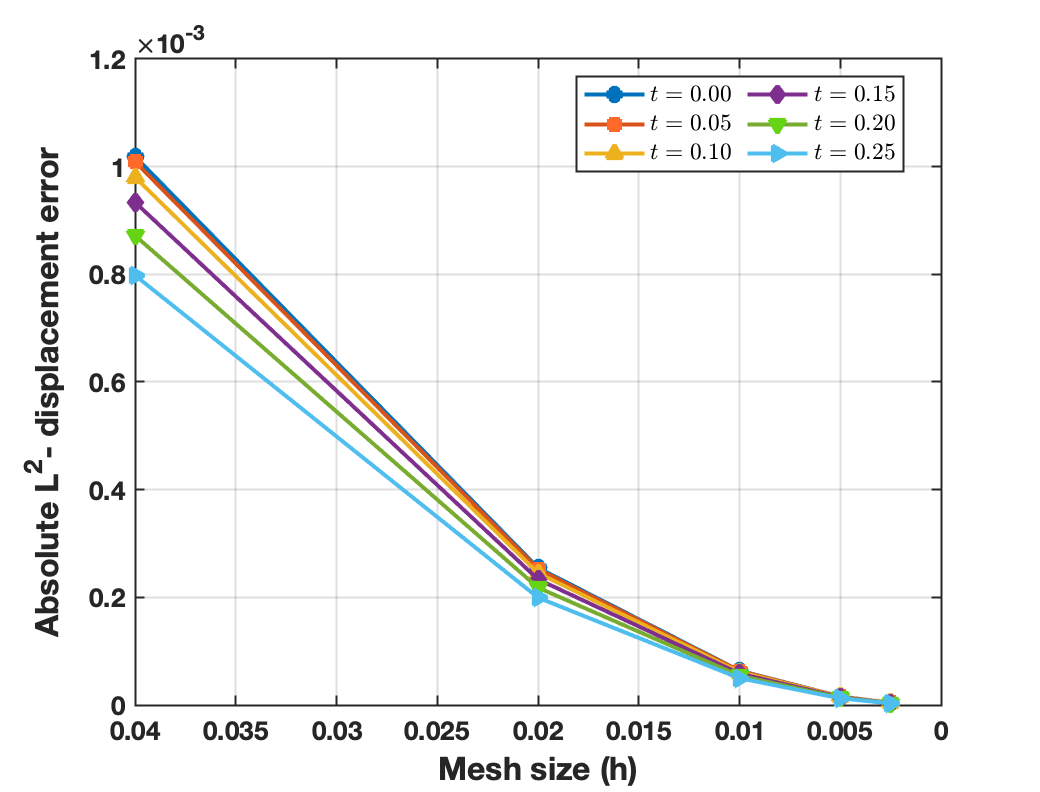}
    \hfill
   \includegraphics[width=0.48\linewidth, height=0.25\textheight]{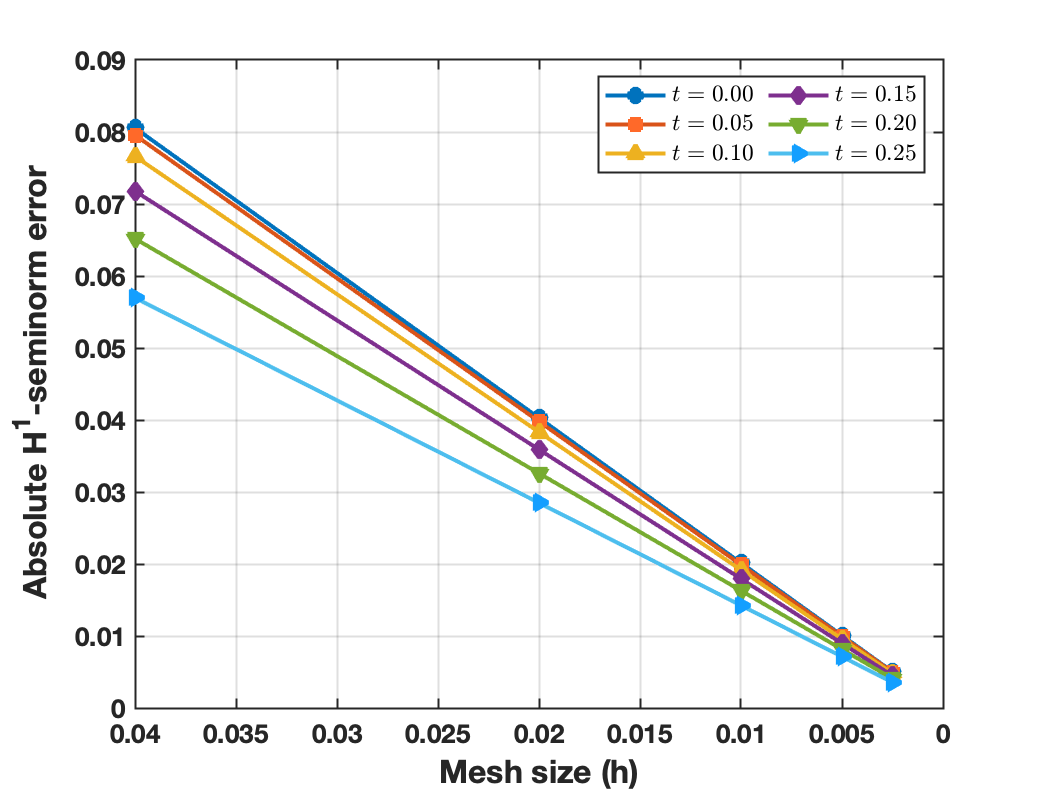}
    \caption{Absolute $\mbox{L}^2$ and $\mbox{H}^1$-errors.}
    \label{Ex2L2H1err}
\end{figure}

Figure~\ref{Ex2KESt} presents the evolution of the
kinetic and strain energies. The kinetic energy initially
decreases and subsequently increases, whereas the strain
energy decreases throughout the simulation. Both FEM
and PINN closely reproduce the exact energy profiles.

Figure~\ref{Ex2TeLh}  presents the evolution of the total mechanical energy for the exact, FEM, and PINN solutions. The total energy decreases from
approximately $3.04$ at $t=0$ to $2.05$ at $t=0.25$. The close agreement among the three curves indicates that both numerical methods accurately reproduce
the total-energy evolution for the considered nonhomogeneous boundary-value problem.

\begin{figure}[H]
    \centering   \includegraphics[width=0.48\linewidth, height=0.25\textheight]{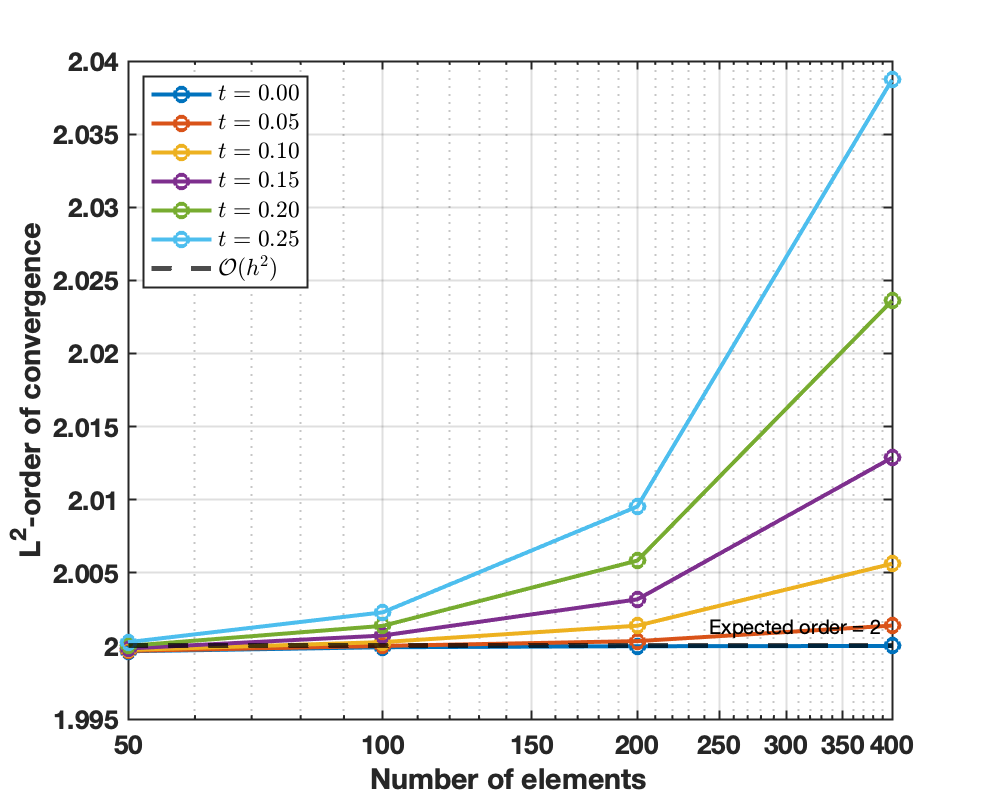}
    \hfill
   \includegraphics[width=0.48\linewidth, height=0.25\textheight]{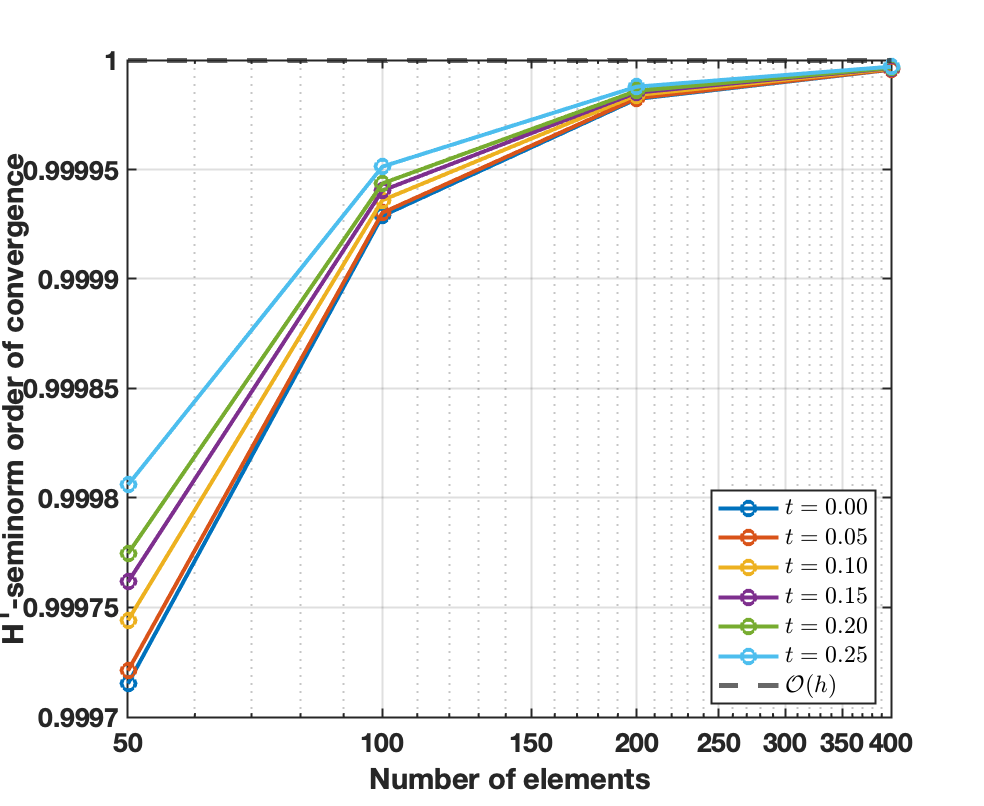}
    \caption{$\mbox{L}^2$ and $\mbox{H}^1$-order of convergence.}
    \label{Ex2L2H1Cov}
\end{figure}

Figure~\ref{Ex2L2H1err} shows the absolute $\mbox{L}^2$-displacement and $\mbox{H}^1$-seminorm
errors for different time levels. Both errors decrease systematically
under mesh refinement for all considered times. In particular, the
$\mbox{L}^2$-error decreases rapidly from approximately $10^{-3}$ on the
coarsest mesh to values close to zero on the finest meshes, whereas the
$\mbox{H}^1$-seminorm error decreases from approximately $8\times10^{-2}$ to
about $5\times10^{-3}$.The uniform reduction seen at various time intervals suggests that the spatial approximation is essentially acceptable during the specified time interval.

Figure~\ref{Ex2L2H1Cov} also substantiates the anticipated spatial convergence characteristics. The measured $\mbox{L}^2$ orders agree well with the expected second order rate $\mathcal{O}(h^2)$ and, with mesh refinement, approach or slightly exceed $2$. The $\mbox{H}^1$-seminorm orders are consistent with the expected first-order rate, $\mathcal{O}(h)$, approaching 1 on the finer meshes. Hence, the numerical results confirm a roughly second-order convergence in the $\mbox{L}^2$ norm and a first-order convergence in the $\mbox{H}^1$ seminorm, uniformly in the chosen time intervals.

\begin{figure}[H]
    \centering   \includegraphics[width=0.48\linewidth, height=0.25\textheight]{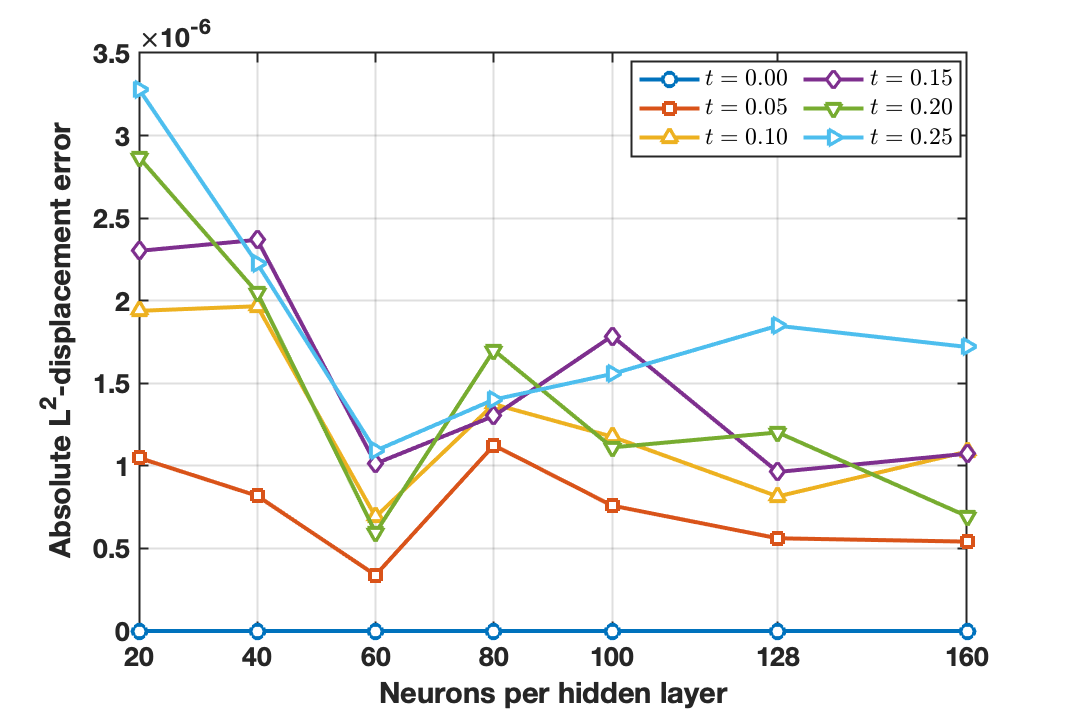}
    \hfill
   \includegraphics[width=0.48\linewidth, height=0.25\textheight]{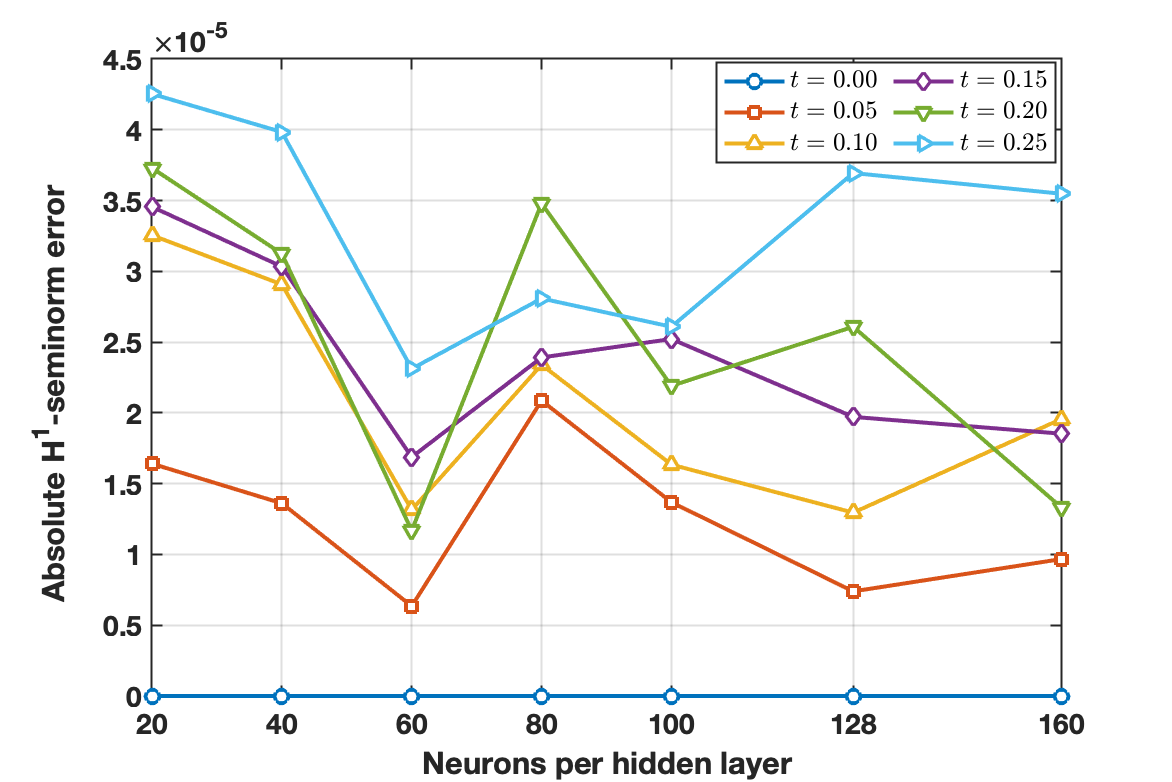}
    \caption{PINN width sensitivity.}
    \label{Ex2L2H1sensitivity}
\end{figure}

Figure~\ref{Ex2L2H1sensitivity} illustrates the sensitivity of the PINN approximation to the number of neurons per hidden layer. The absolute $\mbox{L}^2$-displacement and $\mbox{H}^1$-seminorm errors are generally of order $10^{-6}$ and $10^{-5}$, respectively, for the tested architectures. Although the errors fluctuate with network width, no systematic improvement is observed as the number of neurons increases. In particular, networks with
approximately $60$--$100$ neurons per hidden layer provide accuracy comparable to that of wider architectures.

\begin{figure}[H]
    \centering   \includegraphics[width=1.0\linewidth, height=0.25\textheight]{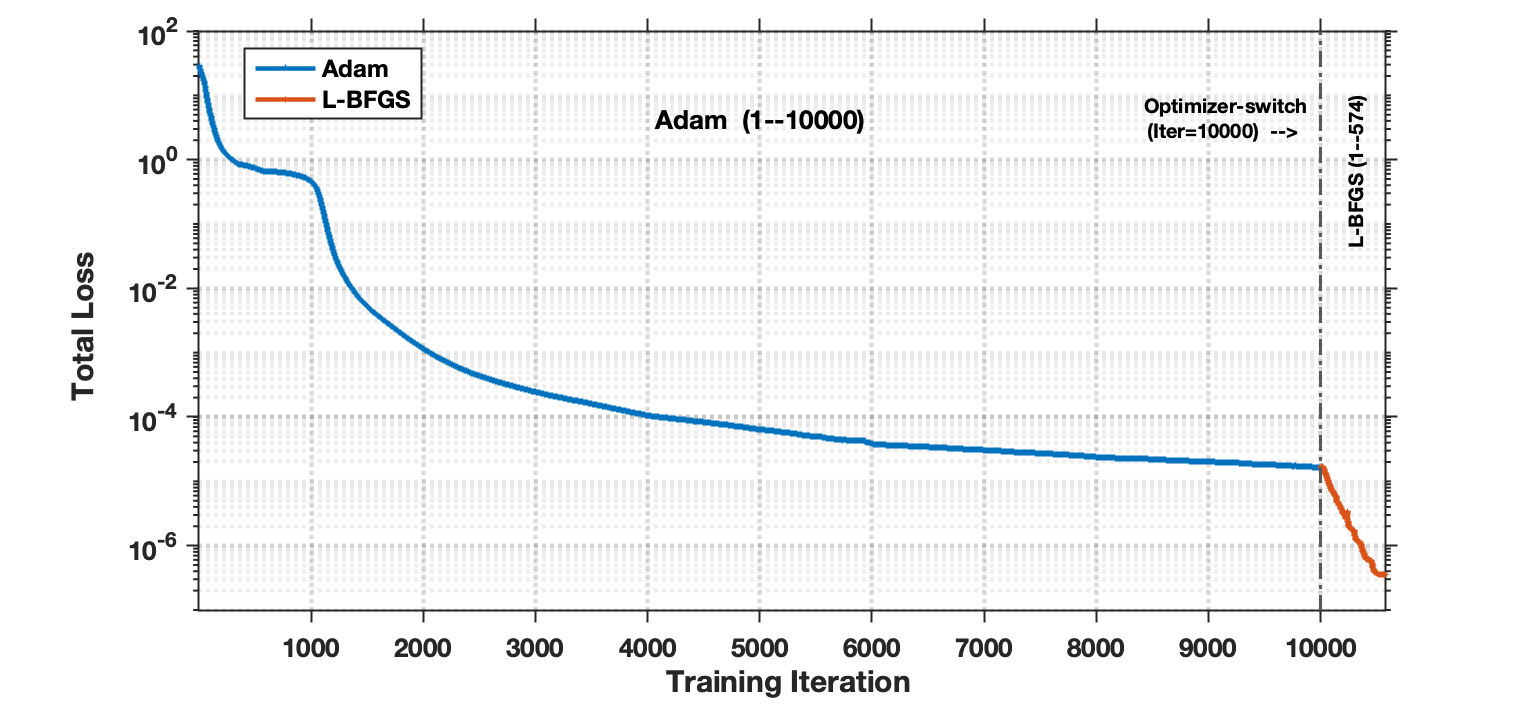}
    \caption{Evolution of the total PINN training loss during Adam and L-BFGS optimization.}
    \label{Ex2udatedloss}
\end{figure}

Figure~\ref{Ex2udatedloss} presents the total PINN training
loss on a logarithmic scale. The loss decreases substantially
during the initial $10000$ Adam iterations, followed by a
further reduction during the L-BFGS refinement stage.
The overall decreasing trend indicates effective optimization
for the considered nonhomogeneous boundary-value problem.

Overall, the numerical results demonstrate that both FEM
and PINN provide accurate approximations for the considered
nonlinear strain-limiting problem with nonhomogeneous
Dirichlet boundary conditions. The observed spatial
convergence, agreement in mechanical energy, and PINN
sensitivity studies provide further numerical evidence
of the effectiveness of these approaches for the present
manufactured-solution test.

\section{Conclusions}
\label{sec:conclusions}

In this work, the numerical approximation of a nonlinear dynamic strain-limiting elasticity problem was investigated using two distinct computational approaches: a finite element method (FEM) coupled with the Hilber--Hughes--Taylor (HHT-$\alpha$) time-integration scheme and a physics-informed neural network (PINN) framework. The performance of both methods was evaluated through two manufactured-solution examples featuring both homogeneous and nonhomogeneous Dirichlet boundary conditions.

The numerical findings demonstrate strong agreement with exact solutions for displacement, velocity, and acceleration, as well as derived physical quantities such as strain, stress, and tangent wave speed. Both approaches successfully reproduced the temporal evolution of kinetic, strain, and total mechanical energies. The spatial convergence rates observed in the finite element approximations were approximately second-order in the $\mbox{L}^2$-norm and first-order in the $\mbox{H}^1$-seminorm, which aligns perfectly with the theoretical behavior of continuous piecewise linear finite elements. Furthermore, the PINN approximations yielded accurate predictions of the solution and corresponding physical fields. The dual-phase Adam--L-BFGS optimization effectively decreased the training loss, while sensitivity analyses regarding network width and collocation points demonstrated that increasing network capacity or collocation density does not monotonically enhance approximation accuracy. Overall, the numerical analyses indicate that both FEM and PINN are capable of delivering accurate solutions, with their relative efficiency depending heavily on the chosen discretization and training parameters.

These results provide robust quantitative evidence supporting the effectiveness of both the HHT-$\alpha$ finite element and PINN approaches for one-dimensional nonlinear strain-limiting elastodynamic models. Future work will focus on extending these methods to multidimensional settings, more general loading and boundary conditions, rigorous error analyses, and the development of adaptive or hybrid FEM-PINN frameworks.

\section*{Acknowledgement}

The authors thank the National Science Foundation for its financial support
under Grant No. 2316905.

\bibliographystyle{plainnat}
\bibliography{PINNBIB.bib}

\end{document}